\documentclass[11pt,reqno,oneside]{amsart}
\usepackage[letterpaper,textwidth=6.35in,textheight=9.04in,centering,headsep=16pt]{geometry}
\usepackage[T1]{fontenc}
\usepackage{lmodern,amsmath,amssymb,mathtools,graphicx,booktabs}
\usepackage{microtype,xcolor,placeins,algorithm,algorithmic}
\usepackage{caption}
\usepackage[numbers,sort&compress]{natbib}
\definecolor{linkblue}{RGB}{27,67,103}
\usepackage[colorlinks=true,allcolors=linkblue,bookmarksnumbered=true,pdfencoding=auto]{hyperref}
\usepackage[open,openlevel=1]{bookmark}
\usepackage[capitalize,noabbrev]{cleveref}
\hypersetup{pdftitle={Optimal one-dimensional projections for Gaussian half-spaces},
 pdfsubject={Gaussian half-spaces and optimal projections at a prescribed selection probability},
 pdfkeywords={Gaussian half-spaces, rare events, adaptive projections, minimum-norm estimation, minimax risk, Brownian motion}}
\hypersetup{pdfauthor={Minjung Gim}}
\author{Minjung Gim}
\newcommand{\authoraffiliation}{%
  National Institute for Mathematical Sciences,\\
  70 Yuseong-daero 1689beon-gil, Yuseong-gu, Daejeon 34047, Republic of Korea}
\newcommand{\authoremail}{mjgim@nims.re.kr}
\thanks{\href{mailto:\authoremail}{\texttt{\authoremail}}\nopunct}
\makeatletter
\let\article@settitle\@settitle
\renewcommand{\@settitle}{\topskip 19pt\relax\article@settitle}
\renewcommand{\@setauthors}{%
  \vspace{3pt}%
  \begingroup\centering
  {\normalsize\authors\par}%
  \vspace{2pt}%
  {\small\itshape\authoraffiliation\par}%
  \endgroup}
\makeatother
\theoremstyle{plain}
\newtheorem{theorem}{Theorem}[section]
\newtheorem{proposition}[theorem]{Proposition}
\newtheorem{lemma}[theorem]{Lemma}
\newtheorem{corollary}[theorem]{Corollary}
\theoremstyle{remark}

\numberwithin{equation}{section}
\makeatletter
\renewcommand{\paragraph}{\@startsection{paragraph}{4}%
  \z@{.38\linespacing\@plus.2\linespacing}{-.52em}{\normalfont\bfseries}}
\makeatother
\newcommand{\E}{\mathbb E}
\renewcommand{\P}{\mathbb P}
\newcommand{\Rec}{\mathrm{Rec}}

\newcommand{\one}{\mathbf 1}
\newcommand{\cF}{\mathcal F}

\allowdisplaybreaks[1]
\title[Optimal one-dimensional projections for Gaussian half-spaces]{Optimal one-dimensional projections\\ for Gaussian half-spaces}
\date{}

\begin{document}

\begin{abstract}
Let $B$ be a standard Gaussian vector. Independently of $B$, choose $H$ with equal probabilities from two half-spaces of Gaussian measure $\alpha<1/2$ whose normals form an angle in $(0,\pi/2]$. We observe $H$ and the projection of $B$ onto a line fixed in advance. For each selection rate below $1/2$ we determine a line maximizing recall, i.e., the conditional probability of selection given $B\in H$. At rate $\alpha$ either normal maximizes recall, whereas the bisector minimizes the mean square error of affine prediction.

We then allow a separate line for each half-space and estimate the two normals from $n$ positive observations in dimension $d$. Take the selection rate to be $\alpha=\bar\Phi(z)$, the standard normal tail probability. For a fixed angle, let $d,z\to\infty$ and $n/d\to\tau\in(0,\infty)$. The minimum-norm rule has strictly higher limiting recall than the group means for every such $\tau$. Their limiting recalls exceed that of the best fixed line with known normals precisely when $\tau$ exceeds $0.81325\ldots$ and $1.09905\ldots$, respectively. The minimax expected miss probability is of order $\min\{1,d/n\}$ uniformly in $z\ge1$. As an application, we study affine prediction of terminal events of diffusions from a single stochastic integral with respect to the driving Brownian motion.
\end{abstract}
\maketitle
\vspace{-10pt}

\section{Introduction}\label{sec:intro}
A single projection onto the normal of a half-space determines whether a point belongs to it. Suppose, however, that we must fix the line of projection before we learn which of two half-spaces to test. Given the half-space and the observed projection, how often can we detect membership at a prescribed selection rate?

Let the point have the standard Gaussian distribution. We choose one of two half-spaces of Gaussian measure $\alpha<1/2$ with equal probabilities, independently of the point. If their normals form an acute angle, the bisector minimizes the mean square error of affine prediction. Either normal maximizes recall at all selection rates up to $\alpha$, even if we allow the rates in the two groups to differ. Above $\alpha$, an optimal line rotates towards the bisector and reaches it at a rate strictly below $1/2$ (\cref{thm:line11}).

If the group is known in advance, projection onto its normal gives perfect recall at rate $\alpha$. Suppose now that we have to estimate the normals from $n$ positive observations in dimension $d$, each labeled by its group. For $\alpha=\bar\Phi(z)$ and large $z$, an angular error of order $1/z$ may cost us a fixed proportion of the positive cases (see \cref{lem:tail}).

Each positive observation imposes a linear inequality on the corresponding normal. In each group we take the vector of least norm satisfying all these inequalities. Let $d,z\to\infty$ and $n/d\to\tau\in(0,\infty)$, keeping the angle between the normals fixed and positive. For every such $\tau$ this rule has strictly higher limiting recall than the group means (\cref{cor:comparison}). Its limiting recall exceeds that of the best fixed line with known normals if and only if $\tau>0.81325\ldots$ (\cref{thm:minnorm}). For the group means the corresponding condition is $\tau>1.09905\ldots$ (\cref{cor:thresholds}).

For $\tau\le0.70928\ldots$, no procedure can achieve a strictly positive limiting gain in expected recall uniformly over all orientations (\cref{thm:minimax}). The exact minimax threshold in $[0.70928\ldots,0.81325\ldots]$ remains open. The minimum-norm rule attains the minimax order $\min\{1,d/n\}$ of the expected miss probability uniformly in $z\ge1$ (\cref{prop:accuracy}).

If the line spanned by the difference of the normals is known, pooling in its orthogonal complement halves the critical ratio for the group means (\cref{prop:known}). For several groups at fixed thresholds, we give a curvature condition for this pooling rule to be universally optimal among projections of the means chosen independently of the sample (\cref{thm:optimal17}).

\subsection{Observations and decisions}\label{sec:related8}
Let $B\sim N(0,I_d)$ be independent of a covariate $X$. An event of probability $\alpha>0$ with indicator $C$ may depend on $(X,B)$ and on additional randomness. We observe $X$ and one scalar $Z=k_X^\top B$, where $k_X$ is a measurable unit vector. The line is \emph{fixed} if it is the same for all $X$ and \emph{adaptive} if we choose it on the basis of $X$ before observing $B$. In either case the decision $D\in\{0,1\}$ may use $X$, $Z$ and independent randomization. For a prescribed selection rate $\beta\in(0,1)$ the objective is to maximize recall,
\begin{equation}\label{eq:objective}
 \Rec(D)=\P(D=1\mid C=1)=\frac{\E[CD]}{\alpha},
 \qquad \E D=\beta .
\end{equation}
For a fitted rule, probabilities refer to an independent observation conditional on the fit. We write $\mathcal F_{\rm fix}(\beta)$ for the class of decisions using a fixed line at rate $\beta$, and $\E_+$ for expectation given $C=1$.

For a given line it is optimal to select an upper level set of $\P(C=1\mid X,Z)$, randomizing at the cutoff if necessary \citep{clemencon2007ranking}. Indeed, if $D_*$ is this rule, $\eta$ the conditional probability and $c$ the cutoff, then
$\E[C(D_*-D)]=\E[(\eta-c)(D_*-D)]\ge0$
for every decision of the same mass.

\paragraph{Notation.}
We use $k$ for a fixed unit direction and $K_X$ for a direction chosen from $X$. In the Gaussian model $G$ denotes affine gain, $H_z$ the recall at equal cutoffs and $h$ its analogue at unequal cutoffs. The projector $Q$ acts on spatial contrasts. For paths we write $T_{r,t}$ for the transition operator, $h_r$ for the backward probability and $G_+,S,T$ for the three temporal moment matrices.

\subsection{Related problems}
When $\beta=\alpha$, the conditional laws $\P(\,\cdot\mid C=1)$ and $\P(\,\cdot\mid D=1)$ have densities $C/\alpha$ and $D/\alpha$ with respect to $\P$. Hence their total variation distance is $1-\Rec(D)$. A related problem is to learn the restriction of a known distribution to an unknown set from samples in that set \citep{canonne2020positive}. For truncated Gaussian samples, \citet{liu2026truncation} estimate the parameters of the underlying law. Here this law is known. We observe the full vectors in the positive training sample but only one projection of each new vector.

Regression has been used to concentrate a Gaussian payoff on one coordinate \citep{irrgeher2012fast}. The mean conditional on failure also gives a direction for importance sampling \citep{elmasri2021projection}. Here the normal equations give
\[
 \arg\min_{f\in\mathbb R^d}\E[(C-\alpha-f^\top B)^2]
     =\E[CB]=\alpha\E_+ B .
\]
In \cref{sec:two11} the line is fixed but the intercept and slope may depend on $X$. The angular scale in \cref{sec:rare} is familiar from the theory of Gaussian extremes \citep{husler1989maxima}. Here the angle is random, so we give a uniform bound on the remainder.

For a diffusion we observe a single stochastic integral of the driving Brownian motion. In \cref{sec:mass} we express the affine gain in terms of the conditional first moment of the noise and relate it to the energy of the terminal event. In \cref{sec:expstar} we examine separately the effects of adapting the direction and enlarging the observation space.

\section{The optimal fixed line for two Gaussian half-spaces}\label{sec:two11}\label{app:gauss11}
Write $\phi$ and $\Phi$ for the standard normal density and distribution function. Let $X$ be a fair sign independent of $B\sim N(0,I_d)$, $d\ge2$. The two unit normals form an angle $2\omega\le\pi/2$. After a rotation we may take
\begin{equation}\label{eq:two11}
 u_x=(\cos\omega,x\sin\omega,0,\ldots,0),\qquad
 C=\one_{\{u_X^\top B>z\}},\quad 0\le\omega\le\pi/4 .
\end{equation}
Set $\rho=\sin\omega$ and $\alpha=\bar\Phi(z)=1-\Phi(z)$ with $z>0$. For a bivariate standard normal pair $(Y,Z)$ with correlation $\cos t$, write $H(t)=\P(Z>z\mid Y>z)$.

For a unit vector $k$, the reduction in mean squared error obtained by regressing $C$ on $k^\top B$ with group-specific intercepts and slopes is
\[
 G(k)=\tfrac12\phi(z)^2\sum_{x=\pm1}(k^\top u_x)^2
 =\phi(z)^2(k_1^2\cos^2\omega+k_2^2\sin^2\omega).
\]
Indeed $\E[CB\mid X=x]=\phi(z)u_x$. The bisector $e_1$ therefore maximizes $G$. At $\omega=\pi/4$ every line in the plane of the normals does equally well. Observing $u_X^\top B$ instead increases the gain by $\phi(z)^2\rho^2$.

\begin{theorem}[The optimal fixed line]\label{thm:line11}
In the model \eqref{eq:two11}, at selection rate $\beta=\alpha$,
\[
 \sup_{D\in\mathcal F_{\rm fix}(\alpha)}\Rec(D)
 =\tfrac12\{1+H(2\omega)\}.
\]
Thresholding either normal projection at $z$ attains this value even when unequal group rates are allowed. For $\omega>0$ the optimum strictly exceeds $H(\omega)$, the best recall on the bisector.

More generally, let $0<\omega\le\pi/4$, $\beta_0=\bar\Phi(z\cos\omega)$ and $b(q)=\Phi^{-1}(1-q)$. For $0<\beta<1/2$ an optimal line makes angle
\begin{equation*}
 \theta_\beta=
 \begin{cases}
 0 & \beta\le\alpha,\\
 \omega-\arccos\!\big(z\cos\omega/b(\beta)\big) & \alpha<\beta<\beta_0,\\
 \omega & \beta_0\le\beta<1/2
 \end{cases}
\end{equation*}
with the nearer normal on the shorter arc. In the first case allocate rates $\min(2\beta,\alpha)$ and $(2\beta-\alpha)_+$ to the nearer and farther groups. In the other two cases both rates equal $\beta$. For $\alpha<\beta<1/2$ neither normal is optimal.
\end{theorem}

\begin{proof}
In each group, orient the line toward the event normal and let $t\in[0,\pi/2]$ be the resulting angle. The oriented observation and $u_x^\top B$ are jointly Gaussian with correlation $\cos t$. Since the posterior is nondecreasing in the observation, selecting the upper tail maximizes the hit probability at rate $q$. Put $a_t(s)=(s\cos t-z)/\sin t$ for $0<t\le\pi/2$. The resulting probability is
\[
 J(t,q)=\int_{b(q)}^\infty \phi(s)\Phi(a_t(s))\,ds,
 \qquad H(t)=J(t,\alpha)/\alpha.
\]
The endpoint values are $J(0,q)=\min(q,\alpha)$ and $J(\pi/2,q)=\alpha q$. For interior values, the Gaussian differentiation identity \citep{plackett1954reduction} gives
\begin{equation}\label{eq:Jderivatives}
 \partial_q J(t,q)=\Phi(a_t(b(q))),\qquad
 \partial_t J(t,q)=-\phi(b(q))\phi(a_t(b(q))).
\end{equation}
Indeed the angular derivative of the integrand equals $\partial_s[\phi(s)\phi(a_t(s))]$ and is locally dominated by a linear function of $|s|$ times $\phi(s)$. Thus $J$ decreases with angle and $\partial_{qq}J<0$.

The angles between any line and the two normals sum to at least $2\omega$. Indeed, orient both normals at angles of at most $\pi/2$ to the same unit vector on the line. Their mutual angle is at least $2\omega$, and the assertion follows from the spherical triangle inequality. Reducing the two angles until their sum is $2\omega$ can only improve the objective. Every such pair is realized on the short arc between the normals. By symmetry it remains to maximize
\[
 V(\theta)=\frac{1}{2\alpha}
 \max_{q,\,2\beta-q\in[0,1]}
 \{J(\theta,q)+J(\psi,2\beta-q)\},\quad
 \psi=2\omega-\theta,\quad 0\le\theta\le\omega .
\]
For $0<\theta<\omega$ the derivative of the sum in $q$ is positive at the left endpoint and negative at the right. Strict concavity gives unique interior rates $q_\theta,q_\psi$ with $a_\theta(b_\theta)=a_\psi(b_\psi)=w$, where $b_i=b(q_i)$. At $q=\beta$ the derivative has the same sign as
\[
 a_\theta(b(\beta))-a_\psi(b(\beta))
 =\frac{2\sin(\omega-\theta)}{\sin\theta\sin\psi}
    \{b(\beta)\cos(\omega-\theta)-z\cos\omega\}.
\]
This is also the sign of $q_\theta-\beta$. The implicit function theorem and \eqref{eq:Jderivatives} give
\[
 V'(\theta)=\frac{\phi(w)}{2\alpha}\{\phi(b_\psi)-\phi(b_\theta)\}.
\]
If $\beta<1/2$, then $b_\theta+b_\psi>0$, so $V'$ has the opposite sign to $q_\theta-\beta$. The factor $b(\beta)\cos(\omega-\theta)-z\cos\omega$ increases from $(b(\beta)-z)\cos\omega$ to $b(\beta)-z\cos\omega$. This proves the formula for the optimal angle, since $V$ is continuous by compactness and continuity of $J$.

At $\theta=0$ the first term $\min(q,\alpha)$ has slope one up to $\alpha$ and zero thereafter. The second term decreases at rate at most one. Thus the best $q$ is $\alpha$ clipped to the feasible interval. At an interior optimum $q_\theta=\beta$, and on the bisector equal rates follow from symmetry and concavity. At $\beta=\alpha$ this gives the stated value and strict inequality since $V'<0$ throughout the open arc. For $\omega=0$ the groups coincide.
\end{proof}

At $\beta=1/2$ every line on the arc is optimal since $b_\theta+b_\psi=0$. For $\beta>1/2$ this sum is negative and $q_\theta<\beta$, so $V'<0$ on the open arc. A normal is again optimal, with rate $\max(\alpha,2\beta-1)$ on its own group.

For example, take $\alpha=.01$ and $\rho=.6$. At $\beta=.02$ the optimal line lies $0.207$ radians from a normal. Optimizing the group rates on each line gives recalls of $55.98\%$ on the normal, $54.29\%$ on the bisector and $57.69\%$ on the optimal line.

\paragraph{Symmetry.}
The decoder can reverse the sign of a fixed projection in either group. For normals forming an obtuse angle we therefore use the supplementary angle. For positive group weights $\pi_j$, cutoffs $z_j$ and normals $u_j$, a fixed unit vector $k$ gives maximal hit probability
\[
 \max_{\sum_j\pi_j q_j=\beta,\ 0\le q_j\le1}
 \sum_j\pi_j J_{z_j}(\arccos|k^\top u_j|,q_j),
\]
where $J_{z_j}$ uses cutoff $z_j$. At an optimal allocation, the derivatives $\partial_q J_{z_j}(\arccos|k^\top u_j|,q_j)$ have the same value for all indices $j$ such that $0<q_j<1$ and the derivative exists. With unequal weights or cutoffs the two ends of the arc need not be equivalent. With more groups the outer optimization is over $k$ on the unit sphere.

In the remainder of this section and in \cref{sec:rare}, $\beta=\alpha$.

\subsection{Finite-sample angular error and proportional limits}\label{app:ratio11}
Write $m_z=\phi(z)/\alpha$ and $G_0=\phi(z)^2$. The training sample consists of $n$ independent draws of $(X,B)$ given $C=1$. The two signs remain equally likely. In group $x$ there are $N_x$ observations with conditional mean $m_z u_x$.

\begin{proposition}[Finite samples and proportional growth]\label[proposition]{prop:ratios11}
Normalize the sample mean in each group and use a fixed unit vector if the group is empty. Conditional on the counts $N_+>0,N_->0$, the angle $t_x$ to the group normal satisfies
\begin{equation}\label{eq:ratio11}
 \cos^2 t_x\ \stackrel{\rm law}{=}\ 
 \frac{N_x\overline Y_x^2}{N_x\overline Y_x^2+V_x},\qquad
 V_x\sim\chi^2_{d-1},
\end{equation}
where $\overline Y_x$ is the mean of $N_x$ independent standard normals conditioned to exceed $z$, independent of $V_x$. The expected fractional loss of affine gain satisfies
\[
 \E\left[\tfrac12\textstyle\sum_{x=\pm1}\sin^2 t_x\,\middle|\, N_+,N_-\right]\le
 \frac{d-1}{2z^2}\left(\frac{1}{N_+}+\frac{1}{N_-}\right).
\]
For fixed $z$, as $n,d\to\infty$ with $n/d\to\tau\in(0,\infty)$, both angles converge in probability to $t_\tau=\arctan(\sqrt{2/\tau}/m_z)$. The gain with population-optimal slopes on the fitted lines, divided by $G_0$, and the recall at threshold $z$ converge in probability to $\cos^2 t_\tau$ and $H(t_\tau)$, respectively.
\end{proposition}
\begin{proof}
Only the coordinate along $u_x$ is truncated. The orthogonal component of the mean is independent of it and Gaussian with covariance $I_{d-1}/N_x$, proving \eqref{eq:ratio11}. The optimal affine slope in group $x$ is $\phi(z)\cos t_x$. The fractional loss is therefore the average of the two squared sines, each bounded by $V_x/(N_x z^2)$ in this representation. Both $N_x/n$ tend to $1/2$ and the probability of an empty group is $2^{1-n}$. Now $\overline Y_x\to m_z$ and $V_x/(d-1)\to1$ in probability. Since $\overline Y_x>z>0$, the angles converge as claimed. Conditional on the fit, each projection is standard normal. Its upper tail at $z$ has recall $H(t_x)$ in group $x$.
\end{proof}

For $\omega>0$ let $t_*$ solve $H(t_*)=(1+H(2\omega))/2$. Strict monotonicity of $H$ and \cref{thm:line11} give $0<t_*<\omega$. For each criterion, the unrestricted group means outperform the best fixed line precisely when the limiting ratio $\tau$ exceeds the corresponding threshold
\begin{equation}\label{eq:critical}
 \tau_{\rm aff}=\frac{2}{m_z^2\tan^2\omega},
 \qquad \tau_{\rm rec}=\frac{2}{m_z^2\tan^2 t_*}>\tau_{\rm aff}.
\end{equation}
At $\rho=0$ the common normal is optimal for both criteria and gives perfect recall. At $\alpha=.01$ and $\rho=.6$, a ratio of one positive per dimension lies strictly between the two crossovers (\cref{tab:tau11}).

\begin{table}[!htbp]
\centering\small
\caption{Population benchmarks at $\alpha=.01$. Recall is in percent. The critical ratios count training positives per dimension.}\label{tab:tau11}
\begin{tabular}{rrrrr}\toprule
$\rho$ & Affine line $e_1$ & Best fixed line for recall & $\tau_{\rm aff}$ & $\tau_{\rm rec}$\\\midrule
0 & 100.00 & 100.00 & -- & -- \\
0.2 & 78.79 & 79.36 & 6.757 & 7.157 \\
0.4 & 57.89 & 62.45 & 1.478 & 1.941 \\
0.6 & 37.69 & 52.53 & 0.501 & 1.095 \\
\bottomrule\end{tabular}
\end{table}
The pooled sample mean also incurs estimation error. Its first two coordinates tend to $(m_z\cos\omega,0)$, while the remaining squared norm has law $\chi^2_{d-2}/n$. Its squared correlation with either normal thus tends to $m_z^2\cos^4\omega/(m_z^2\cos^2\omega+1/\tau)$.

\section{Detection as the event probability tends to zero}\label{sec:rare}
As $z$ increases, the conditional mean $m_z u_x$ grows in norm. Its direction becomes easier to estimate, but recall becomes more sensitive to angular error.

\subsection{The angular scale of a Gaussian tail}
Write $H_z$ for $H$ to indicate its dependence on $z$. Angles of order $1/z$ give a nondegenerate limit for $H_z$.

\begin{lemma}\label[lemma]{lem:tail}
For $z>0$ and $0\le t\le\pi/2$,
\[
 0\le 2\bar\Phi\big(z\tan(t/2)\big)-H_z(t)\le z^{-2}.
\]
Consequently, if $z\to\infty$ and $zt\to c\in[0,\infty]$, then $H_z(t)\to 2\bar\Phi(c/2)$.
\end{lemma}
\begin{proof}
At equal marginal rates the angular derivative in \eqref{eq:Jderivatives} is
$H_z'(t)=-m_z\phi(z\tan(t/2))$. Integrating from zero and substituting $w=z\tan(t/2)$ gives
\[
 H_z(t)=1-\frac{2m_z}{z}
 \int_0^{z\tan(t/2)}\frac{\phi(w)}{1+w^2/z^2}\,dw .
\]
The formula extends to angles $t<\pi$, and $H_z(t)\to0$ as $t\uparrow\pi$ since $z>0$. Hence the function
\[
 2\phi(w)\left(\frac{m_z/z}{1+w^2/z^2}-1\right)
\]
integrates to zero on $[0,\infty)$. The factor in parentheses is decreasing, so every integral starting at zero is nonnegative. It is at most $m_z/z-1\le z^{-2}$, by integration by parts in the normal tail. Integrating to $z\tan(t/2)$ proves the bound. The limit follows from $\tan(t/2)\sim t/2$ at zero and $\tan(t/2)\ge t/2$.
\end{proof}

\subsection{Two estimated normals}
For the directions estimated by the group means in \cref{prop:ratios11}, let $\widehat R$ denote population recall at threshold $z$ and $\widehat G$ the gain with optimal affine slopes. Write $G_{\rm fix}$ for the largest affine gain on a fixed line.

\begin{theorem}[Joint limit]\label{thm:joint}
Let $d,n,z\to\infty$, $n/d\to\tau\in(0,\infty)$ and $z\omega\to a\in[0,\infty]$ in \eqref{eq:two11}, with $\alpha=\beta=\bar\Phi(z)$. Then
\begin{equation}\label{eq:joint}
 \widehat R\xrightarrow{\P}2\bar\Phi(1/\sqrt{2\tau}),\qquad
 R_{\rm fix}:=\sup_{D\in\mathcal F_{\rm fix}(\alpha)}\Rec(D)
 \longrightarrow \tfrac12+\bar\Phi(a).
\end{equation}
The first convergence also holds in mean. Moreover,
\[
 \frac{z^2}{\phi(z)^2}(\widehat G-G_{\rm fix})
 \xrightarrow{\P} a^2-2/\tau ,
\]
with divergence to $+\infty$ if $a=\infty$. No restriction couples the growth rates of $z$ and $d$.
\end{theorem}
\begin{proof}
For each sign, $N_x/n\to1/2$ in probability. Given a nonempty group, $\overline Y_x/z-1$ is nonnegative with expectation at most $z^{-2}$. Hence $\overline Y_x/z\to1$ in probability. By \eqref{eq:ratio11},
\[
 z\tan t_x=\sqrt{V_x/N_x}\,\frac{z}{\overline Y_x}
    \xrightarrow{\P}\sqrt{2/\tau}.
\]
Since the angle is acute in each nonempty group, $zt_x$ and $z\sin t_x$ have the same limit. Apply \cref{lem:tail} to each group and \cref{thm:line11} to the best fixed line. Boundedness gives convergence of recall in mean. For the last assertion the scaled difference equals
$z^2\sin^2\omega-\frac12\sum_{x=\pm1}z^2\sin^2 t_x$.
If $z\omega\to\infty$, use $\sin\omega\ge 2\omega/\pi$.
\end{proof}

\begin{corollary}[Critical ratios]\label[corollary]{cor:thresholds}
Let $\omega=\omega_z>0$ with $z\omega\to a\in[0,\infty]$ and put $q(a)=\Phi^{-1}(\tfrac14+\tfrac12\Phi(a))$. As $z\to\infty$ the two ratios in \eqref{eq:critical} satisfy
\begin{equation}\label{eq:rarethreshold}
 \tau_{\rm aff}\longrightarrow\frac{2}{a^2},\qquad
 \tau_{\rm rec}\longrightarrow\frac{1}{2q(a)^2},
\end{equation}
with the usual extended-real conventions. In particular for fixed positive $\omega$ the limits are zero and $1/(2[\Phi^{-1}(3/4)]^2)=1.09905\ldots$, respectively.
\end{corollary}
\begin{proof}
The defining equality for $t_*$ and \cref{lem:tail} imply $zt_*\to 2q(a)$. Indeed, every subsequential limit $c\in[0,\infty]$ satisfies $2\bar\Phi(c/2)=1/2+\bar\Phi(a)$, which has a unique finite solution. Substitute in \eqref{eq:critical}, using $m_z/z\to1$. For $0<a<\infty$, strict concavity of $\Phi$ on $[0,a]$ gives $q(a)<a/2$, hence the second limiting ratio is strictly larger.
\end{proof}

When $\omega>0$ and $z\omega\to0$, both ratios diverge and their difference tends to $1/2$. To see this, set $s=z\omega$ and
\[
 B_z(y)=\int_0^y \exp\{-z^2\tan^2(v/(2z))/2\}\,dv
       =y-y^3/24+O(y^5)
\]
uniformly for $z\ge1$ and small $y$. The equation $B_z(zt_*)=B_z(2s)/2$ yields $zt_*=s-s^3/8+O(s^5)$. Substitution of $\cot^2 t=t^{-2}-2/3+O(t^2)$ in \eqref{eq:critical} gives $\tau_{\rm rec}-\tau_{\rm aff}=z^2/(2m_z^2)+O(s^2)$. This expansion for the population thresholds in \eqref{eq:critical} gives no rate for the fluctuations of an individual fit near either threshold.

\paragraph{A fixed number of selections.}
Consider $N$ independent test observations and select the largest $k=\lfloor N\alpha\rfloor$ scores. Compare the estimated normals with the fixed normal in \cref{thm:line11}, using the signed projections as scores. For $1\le k<N$, the conditional mean of the empirical recall gap differs from $\widehat R-R_{\rm fix}$ by at most
\[
 \frac{2}{\sqrt{N\alpha}}+\frac{1}{N\alpha}.
\]
Apply the bound in the proof of \cref{thm:quota15} at $k/N$, then use the $1/\alpha$ Lipschitz bound to replace this rate by $\alpha$. The expected difference under a quota therefore has the same limit as in \eqref{eq:joint} whenever $N\alpha\to\infty$.

\subsection{Unknown orientation and the minimax sample size}\label{sec:minimax}
Suppose $z$ and $\omega$ are known. The unknown parameter is a matrix $U\in\mathbb R^{d\times 2}$ with $U^\top U=I_2$. Replace the two normals in \eqref{eq:two11} by $u_x=U(\cos\omega,x\sin\omega)^\top$. The training data consist of $n$ independent draws of $(X,B)$ given $C=1$. In a simulation we do not observe rejected vectors.

A procedure chooses a unit direction for each group and a decision rule based on the group and the corresponding projection of a fresh vector. Both fitting and selection may use independent randomization. Conditional on the fit, including its randomization, the probability of selecting a fresh observation must equal $\alpha$. Define the minimax recall by
\[
 V_{n,d,z}(\omega)=
 \sup_{\mathcal A}\inf_U \E_U\big[\Rec(D_{\mathcal A})\big].
\]
Here $\mathcal A$ ranges over these procedures and $\E_U$ averages over the training sample and fitting randomness at orientation $U$. Conditional on the fit, $X$ and the observed projection have the same joint law for every $U$.

\begin{theorem}[Minimax bounds]\label{thm:minimax}
Fix $0<\omega\le\pi/4$. Let $d,z\to\infty$ and $n/d\to\tau\in[0,\infty]$. Then $V_{n,d,z}(\omega)\to0$ if $\tau=0$ and $V_{n,d,z}(\omega)\to1$ if $\tau=\infty$. For $0<\tau<\infty$,
\begin{equation}\label{eq:envelope}
 2\bar\Phi\!\left(\frac1{\sqrt{2\tau}}\right)
 \le\liminf V_{n,d,z}(\omega)
 \le\limsup V_{n,d,z}(\omega)
 \le 2\bar\Phi\!\left(\frac12\sqrt{\frac{(2-\tau)_+}{\tau}}\right).
\end{equation}
Here $a_+=\max(a,0)$. For any fixed target recall in $(0,1)$, the minimax number of positive observations is of order $d$.
\end{theorem}

\begin{proof}
The lower bound follows from the sample means. When both groups are represented, recall has the same law for every orientation. The probability of an empty group tends to zero for $\tau>0$, so \cref{thm:joint} applies uniformly for $0<\tau<\infty$. If $n/d\to\infty$, then $z\tan t_x$ tends to zero in probability by the proof of \cref{thm:joint}, so recall tends to one.

For the upper bound, suppose $\tau<2$ and give $U$ the rotation-invariant probability law. The infimum over orientations is at most the average under this law. Fix a group $x$ and let $t_x\in[0,\pi/2]$ be the smaller angle between the selected line and $u_x$.

Condition on the opposite normal $u_{-x}$. With $r=\cos(2\omega)$ and $s=\sin(2\omega)>0$, write
$u_x=r u_{-x}+s v$, where $v$ is uniform on the unit sphere perpendicular to $u_{-x}$. Conditional on the group assignments, the observations from the opposite group carry no information about $v$. Write $T$ for the span of $u_{-x}$ and the $N_x$ observed vectors from group $x$. As a function of $v$ the likelihood is proportional to
\[
 \prod_{i:X_i=x}\one_{\{B_i^\top(r u_{-x}+s v)>z\}}.
\]
Thus, given the data and the opposite normal, the law of $u_x$ is invariant under rotations that fix $T$ pointwise.

Let $b_x$ denote the length of the projection of $u_x$ on $T^\perp$. Projecting both the normal and the selected line onto $T^\perp$ can only decrease the distance between them. Hence
\begin{equation}\label{eq:residual}
 \sin^2 t_x\ge b_x^2(1-L_x^2).
\end{equation}
Here $L_x$ is the inner product of the normalized residual with the normalized projection of the selected direction onto $T^\perp$. Condition also on the independent fitting seed. On $N_x\le d-2$ the residual is nonzero almost surely. If the selected direction projects to zero, normalize the first nonzero projection of a coordinate vector instead. This choice is measurable given the data and $u_{-x}$. Conditional on the sample, $u_{-x}$ and the fitting seed, the residual direction is uniform on the unit sphere of $T^\perp$. The dimension of $T^\perp$ is $d-1-N_x$ almost surely, since the sampling law has a density. Thus the conditional second moment of $L_x$ is $1/(d-1-N_x)$. Set $L_x=0$ for $N_x>d-2$. Since $N_x/d\to\tau/2$ in probability, $L_x=o_{\P}(1)$ uniformly in the procedure.

It remains to calculate $b_x$. Conditional on the frame and group assignments, project the group-$x$ data onto $u_{-x}^\perp$ and take $v$ as the first coordinate. The resulting row matrix has the form $[y,W]$, where
\[
 y_i=sY_i+r\epsilon_i,\qquad Y_i\sim\mathcal L(Y\mid Y>z),\quad Y\sim N(0,1).
\]
The $\epsilon_i$ and the entries of the $N_x\times(d-2)$ matrix $W$ are mutually independent standard normals and are independent of the i.i.d.\ $Y_i$. This follows by resolving $v$ into its components along and perpendicular to $u_x$. On $N_x\le d-2$, least squares gives
\begin{equation}\label{eq:span}
 b_x^2=\frac{s^2}{1+y^\top(WW^\top)^{-1}y},
 \qquad
 y^\top(WW^\top)^{-1}y\ \stackrel{\rm law}{=}\ 
 \frac{\|y\|^2}{\chi^2_{d-N_x-1}} .
\end{equation}
For the first identity minimize $\|e_1-[y,W]^\top w\|^2$ over $w$. For the second, condition on $y$, rotate it onto the first coordinate of the row space $\mathbb R^{N_x}$ and take the Schur complement. The squared length of the first Gaussian row orthogonal to the remaining $N_x-1$ rows has the stated chi-square law. The quadratic form is zero for an empty group.

As $\E Y_i=m_z$ and $\E Y_i^2=1+zm_z$, we have $Y_i/z\to1$ in $L^2$. Thus $\|y\|^2/(dz^2)\to s^2\tau/2$ in probability, also for $\tau=0$, by averaging the $L^1$ errors in $y_i^2/z^2$. The chi-square variable divided by $d$ converges to $1-\tau/2$. It follows that
\[
 \frac{1}{z^2 b_x^2}
 =\frac{1}{s^2z^2}+
 \frac{y^\top(WW^\top)^{-1}y}{s^2z^2}
 \xrightarrow{\P} \frac{\tau}{2-\tau}
\]
on events of probability tending to one. Let $0<c<\sqrt{(2-\tau)/\tau}$, with no upper restriction on $c$ when $\tau=0$. By \eqref{eq:residual} and the union bound, $t_x\ge c/z$ holds simultaneously in both groups with probability tending to one.

Let $q_x$ be the conditional selection rates. On this event, even a decoder that knows the orientation has recall at most
\[
 \frac{J(c/z,q_+)+J(c/z,q_-)}{2\alpha}
 \le \frac{J(c/z,\alpha)}{\alpha}=H_z(c/z),
\]
by angular monotonicity and concavity in the rate, since $q_++q_-=2\alpha$. On the exceptional event recall is at most one, and the probability of this event tends to zero uniformly over all procedures. Apply \cref{lem:tail} and let $c$ increase to the stated endpoint. For $\tau=0$ let $c\to\infty$. For $\tau\ge2$ the bound is one.

For a fixed target in $(0,1)$ choose a small positive ratio at which the upper bound is below the target and a large finite ratio at which the lower bound is above it. More samples can always be discarded, proving the order assertion.
\end{proof}

\paragraph{High recall.}
To bound the miss probability even for $\tau\ge2$, where \eqref{eq:envelope} is inconclusive, we work with finite samples. In each nonempty group $x$, solve
\begin{equation}\label{eq:minnorm}
 w_x=\arg\min_w\{\|w\|^2 \mid B_i^\top w\ge z\ \text{for all }i\text{ with }X_i=x\}.
\end{equation}
Observe along $w_x/\|w_x\|$ and threshold at $z$. Since a fresh projection is standard normal, each group selects mass $\alpha$. Use any fixed unit vector in an empty group.

\begin{proposition}[Minimax miss probability]\label[proposition]{prop:accuracy}
For $d\ge6$, $z\ge1$, $n\ge1$ and $0<\omega\le\pi/4$,
\begin{equation}\label{eq:highrec}
 \frac{1}{64}\min\left\{\frac12,\frac{(d-2)\log 2}{24n}\right\}
 \le 1-V_{n,d,z}(\omega)\le\min\left\{1,\frac{2d}{n+1}\right\}.
\end{equation}
The upper bound holds for the rule \eqref{eq:minnorm}.
\end{proposition}

The proof in \cref{app:accuracy} uses at most $d$ essential constraints per group for the upper bound. For the lower bound we pack nearby rotations and compare the laws of positive observations with a common law assigning mass to both sides of the boundary. This avoids taking relative entropy between laws with different supports.

\paragraph{Relation to learning half-spaces.}
In the usual labeled problem, \citet[Theorem~2.1(ii)]{haussler1994predicting} obtained an expected prediction error of at most $v/(m+1)$ for a realizable class of VC dimension $v$ and $m$ training examples. For fixed confidence, \citet{long1995sample} proved an $\Omega(d/\varepsilon)$ sample lower bound for half-spaces under the uniform law on the unit ball. See also \citet[Theorem~13(1)]{balcan2013active} for homogeneous separators under full-rank log-concave laws.

Here the rule that always predicts a positive label makes no errors under the training law but violates the selection constraint. By \cref{prop:accuracy}, for sufficiently small $\varepsilon>0$, the minimax number of positive observations needed for an expected miss probability of at most $\varepsilon$ is of order $d/\varepsilon$, uniformly in $z\ge1$. One projection per group suffices and the selection probability equals $\alpha$ for every fit. The upper bound uses the support vector argument of \citet[pp.~349--350]{vapnik1974theory}. See also \citet[Section~4.1]{hanneke2021stable}.

\subsection{The minimum-norm rule at proportional sample size}
The sample mean is the Hebb direction for positive examples. The difference between averaging and imposing all training inequalities is familiar from perceptron learning \citep{opper1996statistical}. For high-dimensional margin asymptotics with labeled Gaussian covariates see \citet{montanari2025generalization}. Here conditioning on a positive event leaves one truncated coordinate, whose excess above the threshold is of order $1/z$.

Let $E$ be exponential with mean one and let $G_0$ be an independent standard normal. Write
\[
 M(\kappa,t)=\E[(\kappa+tG_0-E)_+^2],\qquad
 L(\kappa,t)=\E[(\kappa+tG_0)_+] .
\]
\begin{theorem}[Minimum-norm limit]\label{thm:minnorm}
Suppose $d,z\to\infty$, $n/d\to\tau\in(0,\infty)$ and $0<\omega\le\pi/4$ is fixed. There is a unique pair $(\kappa_\tau,s_\tau)$ solving
\begin{equation}\label{eq:overshoot}
 \max_{\kappa\in\mathbb R,\,t\ge0}\big\{\kappa-t^2/2\ \big|\ (\tau/2) M(\kappa,t)\le t^2\big\}.
\end{equation}
The conditional recall of \eqref{eq:minnorm} converges in probability and in mean to $2\bar\Phi(s_\tau/2)$, uniformly in the orientation. Put $t_0=2\Phi^{-1}(3/4)$ and let $\kappa_0$ be the unique root of $M(\kappa_0,t_0)=t_0^2 L(\kappa_0,t_0)$. The limiting recall exceeds $1/2$ exactly when
\[
 \tau>\tau_0=\frac{2}{L(\kappa_0,t_0)}=0.8132534\ldots .
\]
\end{theorem}

In \cref{app:minnorm} we first test feasibility at a prescribed distance from the true normal. The term $tG_0$ comes from the noise perpendicular to the normal and $E$ from the rescaled excess along it. Each group receives asymptotically half the positives.

\begin{figure}[htb]
\centering
\includegraphics[width=.94\linewidth]{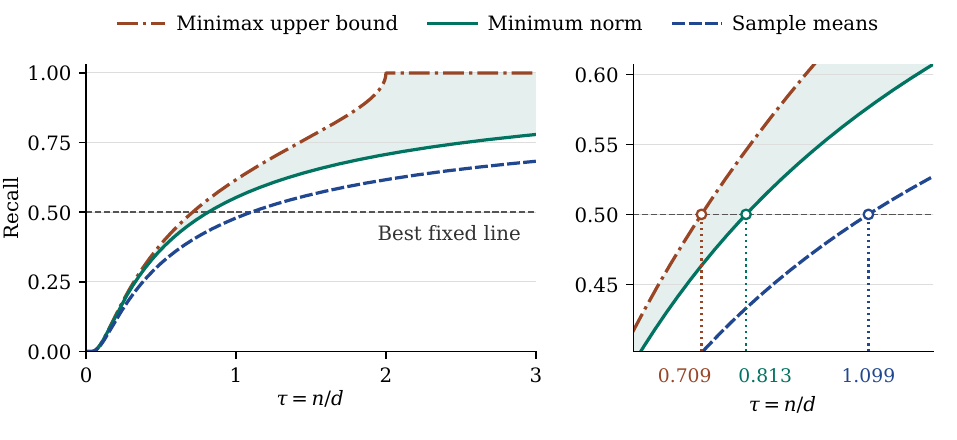}
\caption{Rare-event limit at fixed angular separation. The shaded region bounds the minimax recall. The right panel shows where the three curves cross the fixed-line limit $1/2$. From left to right, the crossings correspond to the upper bound, the minimum-norm rule and the sample means.}
\label{fig:minimax}
\end{figure}

The best fixed line has limiting recall $1/2$ (see \cref{fig:minimax}). For a strictly positive limiting gain uniformly over all orientations, $\tau>2/(1+t_0^2)=0.70928\ldots$ is necessary by \eqref{eq:envelope}, and $\tau>\tau_0$ is sufficient by \cref{thm:minnorm}. The value $1.09905\ldots$ in \cref{cor:thresholds} applies to the group means.

\begin{corollary}[Comparison with the group means]\label[corollary]{cor:comparison}
Under the assumptions of \cref{thm:minnorm}, we have $s_\tau^2<\kappa_\tau<2/\tau$. In particular, for every $0<\tau<\infty$ the limiting recall of the minimum-norm rule is strictly larger than that of the group means,
\[
  2\bar\Phi(s_\tau/2)>2\bar\Phi(1/\sqrt{2\tau}).
\]
\end{corollary}
\begin{proof}
Put $s=s_\tau$, $\kappa=\kappa_\tau$, $Y=\kappa+sG_0$ and $W=(Y-E)_+$. By \cref{app:minnorm}, $s>0$ and the first-order condition gives $\E W^2=s^2L(\kappa,s)$. Since equality holds in the constraint in \eqref{eq:overshoot}, we have $L(\kappa,s)=2/\tau$. Integration with respect to $E$ yields
\[
 L(\kappa,s)=\E W+\P(Y>E).
\]
Gaussian integration by parts gives
\[
 \E W^2=\E[(Y-E)W]=\kappa\E W+s^2\P(Y>E)-\E[E W].
\]
Thus $(\kappa-s^2)\E W=\E[E W]>0$. Moreover, $\kappa=\E Y<\E Y_+=L(\kappa,s)$, since $\P(Y<0)>0$. The assertion now follows from \cref{thm:joint,thm:minnorm}.
\end{proof}

\section{Partial pooling across groups}\label{sec:opt17}
The normals in \eqref{eq:two11} differ only along $e_2$. If that line is known, we can estimate the orthogonal component from both groups together. More generally, let $X$ be uniform on $g\ge2$ groups and independent of $B\sim N(0,I_d)$. In group $j$ the event is $u_j^\top B>z$, where $\|u_j\|=1$. Write $\bar u=g^{-1}\sum_j u_j$. We call the span of the differences $u_j-\bar u$ the \emph{contrast space}.

Form the pooled mean $\bar B$ and group means $\bar B_j$ from $n$ independent positive observations. For an orthogonal projector $Q$ common to all groups, let $\widehat u_j$ be the unit vector obtained by normalizing
\[
 \bar B+Q(\bar B_j-\bar B).
\]
Use a fixed unit vector for an empty group or a zero estimate. On a fresh draw in group $j$, select if $\widehat u_j^\top B>b$. The event probability $\alpha=\bar\Phi(z)$ and selection rate $\beta=\bar\Phi(b)$ may differ. For a bivariate standard normal pair $(Y,Z)$ with correlation $r$, put $h(r)=\P(Z>b\mid Y>z)$. Thus $h(\cos t)=H_z(t)$ when $b=z$.

Adding a direction to the range of $Q$ preserves an extra component of each contrast at the cost of estimating that component separately in every group. The balance depends on the curvature of $h$. Define
\begin{equation}\label{eq:curvature19}
 \chi_*=\sup_{0<r<1}\left\{
 zb\,\frac{r(1-r)}{1+r}-\frac{(z-b)^2r^2}{1-r^2}-2r^2
 \right\}.
\end{equation}

\begin{theorem}[Optimal contrast subspace]\label{thm:optimal17}
Fix $g\ge2$, $z$ and $b$, and put $m=m_z=\phi(z)/\bar\Phi(z)$. Let $n,d\to\infty$ with $n/d\to\tau\in(0,\infty)$. The normals may vary with $d$. Choose $Q$ independently of the fitting sample. If $\chi_*\le2$, the largest limiting expected recall among the projected sample means above is
\[
 h\big((1+1/(\tau m^2))^{-1/2}\big).
\]
A sequence attains it precisely when, in probability,
\[
 \operatorname{rank}(Q)/d\to0,\qquad
 \sum_j\|(I-Q)(u_j-\bar u)\|^2\to0 .
\]
If $\chi_*>2$, for each $g\ge2$ there are $g$ groups with two distinct normals and a ratio $\tau$ for which a line tilted away from the contrast gives strictly greater limiting recall than the contrast line. At $z=b$ the condition for universal optimality is $z^2\le 2(1+\sqrt5)\sqrt{2+\sqrt5}$.
\end{theorem}

The contrast projector has rank at most $g-1$ and satisfies both limits. We may add $o(d)$ directions. We assume throughout this comparison that the projector is given or estimated independently. For $z=b>0$ the cutoff is $z\simeq3.650$, or $\alpha\simeq1.31\times10^{-4}$. Below this probability the contrast space can be suboptimal at fixed thresholds. The theorem gives no optimality guarantee in the joint limit of \cref{sec:rare}.

We can nevertheless compute the limiting recall when only the line spanned by $u_+-u_-$ is known. Let $Q$ project onto this line and take $b=z$.

\begin{proposition}[A known contrast line]\label[proposition]{prop:known}
Fix $0<\omega\le\pi/4$ and let $n/d\to\tau\in(0,\infty)$ as $n,d\to\infty$. For fixed $z>0$ the rule halves both ratios in \eqref{eq:critical}. If $z\to\infty$, its recall converges in probability to $2\bar\Phi(1/(2\sqrt{\tau}))$. In particular, for $q=\Phi^{-1}(3/4)$ and
\[
 \frac{1}{4q^2}<\tau\le\frac{2}{1+4q^2},
\]
the rule beats the optimal fixed line by a positive limiting margin uniformly over orientations. Without the contrast line, no procedure in the model of \cref{thm:minimax} can guarantee such a margin.
\end{proposition}
\begin{proof}
Work in the coordinates of \eqref{eq:two11}. The first component uses all observations and the second uses group $x$ alone. Conditional on both counts being positive, their expectations are $m_z\cos\omega$ and $xm_z\sin\omega$. The variances are bounded by $1/n$ and $1/N_x$, since the variance of a truncated normal is at most one. Thus the in-plane estimate before normalization is $m_z u_x+o_{\P}(1)$. Off the plane its squared norm has law $\chi^2_{d-2}/n$ and tends to $1/\tau$. It follows that $m_z\tan t_x\to1/\sqrt{\tau}$ in probability. For fixed $z$ compare with \cref{prop:ratios11}. Use $m_z/z\to1$ and \cref{lem:tail} as $z$ tends to infinity. When both groups are represented the calculation is invariant under a common rotation, and the probability of an empty group tends to zero uniformly in the orientation. Recall exceeds $1/2$ in the limit for $\tau>1/(4q^2)=0.54952\ldots$, while \cref{thm:minimax} gives the impossibility assertion.
\end{proof}

If instead $Q$ projects onto the line spanned by the empirical difference $\bar B_+-\bar B_-$, each $\bar B_x-\bar B$ already lies on that line. We recover the two original group means. \Cref{app:learn17,app:bias19} treat selection from a prescribed list and the cost of estimating unnecessary directions.

\subsection{A moment bound for pooled directions}\label{app:opt17}

For the rest of this section write $\langle a_j\rangle=g^{-1}\sum_j a_j$. Let $k=\operatorname{rank}(Q)$ and put
\[
 v_j=Qu_j+(I-Q)\bar u,\quad
 L_Q=\langle\|u_j-v_j\|^2\rangle,\quad
 \nu_k=\frac{d+(g-1)k}{nm^2}=\nu_0(1+x),\quad x=\frac{(g-1)k}{d}.
\]
Since all groups have equal prevalence, recall conditional on the fitted directions is $R_Q=\langle h(u_j^\top\widehat u_j)\rangle$. We estimate each component in the range of $Q$ from about $n/g$ observations and each orthogonal component from all $n$. This accounts for the two terms in $\nu_k$. Applying \cref{thm:learn17} to a singleton list with $\delta=1/n$ gives
\begin{equation}\label{eq:proxy17}
 R_Q=\mathcal H(Q)+o_{\P}(1),\qquad
 \mathcal H(Q)=\left\langle h\left(\frac{u_j^\top v_j}{\sqrt{\|v_j\|^2+\nu_k}}\right)\right\rangle .
\end{equation}
The error tends to zero in mean absolute value by boundedness. Neither the normals nor $k/d$ need have limits.

By orthogonality, $\langle\|v_j\|^2\rangle=1-L_Q$. When recall is no longer concave in the squared signal strength, we also need a bound on the third moment.
\begin{lemma}\label[lemma]{lem:cubic19}
For every collection of unit normals and orthogonal projector $Q$,
\[
 \langle\|v_j\|^3\rangle\le 1-L_Q^{3/2}.
\]
\end{lemma}
\begin{proof}
Set $a_j=\|(I-Q)u_j\|$ and $c=\|(I-Q)\bar u\|$. Then $\langle a_j\rangle\ge c$ and $\|v_j\|^2=1+c^2-a_j^2$. For $0\le a,c\le1$ write $s=\sqrt{1+c^2-a^2}$. Factoring the gap from the tangent at $a=c$ gives
\[
 1+3c(c-a)-s^3=(a-c)^2
 \left\{\frac32-\frac{(s+1/2)(a+c)^2}{(1+s)^2}\right\}.
\]
The expression in braces is at least $|a-c|$. Indeed $(s+1/2)/(1+s)^2$ decreases in $s$. If $a\ge c$ use $s\ge c$ and $a+c\le1+c$ to obtain $1-c$. If $a<c$ use $s\ge1$ and $a+c\le2-|a-c|$ to obtain $3/2-3(2-|a-c|)^2/8\ge|a-c|$. Put $y=\langle(a_j-c)^2\rangle$. Since $L_Q=y+2c(\langle a_j\rangle-c)\le1$, averaging gives
\[
 1-\langle\|v_j\|^3\rangle
 \ge y^{3/2}+\tfrac32(L_Q-y)\ge L_Q^{3/2}.
\]
The last step uses the derivative bound for $t^{3/2}$ on $[0,1]$.
\end{proof}

\subsection{Curvature of the recall function}
For $-1<r<1$ the derivative of the bivariate normal density in $r$ equals its mixed spatial derivative \citep{plackett1954reduction}. Integrating over the two tails gives
\[
 h'(r)=\frac{\exp\{-zb/(1+r)-(z-b)^2/[2(1-r^2)]\}}{2\pi\alpha\sqrt{1-r^2}},
 \qquad \alpha=1-\Phi(z).
\]
A polynomial times a Gaussian dominates the derivatives on compact correlation intervals. Write $\chi(r)$ for the expression inside the braces in \eqref{eq:curvature19}. For $\nu>0$ and $p\ge2$ put $F_\nu(t)=h(\sqrt{t/(t+\nu)})$ and $\Psi_\nu(s)=F_\nu(s^{2/p})$. With $t=s^{2/p}>0$ and $r=\sqrt{t/(t+\nu)}$, logarithmic differentiation gives
\[
 2t F_\nu''(t)/F_\nu'(t)=\chi(r)-1,\qquad
 s\Psi_\nu''(s)/\Psi_\nu'(s)=(1+\chi(r)-p)/p .
\]

\begin{figure}[!tbp]
\centering
\includegraphics[width=.97\linewidth]{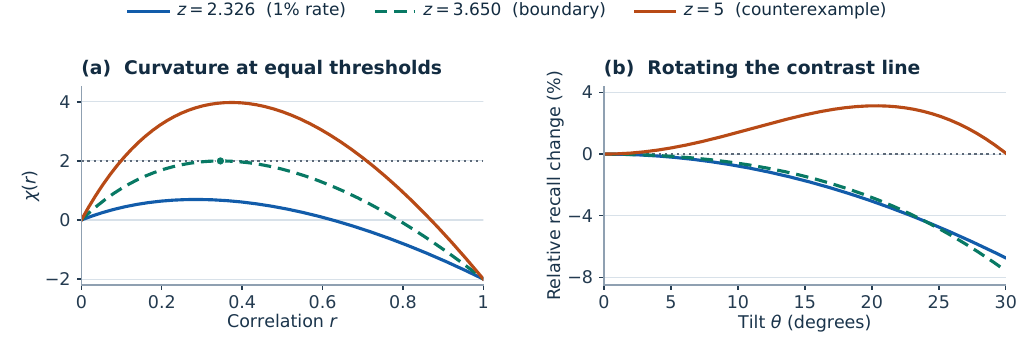}
\caption{Sharpness of the threshold condition. (a) At the critical value of $z=b$ the curve touches $2$. (b) With $\rho=1/2$ and $1/(\tau m^2)=8$, we rotate the line from $e_2$ toward $e_1$. Each curve shows the percentage change relative to its own recall at zero tilt. At $z=5$ the relative gain at $20^\circ$ is about $3.1\%$, starting from a recall of only $0.027\%$.}
\label{fig:sharp19}
\end{figure}

\begin{proof}[Proof of \cref{thm:optimal17}]
Suppose $\chi_*\le2$. Take $p=\max(2,1+\chi_*)\le3$. Then $\Psi_\nu$ is increasing and concave, including at zero by continuity. By Cauchy--Schwarz and Jensen,
\begin{equation}\label{eq:envelope17}
 \mathcal H(Q)\le
 \left\langle F_{\nu_k}(\|v_j\|^2)\right\rangle
 \le\Psi_{\nu_0}\left(\frac{\langle\|v_j\|^p\rangle}{(1+x)^{p/2}}\right)
 \le F_{\nu_0}(1).
\end{equation}
For the last step, interpolate the second and third moments by H\"older to get
$\langle\|v_j\|^p\rangle\le (1-L_Q)^{3-p}(1-L_Q^{3/2})^{p-2}$, omitting factors of exponent zero.

The tangent at one now gives
\begin{equation}\label{eq:loss19}
 F_{\nu_0}(1)-\mathcal H(Q)\ge
 \frac{2F'_{\nu_0}(1)}{p(1+x)}
 \big\{ x+(3-p)L_Q+(p-2)L_Q^{3/2}\big\},
\end{equation}
since the weighted arithmetic--geometric mean inequality gives $\langle\|v_j\|^p\rangle\le1-(3-p)L_Q-(p-2)L_Q^{3/2}$ and $(1+x)^{p/2}\ge1+x$. As $F'_{\nu_0}(1)$ tends to a positive constant and $x\le g-1$, optimality in expectation forces $L_Q,x\to0$ in probability. Conversely, $L_Q\to0$ forces every $v_j-u_j$ to vanish for fixed $g$. With $x\to0$, \eqref{eq:proxy17} gives the claimed limit. The contrast projector has $L_Q=0$ and $k\le g-1$.

To see why the condition is necessary for a uniform result (\cref{fig:sharp19}), take $r$ with $\chi(r)>2$ and choose $\tau$ so that $1/(\tau m^2)=r^{-2}-1$. Use two normals $u_\pm=\sqrt{1-\rho^2}\,e_1\pm\rho e_2$ and tilt the contrast line toward $e_1$ by $\theta$. Write $a=1-\rho^2\sin^2\theta$ and $w=\rho\sqrt{1-\rho^2}\sin\theta\cos\theta$. The limiting correlations in \eqref{eq:proxy17} are
\[
 r_\pm(\theta)=\frac{a\pm w}{\sqrt{a\pm2w+r^{-2}-1}} .
\]
At $\theta=0$ their derivatives are $\pm r\rho\sqrt{1-\rho^2}(1-r^2)$ and their second derivatives are both $r\rho^2[-2+r^2+(1-\rho^2)(-2r^2+3r^4)]$. Since $r(1-r^2)h''/h'=\chi(r)+3r^2$, mean recall is
\[
 h(r)+\frac{\rho^2 r h'(r)}2
 \left[(1-r^2)\{\chi(r)-2\}-\rho^2\{r^2+(1-r^2)\chi(r)\}\right]\theta^2+o(\theta^2).
\]
Fix $\rho>0$ sufficiently small. The coefficient is positive, so a small fixed tilt improves on the contrast. For instance $z=b=5$, $r=1/3$ and $\rho=1/2$ give coefficient $89h'(1/3)/2592$.

For any $g$, assign $u_+$ and $u_-$ arbitrary positive multiplicities summing to $g$. Write $c_j=\pm\rho$ for the second coordinate of $u_j$, $\delta_j=c_j-\langle c_j\rangle$ and $\sigma^2=\langle\delta_j^2\rangle>0$. For the same tilt,
\[
 x_j=u_j^\top(v_j-u_j)=\delta_j\sin\theta
  \big(\sqrt{1-\rho^2}\cos\theta-c_j\sin\theta\big),\qquad
 y_j=\|v_j-u_j\|^2=\delta_j^2\sin^2\theta .
\]
Group $j$ contributes $h((1+x_j)/\sqrt{r^{-2}+2x_j+y_j})$. Its Taylor expansion through order $\theta^2$ involves only $1,x_j,y_j,x_j^2$. Since $\langle c_j\delta_j\rangle=\sigma^2$, we have $\langle x_j\rangle=-\langle y_j\rangle=-\sigma^2\sin^2\theta$ and $\langle x_j^2\rangle=(1-\rho^2)\sigma^2\theta^2+o(\theta^2)$. Hence the quadratic coefficient above is multiplied by $\sigma^2/\rho^2$ and remains positive.
\end{proof}

\paragraph{Explicit thresholds.} When $z=b$, the cutoff for $z^2$ is $\min_{0<r<1}2(1+r^2)(1+r)/[r(1-r)]$. The derivative vanishes only at $r+r^{-1}=1+\sqrt5$, giving $2(1+\sqrt5)\sqrt{2+\sqrt5}$. For unequal thresholds the simple sufficient condition $zb\le3+2\sqrt2$ gives $\chi_*\le1$, since $\max r(1-r)/(1+r)=3-2\sqrt2$. This covers $\alpha=.01$ and $\beta\in[.008,.012]$.

\subsection{Loss at the critical threshold}
At $\chi_*=2$ the exponent $3/2$ in \eqref{eq:loss19} is sharp. Take an interior maximizer $r$ and the two-group limit above. Set $\sin\theta=\rho$, so $L_Q=\rho^4$, $a=1-\rho^4$ and $w=\rho^2(1-\rho^2)$. The mean $M(a,w)$ of $h(r_\pm)$ is smooth and even in $w$. At $(1,0)$ direct differentiation gives $2M_a=r h'(r)(2-r^2)=M_{ww}$ since $\chi(r)=2$. Hence, as $\rho\downarrow0$ after the proportional limit,
\[
 h(r)-M(a,w)=M_a(1,0)(\rho^4-w^2)+O(\rho^8)
 =r h'(r)(2-r^2)L_Q^{3/2}+O(L_Q^2).
\]
The remainder follows by expanding in $a-1$ and $w^2$. No uniform linear lower bound in $L_Q$ can hold here.

\paragraph{Other criteria.}
For affine gain divided by $\phi(z)^2$, replace $h(r)$ by $r^2$ in \eqref{eq:proxy17}. The Cauchy--Schwarz inequality and the concavity of $t/(t+\nu)$ give the same optimality criterion without a threshold restriction. In \eqref{eq:two11}, retaining the contrast with $k/d\to\gamma$ gives angle $\arctan(\sqrt{(1+\gamma)/\tau}/m)$, hence the factor $(1+\gamma)/2$ in \cref{prop:slope13}.

The scores on fresh observations are standard normal conditional on the fit. By \cref{app:quota15}, the expected difference of two recalls under a top-$K$ rule on $N$ fresh paths tends to the population difference for $N\to\infty$, $K/N\to\beta$. The finite-batch ordering can differ.

\section{One projection for a general event}\label{sec:recall8}
Projection onto the normal of a half-space gives perfect recall at the matching rate. For a general event the first conditional moment still determines the best affine predictor. To compare recalls, we bound how closely a fixed observation can reproduce an adaptive decision.

\subsection{The observation space}\label{sec:adaptstar}
Let $(Z_k)_{k\in\mathcal H}$ be an isonormal Gaussian process on a separable real Hilbert space $\mathcal H$. Thus the family is centered Gaussian with $\E[Z_kZ_l]=\langle k,l\rangle$. Let $X$ take values in a standard Borel space and be independent of the family. In finite dimensions $Z_k=k^\top B$. For an $X$-measurable unit vector $K_X$ and an orthonormal basis $(e_i)$, define $Z_K=\sum_i\langle K_X,e_i\rangle Z_{e_i}$ in $L^2$. The isometry makes this definition independent of the basis. Given $X$, the observation is standard normal.

Put $p(X)=\E[C\mid X]$ and define $g_X$ by
\begin{equation}\label{eq:generic}
 \langle g_X,k\rangle =\E[(C-p(X))Z_k\mid X].
\end{equation}
Conditional Bessel's inequality bounds the sum of squared coefficients in any orthonormal basis by $p(X)(1-p(X))$. Thus $g_X$ exists, is measurable, and \eqref{eq:generic} extends to $k=K_X$ by approximation. The best affine predictor on this line is $p(X)+\langle g_X,K_X\rangle Z_K$.

Fix a nonzero closed subspace of admissible directions. Write $m$ for the orthogonal projection of $g_X$ onto this subspace and set $A=\E[m\otimes m]$, where $(u\otimes v)w=\langle v,w\rangle u$. The operator $A$ is positive and of trace class, with $\operatorname{tr}(A)=\E\|m\|^2$. We measure affine gain by the decrease in mean squared error relative to $p(X)$.

\begin{proposition}[Affine gain]\label[proposition]{thm:adaptstar}
The optimal adaptive and fixed gains are $\operatorname{tr}(A)$ and $\lambda_1(A)$, respectively. For any admissible direction $K_X$ the gain is
$\operatorname{tr}(A)-\E\,\mathrm{dist}^2(m,\mathbb R K_X)$.
\end{proposition}
\begin{proof}
A fixed unit vector $k$ gives gain $\langle Ak,k\rangle$, whose maximum is the largest eigenvalue $\lambda_1(A)$. Given $X$, the gain on a chosen line is $\langle m,K_X\rangle^2$. The line through $m$ attains $\|m\|^2$ when $m\ne0$. At zero any admissible line suffices. The formula for the loss follows by orthogonality.
\end{proof}

\subsection{A lower bound on the recall advantage}
Conditional on the fit, a decision in $\mathcal F_{\rm fix}(\beta)$ selects a fraction $\beta$ of the population using $X$, a fixed projection $Z_k$ and randomization independent of the path and label. We allow any unit $k$ in $\mathcal H$, even outside the span of the fitted basis. In the application to diffusion paths, $X$ records the information available at launch.

\begin{theorem}[A fitted adaptive decision]\label{thm:fitted6}
Let $D_a=d(X,Z_K)$ be a binary decision of mass $\beta$, where $K_X\in\mathcal H$ is a unit direction chosen at launch. Set $a_X=\P(D_a=1\mid X)$ and $v=\beta(1-\beta)$. Define
\begin{align*}
 Q_a&=\E[a_X(1-a_X)K_X\otimes K_X],\\
 \delta_a&=\operatorname{tr}(Q_a)-\lambda_1(Q_a),\\
 \Lambda_\beta(u)&=v-\sqrt{v(v-u)} .
\end{align*}
For any binary label $C$ of prevalence $\alpha>0$,
\begin{align}
 &\alpha\left(\Rec(D_a)-\sup_{D\in\mathcal F_{\rm fix}(\beta)}\Rec(D)\right)\nonumber\\
 &\hspace{8mm}\ge \Lambda_\beta(\delta_a)-\P(C\ne D_a).
 \label{eq:fitted6}
\end{align}
\end{theorem}
\begin{proof}
Given $X$, expand $D_a-a_X$ in orthonormal Hermite polynomials of $Z_K$. By the Gaussian generating function, conditioning on $Z_k$ multiplies its degree-$j$ coefficient by $\langle K_X,k\rangle^j$. Summing the squares for $j\ge1$ bounds the explained variance given $X$ by $a_X(1-a_X)\langle K_X,k\rangle^2$. This is the rank-one case of Gebelein's inequality \citep[Theorem~2.3]{nourdin2019gebelein}. Hence
\[
 \operatorname{Var}(\E[D_a\mid X,Z_k])
 \le \operatorname{Var}(a_X)+\langle Q_a k,k\rangle\le v-\delta_a,
\]
since $\operatorname{Var}(a_X)=v-\operatorname{tr}(Q_a)$. Independent randomization leaves the conditional mean unchanged. For any decision $D$ on the fixed line at rate $\beta$, Cauchy--Schwarz gives $\E[D_aD]\le\beta^2+\sqrt{v(v-\delta_a)}$. Thus $\E[D_a(D_a-D)]\ge\Lambda_\beta(\delta_a)$. Replacing $D_a$ in the first factor by $C$ costs at most $\P(C\ne D_a)$.
\end{proof}

Only launches with $0<a_X<1$ contribute to $Q_a$. At $\alpha=\beta$ the disagreement is $2\alpha(1-\Rec(D_a))$ and $\Lambda_\beta\le\beta(1-\beta)$. For the right side of \eqref{eq:fitted6} to be positive at rate $.01$, recall must exceed $50.5\%$. Suppose further that the fitted directions lie in a space of dimension $\ell$. Since $\operatorname{tr}(Q_a)\le v$ and $\lambda_1(Q_a)\ge\operatorname{tr}(Q_a)/\ell$, positivity requires
\[
 \Rec(D_a)>1-\tfrac12(1-\beta)(1-\ell^{-1/2}).
\]
For $\alpha=\beta=.01$ and $\ell=33$ the threshold exceeds $59.1\%$. Below this level a fitted rule can still outperform a particular fixed competitor.

As an example of \eqref{eq:fitted6}, let $B\sim N(0,I_4)$ and independently choose $X$ uniformly from $\{1,2,3,4\}$. Take
\begin{equation}\label{eq:example8}
 C=\one_{\{B_X>z\}},\qquad 1-\Phi(z)=.01 .
\end{equation}
Here $g_X=\phi(z)e_X$ and the affine gap is $3\phi(z)^2/4$. Observing the selected coordinate gives $D_a=C$ and $\beta=\alpha=.01$. Then $a_X=\beta$, and $Q_a$ has four equal nonzero eigenvalues $v/4$. Substitution into \eqref{eq:fitted6} gives
\[
 \sup_{D\in\mathcal F_{\rm fix}(\beta)}\Rec(D)
 \le \beta+(1-\beta)/2=.505 .
\]
The same bound holds for the two-sided event $\{|B_X|>\Phi^{-1}(.995)\}$. Here symmetry gives $g_X=0$ and the adaptive rule still has perfect recall.

\subsection{Upper-tail decisions}
Reversing a direction leaves its affine gain unchanged and exchanges the two tails. For an upper-tail rule we therefore keep the sign of the moment in \eqref{eq:generic}. Write $\mathcal J(p)=\phi(\Phi^{-1}(p))$, extended by zero at both endpoints.

\begin{proposition}[Oriented moment]\label[proposition]{prop:orient8}
Choose $q=q(X)\in[0,1]$ with $\E q=\beta$. Let $D_q=\one_{\{Z_K\ge\Phi^{-1}(1-q)\}}$, with $D_q=q$ at $q=0,1$. With $p=p(X)$ and $u_X=\langle g_X,K_X\rangle_{\mathcal H}$,
\[
 \P(C\ne D_q)\le
 2\E\sqrt{\mathcal J(p)(\mathcal J(p)-u_X)}+\E|p-q|.
\]
\end{proposition}
Indeed, for $0<p<1$ and $z_p=\Phi^{-1}(1-p)$,
\[
 \mathcal J(p)-u_X=\E[|Z_K-z_p|\one_{\{C\ne D_p\}}\mid X].
\]
At fixed conditional error the right side is smallest when the errors occupy the two slabs adjacent to $z_p$. Integrating over these slabs gives the first term of the bound, and changing the conditional rate from $p$ to $q$ costs at most the second (\cref{app:orient8}).

\subsection{The optimal decision given all Gaussian coordinates}
Let $\mathcal W$ be the $\sigma$-field generated by the Gaussian coordinates. Put $\eta=\E[C\mid X,\mathcal W]$. Suppose for some $c\in[0,1]$ that $F=\one_{\{\eta>c\}}$ has mass $\beta$ with $\P(\eta=c)=0$. This is the optimal full-information decision at that mass \citep[Proposition~1]{clemencon2007ranking}.
When $F=d(X,Z_K)$ for some unit direction $K_X$, write $Q_F,\delta_F$ for the quantities in \cref{thm:fitted6} with $D_a=F$.

\begin{theorem}[Nonlinear recall at a fixed rate]\label{thm:bayes6}
If one adaptive projection implements $F$ and the cutoff has no ties, then
\[
 \Rec(F)>\sup_{D\in\mathcal F_{\rm fix}(\beta)}\Rec(D)
 \quad\Longleftrightarrow\quad \delta_F>0.
\]
\end{theorem}
\begin{proof}
For any $D\in\mathcal F_{\rm fix}(\beta)$, equality of the two selection rates and independence of the private randomness give
\[
 \alpha\{\Rec(F)-\Rec(D)\}
 =\E[(\eta-c)(F-D)]=\E[|\eta-c|\one_{\{F\ne D\}}].
\]
Applying \cref{thm:fitted6} with $F$ as both label and decision gives $\P(F\ne D)\ge 2\Lambda_\beta(\delta_F)$. If $\delta_F>0$, take $\epsilon>0$ such that $\P(|\eta-c|\le\epsilon)<\Lambda_\beta(\delta_F)$. The last expectation is then at least $\epsilon\Lambda_\beta(\delta_F)$, uniformly in $D$.

Conversely, if $\delta_F=0$, take a leading unit eigenvector $k$ of $Q_F$, arbitrary when $Q_F=0$. Writing $a_X=\P(F=1\mid X)$, we have
$\E[a_X(1-a_X)(1-\langle K_X,k\rangle^2)]=0$.
Where $0<a_X<1$ this forces $K_X=\pm k$ almost surely, with the sign known from $X$. Elsewhere $X$ determines $F$. In either case the fixed observation suffices.
\end{proof}
\Cref{app:posterior19} gives a quantitative version for approximate decisions.

This comparison concerns a single path. In the experiments we select a fixed number of paths from each batch. For two rankings, \cref{thm:quota15} expresses the expected recall gap as a positively weighted integral of the population gap over the random cutoff.

\subsection{The value of an additional coordinate}\label{sec:width}
For nested subspaces of dimensions $1\le d<D$, write the two projections of $g_X$ as $m_d$ and $m_D=(m_d,h)$ in an adapted orthonormal basis. Let $\Delta_d=\operatorname{tr}(A_d)-\lambda_1(A_d)$, where $A_d=\E[m_d\otimes m_d]$. Let $R_d^{\rm ad}$ and $R_d^{\rm fix}$ denote the optimal recalls with one adaptive or fixed line, respectively, and arbitrary decoders given $X$.

\begin{proposition}[Spatial width and recall]\label[proposition]{prop:width13}
For nested observations,
\[
 0\le\Delta_D-\Delta_d\le\E\|h\|^2 .
\]
For each $2\le d<D$ and $\alpha=\beta\in(0,1/2)$ there is an event with $\Delta_D=\Delta_d>0$ for which
\[
 R_d^{\rm ad}>R_d^{\rm fix},\qquad R_D^{\rm ad}=R_D^{\rm fix}.
\]
\end{proposition}

It suffices to use three independent standard normals and an independent uniform $X\in\{1,2\}$ (\cref{app:width13}). An independent, unobserved coin toss selects $B_X$ with probability $a\in(0,1/2)$ and $B_3$ otherwise. The event is that the chosen coordinate exceeds $z=\Phi^{-1}(1-\alpha)$. On the first two axes only the $B_X$ branch is informative. By \cref{thm:line11} the recall advantage is $a(1-\alpha)/2$. Once $B_3$ is available its upper tail is optimal even with full knowledge of $(X,B)$. At $a=.2$ and $\alpha=.01$, the optimal fixed and adaptive recalls rise from $10.9\%$ and $20.8\%$ to a common $80.2\%$. In both spaces the affine gap is $\phi(z)^2a^2/2$. With exactly 1,000 selections in 100,000 trials, the advantage in expected hits is at least 83 on two axes and at most 16 on three (\cref{app:width13}).

\section{Brownian observations of a terminal event}\label{sec:mass}
A diffusion starts at time $s$. To predict whether it lies in a given set at time $t$, we may observe part of its initial state and one linear functional of the driving Brownian motion. We determine the optimal functional for affine prediction and estimate it from trajectories ending in the set. As \cref{app:symmetric6} illustrates, a direction maximizing affine gain need not maximize recall.

Partial observations of the noise are often used to approximate solutions of SDEs \citep{mullergronbach2004optimal,foster2020polynomial}. The choice of increments or integrals also arises in the design of diffusion solvers \citep{gonzalez2023seeds,lu2025dpmsolverpp} and in the approximation of stochastic flows and It\^o maps \citep{mccallum2026strong,pan2026ito,blasingame2026improved}. For a binary event a single coordinate may suffice even when most of the state remains undetermined.

\subsection{The martingale of a terminal event}
Studies of reverse diffusion have examined when sample features become discernible \citep{raya2023spontaneous,biroli2024dynamical,li2024critical,sclocchi2025phase}. We study the conditional probability of a terminal event and use the energy convention of \citet{gim2017conservativeness}. \Cref{app:lifetime} treats the form and the correction for killing. For martingale representations under weaker hypotheses see \citet{zhu2012bsde}.

Let $W$ be a $d_0$-dimensional Brownian motion on $[s,t]$ with respect to $(\cF_r)$. Suppose the $\mathbb R^m$-valued process $Y$ is Markov in this filtration and solves
\[
 dY_r=b_r(Y_r)\,dr+\Sigma_r(Y_r)\,dW_r .
\]
Write $T_{r,t}$ for its transition operators and $L_r$ for its generator. We assume conservativeness, i.e., $T_{r,t}\one=\one$ for $s\le r\le t$. On smooth test functions
\[
 2\Gamma_r(u,u)=L_r(u^2)-2uL_ru
                 =|\Sigma_r^\top\nabla u|^2 .
\]
For a terminal set $A$ put $C=\one_A(Y_t)$ and $h_r=T_{r,t}\one_A$. By the Markov property, $H_r=h_r(Y_r)=\E[C\mid\cF_r]$. Assume that $h$ solves $(\partial_r+L_r)h_r=0$, that It\^o's formula applies in the interior and that $H$ tends in $L^2$ to $H_s$ as $r\downarrow s$ and to $C$ as $r\uparrow t$. The backward equation cancels the drift in It\^o's formula. The isometry on interior intervals and the $L^2$ limits at the endpoints give
\begin{align}
 C-H_s&=\int_s^t\xi_r^\top dW_r,\quad
 \xi_r=\Sigma_r(Y_r)^\top\nabla h_r(Y_r),\nonumber\\
 \E\operatorname{Var}(C\mid Y_s)
 &=2\E\int_s^t\Gamma_r(h_r,h_r)(Y_r)\,dr .\label{eq:dir8}
\end{align}
The variance depends only on $|\xi_r|$, but the choice of direction requires the vector $\xi_r$ itself.

\subsection{Projection at the initial time}\label{sec:fit}
Let $X$ denote the information available at launch, given by a Borel function of $Y_s$. At time $s$ the observer chooses an $X$-measurable unit kernel $k_X$ in $\mathcal H=L^2([s,t];\mathbb R^{d_0})$ and observes
\[
 Z_k=\int_s^t k_X(r)^\top dW_r,\qquad Z_k\mid X\sim N(0,1).
\]
Set $p(X)=\E[C\mid X]$. Since $\E[Z_k\mid Y_s]=0$, the term $H_s-p(X)$ has zero conditional covariance with $Z_k$ given $X$. Multiplying the first line of \eqref{eq:dir8} by $Z_k$ and applying the conditional isometry yields
\begin{align}
 \E[(C-p(X))Z_k\mid X]
 &=\langle g_X,k_X\rangle_{\mathcal H},\label{eq:projection8}\\
 g_X(r)&=\E[\xi_r\mid X].\nonumber
\end{align}
The conditional expectation $g_X=\E[\xi\mid X]$ in $\mathcal H$ is precisely the field in \eqref{eq:generic}. The pointwise formula holds for almost every $r$. By \cref{thm:adaptstar}, the best adaptive affine gain in $\mathcal H$ is $G_{\rm ad}=\E\|g_X\|_{\mathcal H}^2$. The remainder of the energy in \eqref{eq:dir8} is $\E\|\xi-g_X\|_{\mathcal H}^2$. An Euler scheme has an additional residual from the nonlinear dependence on each increment (\cref{app:euler}).

The affine gap depends on how the state is coupled to the noise. In \eqref{eq:example8} take $B=W_1$, include the index $X$ in the initial state and permute the Brownian coordinates at time zero so that coordinate $X$ becomes the first. Applying the inverse permutation in the diffusion coefficient preserves the state path and its energy. The same fixed Brownian coordinate now suffices for every $X$, so the affine gap vanishes. \Cref{prop:rotation8} identifies the part of the gain that survives arbitrary spatial rotations at launch.
\begin{figure}[t]
\centering
\includegraphics[width=\textwidth]{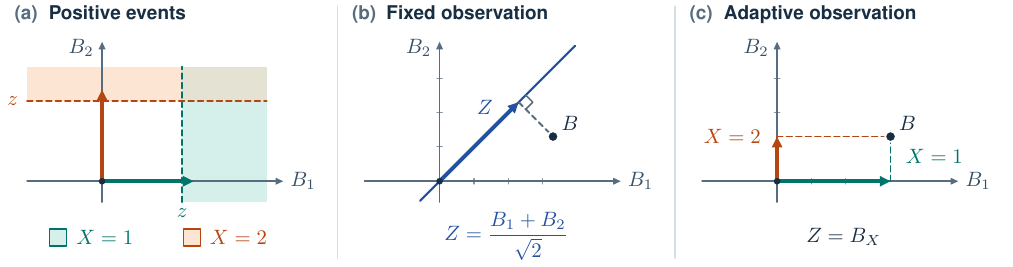}
\caption{One observation of a standard Gaussian vector $B$. Here $X$ is uniform on two coordinates. (a) Shading marks the event $B_X>z$ for each launch. Arrows show the corresponding means on positive paths. (b) Pooling gives the diagonal. (c) The index $X$ determines which of the two projections to observe before the noise is drawn.}
\label{fig:geometry}
\end{figure}
\subsection{Estimation from positive trajectories}
In \cref{fig:geometry} the conditional mean on positive paths points along the relevant axis. To estimate its analogue for a diffusion, fix orthonormal time functions $\psi_1,\ldots,\psi_{L_{\rm t}}$ and orthonormal spatial directions $v_1,\ldots,v_d$ in $\mathbb R^{d_0}$. With $\psi$ the column of time functions and $V=(v_1,\ldots,v_d)$, define
\[
 B_{\ell j}=\int_s^t\psi_\ell(r)v_j^\top dW_r,\qquad
 (\mathcal B F)(r)=VF^\top\psi(r).
\]
Given $X$, the entries of $B$ are independent standard normals. The map $\mathcal B$ is an isometry from $\mathbb R^{L_{\rm t}\times d}$ with the Frobenius inner product into $\mathcal H$.

Applying \eqref{eq:projection8} to each basis element gives the conditional normal equations
\begin{align}
 M(X)&:=\mathcal B^*g_X=\E[CB\mid X]=p(X)R(X),\label{eq:learn}\\
 R(x)&:=\E_+[B\mid X=x].\nonumber
\end{align}
Take $R=0$ where $p=0$. For any fitted function $f$ square-integrable under the positive law, a fresh path satisfies
\[
 \E_+\|B-f\|_F^2=\E_+\|B-R\|_F^2+\E_+\|R-f\|_F^2 .
\]
Least squares on positive paths therefore estimates $R$. Wherever $M\ne0$, normalization gives the same direction for $M$ and $R$. The conditional rate $p$ may still enter the decision rule.

Let $P$ be a nonzero orthogonal projection on the temporal coordinates, fixed after training. We call $K_X$ the Learnable Adaptive Brownian Kernel (LABK) and write
\begin{equation}\label{eq:labk8}
 K=\frac{Pf(X)}{\|Pf(X)\|_F},\quad K_X=\mathcal B K,\quad
 Z_K=\langle K,B\rangle_F .
\end{equation}
When $Pf(X)=0$, choose a measurable unit matrix in the range of $P$. Write $\Pi_K$ for orthogonal projection onto $\mathbb R K$ in the coefficient space. By \cref{thm:adaptstar} the affine gain on this line is $\widehat G=\E\|\Pi_K M\|_F^2$.

\begin{theorem}[Observable event energy]\label{thm:budget}
Condition on the training data and evaluate on a fresh path. Denote the loss from restricting the basis by $\mathcal T=\E\|(I-\mathcal B\mathcal B^*)g_X\|_{\mathcal H}^2$ and the regression error by $\mathcal R(f)=\E_+\|R-f\|_F^2$. For the event in \eqref{eq:dir8},
\begin{align}
 \E\operatorname{Var}(C\mid X)
 &=\E\operatorname{Var}(H_s\mid X)+\E\|\xi-g_X\|_{\mathcal H}^2\nonumber\\
 &\quad+\mathcal T+\E\|(I-P)M\|_F^2+\ell_P(K)+\widehat G ,
 \label{eq:budget}\\
 \ell_P(K)&:=\E\|(I-\Pi_K)PM\|_F^2
 \le\alpha\mathcal R(f). \nonumber
\end{align}
For any binary label the last four terms sum to $G_{\rm ad}$, with $g_X$ defined by \eqref{eq:generic}. In particular $G_{\rm ad}-\widehat G-\mathcal T\le\alpha\mathcal R(f)$ if $Pf=f$.
\end{theorem}
\begin{proof}
Conditioning first on $Y_s$ yields the first term and the energy in \eqref{eq:dir8}. In $L^2(\Omega;\mathcal H)$ project $\xi$ onto the fields measurable with respect to $X$. This leaves expected squared norm $\E\|g_X\|_{\mathcal H}^2$. For each $X$, project $g_X$ successively onto the range of $\mathcal B$, the temporal subspace and the fitted line. Pythagoras gives \eqref{eq:budget}. Since $pPf$ lies on the line,
\[
 \ell_P(K)\le \E[p^2\|P(R-f)\|_F^2]
 \le \E[p\|R-f\|_F^2]=\alpha\mathcal R(f).
\] If $Pf=f$, the same argument bounds the full residual within the feature space.
\end{proof}
If the diffusion is killed by an independent exponential clock run at bounded rate $\kappa(r,Y_r)$, the jump variance $\mathcal K$ must be added to the right of \eqref{eq:budget}. In this case $h$ includes survival, and the integrand vanishes after death while the Brownian motion continues (\cref{app:lifetime}).

Stack the entries of $PM(X)$ into a vector $m_P$ and put $A_P=\E[m_Pm_P^\top]$. Applying \cref{thm:adaptstar} in the fitted temporal subspace gives
\begin{equation}\label{eq:advstar}
 \widehat G-\lambda_1(A_P)=\Delta_P-\ell_P(K),
 \qquad \Delta_P=\operatorname{tr}(A_P)-\lambda_1(A_P).
\end{equation}
Thus $\Delta_P$ vanishes precisely when $m_P$ lies almost surely on a deterministic line. Changes of sign can be absorbed into the fitted slope.
\subsection{Temporal rank and the regression objective}\label{sec:rank4}
With few positive trajectories, estimating each entry of $R$ as a function of $X$ can be unreliable. As in reduced-rank regression \citep{bunea2011selection}, we share a temporal basis across launches and write
\begin{equation}\label{eq:sep4}
 f(x)=Uf_U(x),\quad U^\top U=I_r,\quad P=UU^\top .
\end{equation}
The columns of $U$ give $r$ time modes, each with $d$ spatial coefficients in $f_U(x)$. All ranks, including Full ($r=L_{\rm t}$), yield one scalar observation.

Write $B_+=\E_+B$ for the pooled mean and consider three matrices on the temporal coordinates,
\begin{align*}
 G_+&=B_+ B_+^\top,\qquad S=\E_+[RR^\top],\\
 T&=\E[MM^\top]=\alpha\E_+[pRR^\top].
\end{align*}
Since $B_+=\E_+R$, the matrix $G_+$ averages over launches before taking the product. In $S$ and $T$ the order is reversed.
\begin{theorem}[Two spectral targets]\label{thm:targets}
Each rank-$r$ fit in \eqref{eq:sep4} satisfies
\begin{equation}\label{eq:split4}
 \mathcal R(Uf_U)=\operatorname{tr}((I-P)S)+\E_+\|f_U-U^\top R\|_F^2 .
\end{equation}
With unrestricted $f_U$, a leading rank-$r$ subspace of $S$ minimizes positive regression error. A leading subspace of $T$ maximizes oracle adaptive gain at that rank.
\end{theorem}
\begin{proof}
The two terms in $R-Uf_U=(I-P)R+U(U^\top R-f_U)$ are orthogonal. Choosing $f_U=U^\top R$ reduces the first problem to maximizing $\operatorname{tr}(PS)$. The oracle gain is $\operatorname{tr}(A_P)=\operatorname{tr}(PT)$. In either eigenbasis the diagonal entries of $P$ lie in $[0,1]$ and sum to $r$, so the sum of the largest $r$ eigenvalues is an upper bound attained by the corresponding spectral projector.
\end{proof}

The weight $p$ in $T$ favors initial states with higher conditional event probabilities. Even with exact moments, the choice of basis matters for recall. At matched conditional selection rates in \cref{app:objectives}, the leading subspace of $S$ allows at most $55.00\%$ recall, whereas that of $G_+$ allows $90.01\%$. Conversely, cancellation in $B_+$ can favor $S$ (\cref{app:cancellation}).

Separable LABK (Sep) uses the empirical positive mean in $G_+$. If $\operatorname{rank}(G_+)<r<L_{\rm t}$, the population criterion leaves the additional directions in the null space undetermined. Conditional Second-Moment LABK (CSM) estimates $S$ and its weighted variant estimates $T$. We fit the coefficients by ridge regression and use separate positives to choose the amount of shrinkage (\cref{alg:sep4}). \Cref{app:rankproofs} bounds the additional error from estimating the basis \citep{reiss2020reconstruction}.

\subsection{Choosing the spatial subspace}\label{sec:spatial17}
A temporal projection acts on the left of a coefficient matrix. To share only part of the spatial fit, keep the intercept $A_0=PA_0$ and project the centered slope $L(X)=PL(X)$ on the right. Condition on the fit and assume $\E_+\|L\|_F^2<\infty$. For a common orthogonal projector $Q$ put
\[
 f_Q=A_0+L(X)Q .
\]
Frozen corresponds to $Q=0$ and the full slope to $Q=I_d$. Define
\[
 D=\E_+[(B-A_0)^\top L+L^\top(B-A_0)-L^\top L].
\]
\begin{proposition}[Spatial selection]\label[proposition]{prop:select17}
For every orthogonal projector $Q$, $\mathcal R(f_Q)=\mathcal R(A_0)-\operatorname{tr}(QD)$. At rank $k$ a leading $k$-dimensional eigenspace of $D$ is optimal. With a penalty $\lambda\ge0$ per direction, keep eigenvalues above $\lambda$, with ties optional.
\end{proposition}
\begin{proof}
The matrices $(R-A_0)(I-Q)$ and $(R-A_0-L)Q$ are orthogonal and sum to $R-f_Q$. Expanding their squared norms and using $\E_+[B\mid X]=R$ gives the identity. Apply the eigenvalue argument of \cref{thm:targets} to $D$ or $D-\lambda I_d$.
\end{proof}
At fixed $P$, changing $Q$ can affect $\ell_P(K)$ in \eqref{eq:advstar} while leaving $\Delta_P$ fixed. \Cref{app:select17} gives an example in which regression error and affine gain both increase.

\paragraph{Approximation error.}
Error in the event label can change the target direction. For a numerical teacher $\widehat C$ on the same path put $e_C^2=\E\operatorname{Var}(C-\widehat C\mid X)$. The conditional form of Bessel's inequality gives
\[
 \sqrt{\ell_P(K)}\le e_C+\sqrt{\widehat\alpha\,\widehat{\mathcal R}(f)}.
\]
Here $\widehat\alpha=\P(\widehat C=1)>0$ and $\widehat{\mathcal R}$ is the regression error conditional on $\widehat C=1$. \Cref{thm:mainjoint,thm:joint5} relate $e_C$ to score error, discretization and boundary mass. For a trial solution of the backward equation, its terminal error and integrated residual bound the perturbation of $\sqrt{\Delta_P}$ (\cref{thm:df6}).

\paragraph{The selection boundary.}
For $A_0\ne0$ normalize $A_0+tL(X)Q$ as in \eqref{eq:labk8} and denote by $D_{t,Q}$ the decision that the resulting score exceeds $b(X)$. At any finite cutoff the conditional selection rate is constant in $t$. Suppose $\E\|L\|_F<\infty$ and, conditional on $X$ and the orthogonal noise, the posterior is continuous in the original score at $b(X)$ almost surely. Then
\[
 \left.\frac{d}{dt}\Rec(D_{t,Q})\right|_{t=0}
 =\frac{\operatorname{tr}(Q D_\partial)}{\alpha\|A_0\|_F}.
\]
The matrix $D_\partial$ in \cref{prop:local19} depends on the conditional event probability at the cutoff. The regression criterion in \cref{prop:select17} averages over all positive paths. The corresponding derivative for a batch is taken after averaging over test paths (\cref{prop:quota21}).

\section{Numerical illustrations}\label{sec:expstar}
For Gaussian half-spaces we compare affine gain with that of the bisector and recall at rate $\alpha$ with that of either normal (\cref{sec:two11}). For diffusions we do not know which fixed line maximizes recall, so we compare the fitted rules on common test paths.

\subsection{Two Gaussian half-spaces}
In \eqref{eq:two11} we took $\alpha=.01$, $\rho\in\{0,.2,.4,.6\}$ and $d\in\{32,128,784,3072\}$. For each of 40 seeds we estimated the two group means from seven nested samples of 100 to 10,000 positives. We evaluated population recall by integration at the fitted angles and batch recall by selecting the 1,000 highest scores among 100,000 fresh observations common to all rules.

\begin{figure}[t]
\centering
\includegraphics[width=\textwidth]{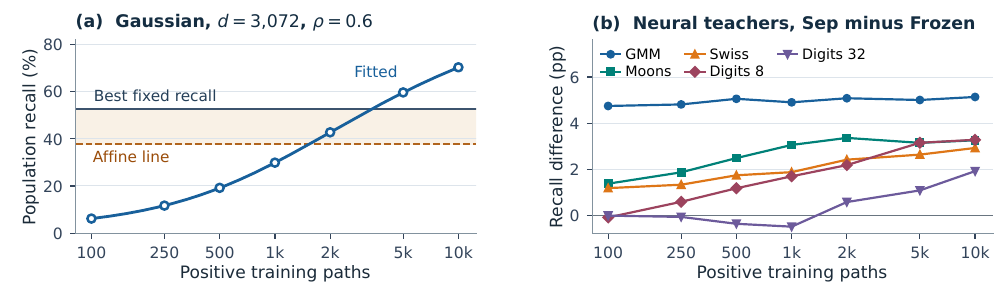}
\caption{(a) Mean population recall over 40 fits (circles) and the proportional limit in \cref{prop:ratios11} (curve). The horizontal lines give recall on the bisector and on a normal. (b) Mean difference in recall between Sep and Frozen over ten independently fitted score models per task (\cref{app:reference12}). Each rule uses one scalar to select 1,000 of 100,000 paths. Both horizontal axes are logarithmic.}
\label{fig:paired11}
\end{figure}

For $d=3072$, $\rho=.6$ and $n=2000$, the ratio $n/d$ lies between the two thresholds in \cref{tab:tau11}. All 40 fits had smaller affine prediction error than the bisector. Mean population recall was $42.70\%$, compared with $37.69\%$ on the bisector and $52.53\%$ on the optimal fixed line. With 5,000 positives it rose to $59.59\%$ (\cref{fig:paired11}a). Of the 112 settings, 51 gave a positive mean affine gain relative to the bisector. In four of these, mean recall fell short of that on the optimal fixed line (\cref{tab:exceptions11}).

For $d=3072$, $\rho=.6$ and $n=2000$, separate fits improved batch recall over the pooled estimate by $17.20$ percentage points (pp), although population recall fell $9.84$ pp short of the optimal fixed line. At $\rho=0$ the two groups share a normal. Separate fits then reduced mean batch recall at every sample size and dimension, by $13.03$ pp for $d=3072$ and $n=1000$.

To apply \cref{thm:fitted6}, put $\gamma=(2\omega-t_+-t_-)_+$, a lower bound on the angle between the two fitted lines. Since $a_X=\alpha$, the largest eigenvalue of $Q_a$ is at most $\alpha(1-\alpha)\cos^2(\gamma/2)$ by the two-vector Gram matrix. Thus the population advantage over the best fixed line is at least
\[
 (1-\alpha)(1-\cos(\gamma/2))-2(1-\widehat R).
\]
This lower bound was positive for 196 of 4,480 fits. At $d=32$, $\rho=.6$ and $n=10{,}000$ it was positive for all 40 seeds and averaged $11.89$ pp. The mean population advantage was $44.37$ pp.

For $n=d=4096$ and $\rho=.6$, the criterion in \cref{thm:learn17} selected the contrast line from a prespecified list in all 512 fits. Mean population recall was $62.93\%$, compared with $50.85\%$ for separate group means. Using the difference of the sample means as the contrast gave exactly the same recall as the separate fits (see the observation following the proof of \cref{prop:known}).

\paragraph{Minimum-norm fits.}
To check the critical ratio in \cref{thm:minnorm} we set $z=20$, $d=600$ and drew 80 independent samples at each of $n=420,488,600,660$. At $n=488$ ($n/d=0.8133$) the minimum-norm rule recovered $49.99\%$ of positives on average, compared with $43.40\%$ for the sample means. At $n=600$ the corresponding recalls were $55.28\%$ and $48.08\%$. The Monte Carlo standard errors were below $0.12$ pp. We used the same training pairs for both rules and integrated the population recall at each fitted angle.

\subsection{Terminal events of learned diffusions}
We trained a score model, called the teacher, by denoising \citep{vincent2011,scoreSDE}. Starting from a noisy observation, the teacher takes 32 reverse Euler steps. We call a path positive if its endpoint statistic exceeds the 99th percentile on a separate calibration sample. The proportion of positives in the test sample may therefore differ from one percent. Each rule ranks the same 100,000 test paths by
$Z_K+\Phi^{-1}(\widetilde p(X))$
and selects the 1,000 highest scores. The offset comes from a clipped logistic fit at the initial state.

We first used a Gaussian mixture, Two Moons, the Swiss roll and two whitened PCA representations of Digits \citep{digits1998}. We chose the temporal basis from eight modes. Frozen uses the same basis as Sep with the centered slope set to zero. Independent evaluates the direction at an independent launch $X'$ and keeps $X$ in the offset. Spectral uses a leading eigenvector of an estimate of $A_P$ (\cref{app:reference12}).

We fitted two more fixed directions in the same temporal basis. Validation chose the best of 66 signed candidates by recall on 24,000 validation paths. Ridge regressed the unthresholded endpoint statistic on the noise of every screened training path. This statistic was a classifier logit on Digits and a function of the endpoint coordinates on the three synthetic tasks. All rules used the same offset and quota.

\begin{table}[!htbp]
\centering
\caption{Recall of Sep (\%) and its gain over each control (pp). We used ten teachers per task and 10,000 training positives per teacher. The last two columns give follow-up comparisons with simultaneous 95\% paired $t$ intervals adjusted over ten contrasts.}\label{tab:newmain11}
\footnotesize\setlength{\tabcolsep}{1.5pt}
\begin{tabular*}{\linewidth}{@{\extracolsep{\fill}}lrrrrrr@{}}\toprule
Task & Sep & Frozen & Spectral & Independent & Validation & Ridge\\\midrule
GMM & 45.49 & +5.14 & +5.11 & +8.84 & $+5.73\,[4.51,6.95]$ & $+12.36\,[3.81,20.91]$ \\
Moons & 69.06 & +3.26 & +3.48 & +6.79 & $+3.74\,[2.53,4.95]$ & $+39.62\,[36.49,42.75]$ \\
Swiss & 66.48 & +2.93 & +2.90 & +4.98 & $+3.66\,[2.78,4.53]$ & $+14.33\,[10.86,17.80]$ \\
Digits 8 & 66.44 & +3.29 & +3.76 & +6.41 & $+4.06\,[2.56,5.56]$ & $+13.86\,[11.38,16.35]$ \\
Digits 32 & 50.01 & +1.93 & +2.00 & +4.43 & $+3.17\,[1.00,5.33]$ & $+5.89\,[3.68,8.10]$ \\
\bottomrule\end{tabular*}
\end{table}

With 10,000 positives, Sep outperformed both Validation and Ridge for all ten teachers on each task (\cref{tab:newmain11}). Its mean gain over Validation ranged from $3.17$ to $5.73$ pp. Validation usually chose a direction close to Frozen, with mean cosines ranging from $.990$ to $.998$ across tasks. Frozen had slightly higher mean test recall than Validation on all five tasks. A more extensive search over fixed lines might yield higher recall.

The largest difference from Ridge occurred on Two Moons. Regressing the endpoint coordinate gave $29.44\%$ recall, or $29.52\%$ with all eight time modes, compared with $69.06\%$ for Sep. A regression fitted over the full range of the coordinate thus ranked its upper tail poorly. At 1,000 positives, Sep and Frozen had similar recall on Digits 32 (\cref{fig:paired11}b).

\subsection{Spatial width and adaptation}
On MNIST \citep{lecun1998mnist} we varied the spatial width of the observation, keeping all 784 coordinates in the dynamics. At full width and 10,000 positives, validation selected temporal rank two for all ten original teachers. We retained this rank in the subsequent comparisons (Appendices~\ref{app:mnist12} and~\ref{app:repl13}).

\begin{figure}[!htbp]
\centering
\includegraphics[width=.72\linewidth]{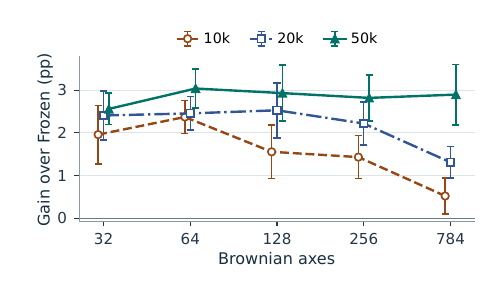}
\caption{Mean gain over Frozen for rank-two Sep on MNIST. Bars give pointwise 95\% intervals over ten teachers. The legend gives the number of positive training paths.}\label{fig:width13}
\end{figure}
On ten new teachers, increasing the width from 32 to 784 raised mean recall from $16.01\%$ to $48.06\%$ for Sep and from $13.96\%$ to $47.53\%$ for Frozen. At full width the paired difference was $0.52$ pp with adjusted interval $[-0.14,1.19]$. Additional positives helped most at larger widths (\cref{fig:width13}).

On the last 528 axes the pooled mean varied little across samples, whereas the slopes varied considerably. We therefore retained the full mean and let only the first 32 coordinates depend on the launch before normalization. This rule (First 32) improved on Frozen for all nine teachers tested after the pilot (\cref{tab:spatial13}).

\begin{table}[!htbp]
\centering
\caption{Teacher recall (\%) at full spatial width and temporal rank two. Both rules select 1,000 of the same 100,000 paths. Differences (pp) and adjusted 95\% intervals use unrounded values. The MNIST contrast was fixed after one pilot and evaluated on nine other teachers. CIFAR-10 was monitored during sampling and is treated as exploratory. The second draw uses fresh paths from the original teachers. Intervals adjust for two contrasts on MNIST, three per other task on the first draw and six per task on the second.}\label{tab:spatial13}
\small\setlength{\tabcolsep}{2pt}
\begin{tabular*}{\linewidth}{@{\extracolsep{\fill}}lrrrl@{}}\toprule
Task & Frozen & First 32 & Diff. & Interval\\
\midrule
\multicolumn{5}{l}{\textit{First draw, 10,000 training positives}}\\
MNIST & 47.65 & 51.10 & $+3.45$ & $[2.48,4.43]$\\
CIFAR-10 & 55.12 & 55.92 & $+0.80$ & $[0.22,1.39]$\\
FFHQ-64 & 38.17 & 38.09 & $-0.08$ & $[-0.49,0.33]$\\
ImageNet-64 & 38.89 & 38.87 & $-0.02$ & $[-0.36,0.32]$\\
\midrule
\multicolumn{5}{l}{\textit{Second draw, 20,000 training positives}}\\
FFHQ-64 & 46.82 & 46.86 & $+0.04$ & $[-0.28,0.36]$\\
ImageNet-64 & 48.47 & 48.57 & $+0.10$ & $[-0.14,0.34]$\\
\bottomrule\end{tabular*}
\end{table}

On CIFAR-10 \citep{krizhevsky2009tiny} we asked whether higher teacher recall also helped recover ships. Of the 10,104 paths starting from ships on the first draw, 145 were teacher positives. A separate classifier, the reader, assessed the endpoints. With 20,000 training positives, each rule selected 10,000 paths in total. Of these, 48 for Frozen and 46 for First 32 started from a ship and passed the reader. On the second draw both counts were 42 (Sections~\ref{app:shrink20} and~\ref{app:fresh22}).

On FFHQ-64 and ImageNet-64 the two rules gave similar recall on both draws. Increasing the width from 3,072 to 12,288 at 20,000 positives raised Frozen recall from $17.61\%$ to $46.82\%$ on FFHQ and from $19.56\%$ to $48.47\%$ on ImageNet. At full width the reader classified fewer of the selected paths as positive. On ImageNet it recognized only two of 50 clean tench images at a zero logit cutoff (Appendix~\ref{app:images23}).

\FloatBarrier
Wherever the affine fit is nonzero, the intercept and the slopes for 32 launch features span a space of dimension at most 33 containing the fitted directions. At equal population rates of $.01$, a positive bound in \cref{thm:fitted6} would require recall above $59.1\%$. All batch means in \cref{tab:spatial13} fall below this value and give no population guarantee against the best fixed line.

\section{Discussion}
The minimum-norm rule fits the two normals separately. It remains open whether a joint fit using the known angle between them can narrow the gap between the lower bound $0.70928\ldots$ and the critical ratio $0.81325\ldots$.

Knowing the contrast line halves the critical ratio for the group means. If we use the difference of the sample means to estimate this line, pooling leaves both means unchanged. For a subspace chosen from a prescribed list, the bound in \cref{thm:learn17} depends on the two thresholds. A uniform bound would clarify how fast the list may grow as the event becomes rare.

On FFHQ and ImageNet a wider observation space improved recall for both rules (cf.\ \cref{prop:width13}). Across datasets the event, the basis and the teacher vary together, so we cannot isolate the effect of dimension.

Reweighting or steering a generative model changes the sampling law \citep{song2026reweighted,subedi2026steering}. Here the process and its driving noise have a fixed joint law. With a common launch offset, changing the direction preserves the expected number of selected paths with a positive source label (\cref{prop:source21}). The number of selected paths ending in the target set may nevertheless change.

\FloatBarrier
\medskip
\appendix
\numberwithin{table}{section}
\numberwithin{figure}{section}

\section{Diffusion energy and finite lifetimes}\label{app:lifetime}

\subsection{The interior space--time form}\label{app:dirichlet}
We use the convention $\mathcal E^0(u,f)=\int\Gamma(u,f)\,d\mu$ and $d\mu_{\langle u,f\rangle}=2\Gamma(u,f)\,d\mu$ for the local symmetric part \citep{stannat1999theory,gim2017conservativeness}. Allow killing at a bounded rate $\kappa\ge0$ and write $L_r$ for the generator before killing. Suppose the coefficients are smooth and the law restricted to survival,
$\P(Y_r\in dy,\ \text{alive at }r)=\rho_r(y)\,dy$,
has a smooth positive density on $(s,t)\times\mathbb R^m$. Write $d\mu=\rho_r(y)\,dy\,dr$ and $a=\Sigma\Sigma^\top$. With row divergence for matrices, put
\[
 L_r^0 u=\frac{1}{2\rho_r}\nabla\cdot(\rho_r a_r\nabla u),\qquad
 v_r=b_r-\frac{1}{2\rho_r}\nabla\cdot(\rho_r a_r),\qquad
 N=\partial_r+v_r\cdot\nabla.
\]
Then $\partial_r+L_r=L_r^0+N$. The forward equation reads $\partial_r\rho_r+\nabla\cdot(\rho_r v_r)=-\kappa\rho_r$. Thus $\int N(uf)\,d\mu=\int\kappa uf\,d\mu$ for smooth compactly supported $u,f$. Integrating by parts gives
\begin{equation}\label{eq:form8}
 \mathcal E(u,f)=-((\partial_r+L_r-\kappa)u,f)_{L^2(\mu)}
 =\int\Gamma_r(u,f)\,d\mu+\int uNf\,d\mu,\qquad
 \Gamma_r(u,f)=\tfrac12\nabla u^\top a_r\nabla f .
\end{equation}
For $\kappa=0$ the second term is skew, as in the divergence-free perturbations of \citet{gim2017conservativeness}. In general, symmetrizing the last term gives $\tfrac12\int\kappa uf\,d\mu$. The local density $\Gamma_r$ is the carr\'e du champ of $L_r$ \citep{bakry2014analysis}. We need the identity only on test functions and make no assertion about closure.

For the backward solution $(\partial_r+L_r-\kappa)h_r=0$, differentiation using the forward equation yields
\[
 \frac{d}{dr}\int h_r^2\rho_r\,dy
 =\int \bigl(2\Gamma_r(h_r,h_r)+\kappa h_r^2\bigr)\rho_r\,dy .
\]
This calculation assumes classical solutions in the interior and vanishing spatial boundary terms. Taking the $L^2$ traces at $s$ and $t$ recovers the variance identity with killing given below. The density $\rho_r$ must be that of the process driven by the specified drift, even when that drift approximates a score.

\subsection{Mass preservation and the killing term}
For a homogeneous sub-Markov $C_0$-semigroup on $L^2(\mu)$ with a kernel extension, suppose $0\le\chi_n\uparrow\one$ with $\chi_n\in D(L)$. Pairing $T_t\chi_n-\chi_n$ against a probability density $f\in L^1\cap L^2(\mu)$ and taking monotone limits at the endpoints gives
\[
 1-\int T_t\one\,f\,d\mu
 =\lim_n\int_0^t -(L\chi_n,\widehat T_u f)_{L^2(\mu)}\,du ,
\]
where $\widehat T$ is the adjoint. Thus mass is preserved at time $t$ if and only if the limit vanishes for a family of densities separating bounded functions up to $\mu$-null sets. For criteria based on localized forms in place of cutoffs in the generator domain, see \citet{gim2017conservativeness}. The formal interior identity $L\one=0$ still allows loss of mass at a boundary.

For the unkilled diffusion, suppose a local solution exists until escape from compact sets. If $V\ge1$ is $C^{1,2}$, $b_R=\inf_{r\in[s,t],\,|y|\ge R}V(r,y)\to\infty$ and $(\partial_r+L_r)V\le c(r)V$ with $0\le c\in L^1[s,t]$, then
$\P_{s,y}(\sigma_R\le t)\le e^{\int_s^t c}V(s,y)/b_R$.
Indeed $e^{-\int_s^r c}V(r,Y_r)$ stopped at the first exit $\sigma_R$ from the ball is a nonnegative local supermartingale. For drifts of at most linear growth and bounded noise coefficients one can take $V=1+|y|^2$. This applies, for instance, to the network with bounded hidden activations in Appendix~\ref{app:mnist12} on the variance interval $[.01,4]$. It gives no estimate at zero variance or for the error of Euler discretization.

For the killing mechanism, let $E$ be an independent exponential variable of mean one and set $I_r=\one_{\{\int_s^r\kappa(u,Y_u)\,du<E\}}$. Enlarge the filtration by the history of $I$ up to each time. The driving process remains Brownian even after killing, since the enlarged history at $r$ lies in $\cF_r\vee\sigma(E)$ for the original filtration. This preserves the conditional Gaussian law of the observation. Below $\cF_r$ denotes the enlarged filtration. By memorylessness the death count $1-I_u$ has compensator $\int_s^u I_{r-}\kappa(r,Y_r)\,dr$, also the predictable bracket of the compensated count $J^{\rm d}$. For $C=I_t\one_A(Y_t)$ let $h_r(y)$ be the probability, starting alive at $(r,y)$, of surviving to $t$ and ending in $A$. Then $H_r=I_r h_r(Y_r)=\E[C\mid\cF_r]$. Assume the It\^o and trace hypotheses of \cref{sec:mass} with the backward operator $\partial_r+L_r-\kappa$. The product rule gives
\[
 C-H_s=\int_s^t I_{r-}(\Sigma_r^\top\nabla h_r)^\top dW_r
             -\int_s^t h_r\,dJ_r^{\rm d},
\]
where coefficients are evaluated at $Y_r$. Orthogonality of the continuous and purely discontinuous martingales gives
\[
 \E\operatorname{Var}(C\mid Y_s)
 =\E\int_s^t I_{r-}|\Sigma_r^\top\nabla h_r|^2\,dr+\mathcal K ,
\]
where the jump contribution is
\[
 \mathcal K=\int_s^t\!\int\kappa h_r^2\,d\mu_r\,dr
 \le \P(I_t=0),\qquad \mu_r(dy)=\P(Y_r\in dy,I_r=1).
\]
The bound follows from $0\le h_r\le1$ and the compensator identity. Testing against $Z_k$ times bounded functions of $X$ gives \eqref{eq:projection8} with integrand $I_{r-}\Sigma_r^\top\nabla h_r$. Hence only the continuous part of the martingale enters $g_X$.

\subsection{Residual bounds for a trial function}\label{app:energy6}
Write $\|\cdot\|_{\mu_r}$ for the $L^2(\mu_r)$ norm. In the conservative case take $I_r=1$ and $\kappa=0$. For a trial $w$ put $e=w-h$ and
\begin{align*}
 R_w&=(\partial_r+L_r-\kappa)w,\\
 \epsilon_w&=\|w_t-\one_A\|_{\mu_t}
             +\int_s^t\|R_w(r)\|_{\mu_r}\,dr .
\end{align*}
\begin{theorem}[Residual control]\label{thm:df6}
Assume the preceding martingale representation, possibly with $\kappa=0$. Suppose $\epsilon_w<\infty$ and that It\^o's formula holds for $I_rw_r(Y_r)$ up to the endpoints with drift $I_rR_w(r,Y_r)$ and square-integrable martingale terms. Then
\begin{align}
 \|e_s\|_{\mu_s}^2
 +\int_s^t\!\!\int(2\Gamma_r(e,e)+\kappa e^2)\,d\mu_r\,dr
 \le \epsilon_w^2 . \label{eq:df6}
\end{align}
Replacing $g_X$ by $\E[I_{r-}\Sigma_r^\top\nabla w_r(Y_r)\mid X]$ gives a gap satisfying $|\sqrt{\Delta_P(w)}-\sqrt{\Delta_P}|\le\epsilon_w$.
\end{theorem}

\begin{proof}
Subtracting the martingale representation of $C$ from the formula for $I_rw_r(Y_r)$ gives
\begin{equation}\label{eq:residual-id6}
 I_tw_t(Y_t)-C-\int_s^t I_r R_w(r,Y_r)\,dr
 =e_s(Y_s)+\int_s^t I_{r-}(\Sigma_r^\top\nabla e_r)^\top dW_r
       -\int_s^t e_r(Y_r)\,dJ_r^{\rm d}.
\end{equation}
The right side has three orthogonal terms. The $L^2$ norm of the left side is at most $\epsilon_w$ by Minkowski's inequality. Applying the two martingale isometries gives \eqref{eq:df6}. Write $m^w$ for the analogue of $m_P$ obtained by replacing $h$ with $w$ in the Brownian integrand. Conditional expectation and the two projections are contractions, so $\|m^w-m_P\|_{L^2}\le\epsilon_w$. Each distance in
\[
 \sqrt{\Delta_P}=\inf_{\|k\|=1}\|(I-k\otimes k)m_P\|_{L^2}
\]
is $1$-Lipschitz in the field, hence so is the infimum.
\end{proof}
Choose the line through $m^w$ at each launch, with a measurable choice in the same subspace at zero. Its expected squared residual for $m_P$ is at most $\epsilon_w^2$. If $\sqrt{\Delta_P(w)}>2\epsilon_w$, then $\Delta_P>\epsilon_w^2$, so the trial line improves on the best fixed line in the subspace by \eqref{eq:advstar}.

For a weak formulation, assume that there exist smooth trial functions $w_n$ satisfying the stated It\^o formula with $\epsilon_{w_n}\to0$. Assume the operator $u\mapsto\Sigma_r^\top\nabla u$ is closable in $L^2(dr\,d\mu_r)$. Conditioning the trial formula from $r$ to $t$ on $\cF_r$ gives $\|I_rw_n(r,Y_r)-H_r\|_2\le\epsilon_{w_n}$. Applying the isometries to the difference of two trial functions bounds the norm of the gradient difference by $\epsilon_{w_n}+\epsilon_{w_m}$. Thus $h$ belongs to the closed gradient domain, and passing to the limit in the trial formulas gives the representation and \eqref{eq:residual-id6}.

\subsection{Dependence on the Brownian coordinates}\label{app:rot8}
Let $O_X(r)$ be a jointly measurable orthogonal matrix depending only on launch and time. Conditional on $Y_s$, the increments $d\widetilde W_r=O_X(r)^\top dW_r$ have Brownian law. Since $\Sigma_r O_X(r)\,d\widetilde W_r=\Sigma_r\,dW_r$, the state path is unchanged while $g_X$ becomes $O_X^\top g_X$.

\begin{proposition}[Spatial rotations]\label[proposition]{prop:rotation8}
Allow all spatial coordinates and time profiles. Put $a_X(r)=|g_X(r)|$ and let $\Delta(O)$ be the adaptive advantage over the best fixed line in affine prediction after rotation. Then
\[
 \min_O\Delta(O)=\E\|g_X\|_{\mathcal H}^2-\lambda_1(\E[a_X\otimes a_X]).
\]
This is positive exactly when no deterministic line in $L^2[s,t]$ contains $a_X$ almost surely.
\end{proposition}
\begin{proof}
The adaptive gain is invariant. For unit $k$, $|\langle O_X^\top g_X,k\rangle|\le\langle a_X,|k|\rangle$ bounds the fixed gain by the displayed eigenvalue. Take a measurable representative of $g_X$. The Householder reflection with normal $e_1-g_X(r)/a_X(r)$ sends $e_1$ to the normalized field. Use the identity when $a_X(r)$ or the normal vanishes. Then $O_X^\top g_X=a_Xe_1$. Taking $k=b e_1$ for a unit leading eigenfunction $b$ attains the bound. The positive operator has trace $\E\|g_X\|^2$. Equality with its largest eigenvalue holds exactly for rank at most one.
\end{proof}
A time-dependent rotation can change a finite temporal subspace. In \eqref{eq:example8} a launch-dependent permutation alone changes $\phi(z)e_X$ to $\phi(z)e_1$.

\subsection{Discrete time and the teacher label}\label{app:euler}
For an Euler scheme we can decompose the conditional variance of the terminal label directly, without passing to continuous time.

Let $G_j$ be i.i.d.\ standard Gaussian vectors independent of $Y_s$, and set $\cF_j=\sigma(Y_s,G_1,\ldots,G_j)$. For any $\cF_N$-measurable binary $C$ write $H_j=\E[C\mid\cF_j]$ and
\[
 H_j-H_{j-1}=a_j^\top G_j+e_j,\qquad
 a_j=\E[(H_j-H_{j-1})G_j\mid\cF_{j-1}],\qquad
 g_j=\E[a_j\mid X]=\E[CG_j\mid X].
\]
Both summands are martingale differences and $\E[e_j G_j\mid\cF_{j-1}]=0$. Orthogonality across steps and projection onto $X$ therefore give
\[
 \E\operatorname{Var}(C\mid X)=\E\operatorname{Var}(H_0\mid X)
 +\sum_j\big(\E e_j^2+\E\|a_j-g_j\|^2+\E\|g_j\|^2\big).
\]
The sum $\sum_j\E\|g_j\|^2$ admits the same projection decomposition as $G_{\rm ad}$ in \cref{thm:budget}. For CIFAR-10 and both $64\times64$ tasks we standardize sums of adjacent increment pairs and apply eight orthonormal cosine rows to obtain $B$. The composition has orthonormal rows. The residual $e_j$ measures dependence on the increment beyond the linear term, even if the chain itself is taken as the model.

\section{Temporal projection and finite-sample risk}\label{app:objectives}
Fix the teacher and its cutoff. Positive paths are independent draws from the conditional law given $C=1$. In a validation batch of fixed size we condition on the number $n_v>0$ of positives. We evaluate risk on an independent draw. Write $L=L_{\rm t}$.

\subsection{Reversal of population criteria}
Let $X$ take two values with probabilities $(q_1,q_2)=(.018,.982)$ and prescribe event rates $(p_1,p_2)=(.5,.001/.982)$. With $B$ an independent $2\times2$ standard Gaussian matrix, set $C=\one_{\{B_{ii}>z_i\}}$ at $X=i$, where $z_i=\Phi^{-1}(1-p_i)$. Writing $c_i=\phi(z_i)$ gives $\alpha=.01$ and $R(i)=(c_i/p_i)e_i e_i^\top$. The matrices in \cref{thm:targets} are diagonal with
\[
 (G_+)_{ii}=(q_i c_i/\alpha)^2,\qquad
 S_{ii}=q_i c_i^2/(\alpha p_i),\qquad T_{ii}=q_i c_i^2 .
\]
Both $G_+$ and $T$ select the first row at rank one. Since $S_{11}=.5730$ and $S_{22}=1.1303$, the positive regression criterion selects the second. Suppose the conditional selection rates equal $p_i$. Retaining row $i$ reveals the label at launch $i$ and gives independent noise at the other launch $j$. The maximum hit mass is $q_i p_i+q_j p_j^2$, attainable with one scalar. Dividing by $\alpha$ gives recall of $90.01\%$ with the first row and $55.00\%$ with the second.

\paragraph{Cancellation across launches.}\label{app:cancellation}
For a fair sign $X$, put $Q_X=\mathrm{diag}(X\sqrt{.55},\sqrt{.44},\sqrt{.01})$. Take an independent $3\times3$ standard Gaussian $B$ and $C=\one_{\{\langle B,Q_X\rangle_F>z\}}$ at rate $.01$. Now $R(X)=\phi(z)Q_X/.01$. The first row cancels in $B_+$, so $G_+$ and $S$ select rows $\{2,3\}$ and $\{1,2\}$ at rank two. By Cauchy--Schwarz the largest correlation with the teacher score is $\|P Q_X\|_F$ at either launch, giving $\sqrt{.45}$ and $\sqrt{.99}$, respectively. At threshold $z$ recall increases strictly with correlation (\cref{app:gauss11}).

\subsection{Ties and perturbations of the basis}\label{app:rankproofs}
For symmetric $D$ let $P_D$ be a leading rank-$r$ projector, with a measurable choice at ties. It retains the eigenspaces above the cutoff. If $k$ further directions are needed from a tied eigenspace $E$, their extreme contributions to $\operatorname{tr}(P_DS)$ are the sums of the $k$ smallest and largest eigenvalues of $S$ compressed to $E$, by \cref{thm:targets}. In particular, when $\operatorname{rank}(B_+)<r<L$, the pooled criterion leaves a choice of directions in $\ker G_+$.

With $\gamma=\lambda_r(D)-\lambda_{r+1}(D)$ and $r<L$, the PCA reconstruction argument \citep{reiss2020reconstruction} gives, for symmetric $\widehat D$,
\begin{equation}\label{eq:subspace12}
 0\le\operatorname{tr}((P_D-P_{\widehat D})D)
 \le\min\left\{\sqrt{2r}\|\widehat D-D\|_F,\
           2\|\widehat D-D\|_F^2/\gamma\right\},
\end{equation}
omitting the second bound if $\gamma=0$. Indeed, for $J=P_D-P_{\widehat D}$, optimality gives $\operatorname{tr}(JD)\le\operatorname{tr}(J(D-\widehat D))$. Moving mass $r-\operatorname{tr}(P_D P_{\widehat D})=\|J\|_F^2/2$ across the cutoff costs at least $\gamma\|J\|_F^2/2$. Apply Cauchy--Schwarz and $\|J\|_F\le\sqrt{2r}$. At full rank the excess vanishes.

\paragraph{Pooled estimator.}
Write $A(P)=\operatorname{tr}((I-P)S)$, $A_r^*=\sum_{j>r}\lambda_j(S)$. For the average $\bar B$ of $n$ positive paths set $m_j=\E_+\|B-B_+\|_F^j$. Then
\[
 \left(\E\|\bar B\bar B^\top-G_+\|_F^2\right)^{1/2}
 \le b_n:=2\|B_+\|_{\rm op}\sqrt{m_2/n}
      +\sqrt{(m_4+3(n-1)m_2^2)/n^3}.
\]
The two linear terms in the expansion about $B_+$ give the first term of $b_n$. In $\E\|\bar B-B_+\|_F^4$ independence and centering leave only terms with all four indices equal or with two distinct pairs. Each of the three pairings contributes at most $n(n-1)m_2^2/n^4$. For $\widehat P_r=P_{\bar B\bar B^\top}$, apply \eqref{eq:subspace12} with $D=S$ and $\widehat D=\bar B\bar B^\top$. Both bounds hold for $\E A(\widehat P_r)-A_r^*$ with $\|\widehat D-D\|_F$ replaced by $\|S-G_+\|_F+b_n$, by the $L^2$ triangle inequality.

\begin{theorem}[Estimated conditional moments]\label{thm:weighted}
Let $H$ be a random $L\times d$ matrix and $D=\E[HH^\top]$. Let $H_i$ be $m$ independent copies of $H$. The estimates $\widetilde H_i$ may depend jointly on all the observations. Set $\widehat D=m^{-1}\sum_i\widetilde H_i\widetilde H_i^\top$, $e^2=m^{-1}\sum_i\E\|\widetilde H_i-H_i\|_F^2$ and $\kappa_D^2=\E\|HH^\top-D\|_F^2$. For finite displayed moments,
\begin{equation}\label{eq:rankmoment}
 \E\,\operatorname{tr}((P_D-P_{\widehat D})D)
 \le \sqrt{2r}\left(\frac{\kappa_D}{\sqrt m}+2e\sqrt{\operatorname{tr}(D)}+e^2\right).
\end{equation}
\end{theorem}
\begin{proof}
The average of $H_iH_i^\top$ has root mean squared error $\kappa_D/\sqrt m$. Expand $\widetilde H_i\widetilde H_i^\top$ about $H_i$. By Cauchy--Schwarz the expected Frobenius norm of each averaged cross term is at most $e\sqrt{\operatorname{tr}(D)}$. The quadratic term contributes at most $e^2$. The first bound in \eqref{eq:subspace12} gives the claim.
\end{proof}

For CSM take $H=R(X)$ under the positive law, so $D=S$. For weighted CSM (WCSM), condition on a pilot $\widetilde M=\widetilde p\,\widetilde R$ independent of the $m$ calibration launches drawn from the original law. Taking $H=M(X)$ and $\widetilde H_i=\widetilde M(X_i)$ gives $D=T$ and, by $p^2\le p$,
\[
 e\le\sqrt{\alpha\mathcal R(\widetilde R)}
      +\left(\E[(\widetilde p-p)^2\|\widetilde R\|_F^2]\right)^{1/2}.
\]
If the fitted line contains $P_{\widehat D}\widetilde M$, its expected affine gain falls short of $\operatorname{tr}(P_TT)$ by at most the bound in \eqref{eq:rankmoment} plus $e^2$. Indeed, the squared distance of $P_{\widehat D}M$ to that line on a fresh launch is at most $\|M-\widetilde M\|_F^2$. A refit requires its own error bound.

\subsection{Bias, variance and validation}
Before sampling, fix a vector $z$ of $q$ regressors, a penalty matrix $J\succeq0$ and $\lambda\ge0$. Let $F$ have rows $z(X_i)^\top$. Assume $H_\lambda=F^\top F+n\lambda J$ is invertible almost surely and set $Q_z=\E_+[zz^\top]$, $a(x)=FH_\lambda^{-1}z(x)$. Write $b(x)=\sum_i a_i(x)R(X_i)-R(x)$ and $\Sigma_i=\mathrm{Cov}_+(\mathrm{vec}(B_i)\mid X_i)$ in row-major order. Put $f_P(x)=P\sum_i a_i(x)B_i$ with $P$ fixed given the design. For an independent draw $X$, conditional independence gives
\[
 \E[\mathcal R(f_P)\mid X_{1:n}]
 =A(P)+\E_+\|Pb(X)\|_F^2+
 \sum_i\E_+[a_i(X)^2]\operatorname{tr}((P\otimes I_d)\Sigma_i).
\]
If each entry of $R$ lies in the span of the regressors, $\lambda=0$ and $\Sigma_i=\sigma_B^2 I$, then $b=0$. The minimum conditional risk over projectors of rank $r$ is $A_r^*+r c_F$ with $c_F=d\sigma_B^2\operatorname{tr}(Q_z(F^\top F)^{-1})$. Adding mode $j$ reduces the approximation error by $\lambda_j(S)$ and increases the variance by $c_F$, so an optimal positive rank is $\max(1,\#\{j:\lambda_j(S)>c_F\})$.

\begin{theorem}[Reuse of positive trajectories]\label{thm:rankreuse}
Let $\widehat P_r$ be a rank-$r$ orthogonal projector that may depend on the training responses. Suppose $\E A(\widehat P_r)\le A_r^*+\mathfrak B_r$ and $\Sigma_i\preceq\sigma_B^2 I$. Set
\[
 U=F H_\lambda^{-1}Q_z^{1/2},\qquad
 b_*^2=\E_{\rm train}\E_+\|b(X)\|_F^2,\qquad
 \nu_r=Ld\sigma_B^2\E_{\rm train}\|U\|_F^2 .
\]
If the centered errors, conditional on the design, are sub-Gaussian with variance proxy $\sigma_B^2$ in every unit direction, $\nu_r$ may be replaced by the smaller of the displayed quantity and
$8r\sigma_B^2\{(L+dq)\log 9+\log 2+1\}\E_{\rm train}\|U\|_{\rm op}^2$.
Let a finite collection fitted on training data alone include $f_{\widehat P_r}$ for each candidate rank. Select $\widehat f$ by squared error on $n_v$ fresh i.i.d.\ positives from the same law. For a common reference $f_0$ chosen from training data alone, put $D_f=\|B-f(X)\|_F^2-\|B-f_0(X)\|_F^2$. Assume all displayed moments are finite. Then
\begin{equation}\label{eq:reusebound}
 \E\mathcal R(\widehat f)\le
 \min_r\{A_r^*+\mathfrak B_r+(b_*+\sqrt{\nu_r})^2\}
 +\E_{\rm train}\sqrt{n_v^{-1}\sum_f\operatorname{Var}_+(D_f\mid{\rm train})}.
\end{equation}
\end{theorem}
\begin{proof}
Put $E_i=B_i-R(X_i)$ and concatenate the $q$ matrices $\sum_i U_{ij}E_i$ to form $N\in\mathbb R^{L\times dq}$. Since $\E_+[a(X)a(X)^\top]=UU^\top$, the integrated squared noise is $\|\widehat P_rN\|_F^2\le\min(\|N\|_F^2,r\|N\|_{\rm op}^2)$. Conditional independence gives the first bound. For unit $u,v$, partition $v$ into $d$-blocks $v_j$. The proxy for $u^\top Nv$ is at most $\sigma_B^2\sum_i\|\sum_j U_{ij}v_j\|^2\le\sigma_B^2\|U\|_{\rm op}^2$. A maximal $1/4$-separated subset of the unit sphere in $\mathbb R^k$ is a net of size at most $9^k$ by packing balls of radius $1/8$. Approximating the two maximizers loses at most half the norm. A union bound gives
\[
 \P\!\left(\|N\|_{\rm op}^2>8\sigma_B^2\|U\|_{\rm op}^2
       \{(L+dq)\log9+\log2+t\}\mid X_{1:n}\right)\le e^{-t},\qquad t\ge0.
\]
Integrate this bound and apply Minkowski's inequality to the projected bias and noise in \eqref{eq:split4}. For the validation step, condition on training and denote the empirical average of $D_f$ by $\bar D_f$. Unbiasedness for the population minimizer gives $\E[\min_f\bar D_f\mid{\rm train}]\le\min_f\E_+[D_f\mid{\rm train}]$. Thus the conditional expected excess risk is bounded by the expected maximum of $|\bar D_f-\E_+[D_f\mid{\rm train}]|$. The Euclidean norm bounds this maximum, and Jensen's inequality yields the last term of \eqref{eq:reusebound}.
\end{proof}
For CSM with the full ridge pilot, $\mathfrak B_r$ follows from \eqref{eq:rankmoment} with $m=n$. Writing $H=FH_\lambda^{-1}F^\top$ and stacking the vectorized $R(X_i)$ as rows of $R_0$, conditional centering gives
$n e^2=\E[\|(I-H)R_0\|_F^2+\sum_i(H^\top H)_{ii}\operatorname{tr}(\Sigma_i)]$.
The sub-Gaussian assumption concerns the conditional law on positive paths. The validation bound assumes selection by a single squared loss. The second step of WCSM-A in \cref{app:reference12} uses a different criterion.

\paragraph{Restricting the slope.}
For a fixed rank-$k$ spatial projector $Q$, suppose the collection contains for each $r$ the untruncated fit $\widehat P_r\sum_i B_i W_i(x)$ with $W_i(x)=a_i(x)Q+(I-Q)/n$. In \eqref{eq:reusebound} one may replace $(b_*+\sqrt{\nu_r})^2$ by
\[
 \E_{\rm train}\E_+\Big\|\sum_i R(X_i)W_i(X)-R(X)\Big\|_F^2
 + L\sigma_B^2\big(k\,\E_{\rm train}\|U\|_F^2+(d-k)/n\big).
\]
After separating $A(\widehat P_r)$, bound the remaining projected error by the unprojected error before taking expectations. Conditional centering removes the cross term. The covariance bound applies since $\sum_i\|W_i(x)\|_F^2=k\|a(x)\|^2+(d-k)/n$. The term $(d-k)/n$ accounts for estimation of the pooled mean. The risk here concerns regression under the validation law. Recall on a different image split requires a separate comparison.

\section{Coupled score and observation errors}\label{sec:jointmain}
The two processes share the initial state, launch $X$ and Brownian motion. The scores, fitted rule, event cutoffs, basis and projector $P$ are fixed throughout.

\subsection{Endpoint stability}\label{app:scoreproof}
Write $u$ for elapsed variance, $v(u)=v_{\max}-u$ and $T=v_{\max}-v_{\min}$ with $v_{\min}>0$. For reference and learned scores $s_u$ and $\widehat s_u$, use the coupling
\begin{align*}
 dY_u&=s_u(Y_u)\,du+dW_u, & d\bar Y_u&=\widehat s_u(\bar Y_u)\,du+dW_u,\\
 \widehat Y_{j+1}&=\Psi_j(\widehat Y_j)+\Delta W_j, & \Psi_j(y)&=y+h_j\widehat s_{u_j}(y),
\end{align*}
where $0=u_0<\cdots<u_N=T$, $h_j=u_{j+1}-u_j$ and $Y_0=\bar Y_0=\widehat Y_0$. For a common Borel set $A$ define $C=\one_A(Y_T)$, $\widehat C=\one_A(\widehat Y_N)$ and $\delta=\P(C\ne\widehat C)$. Write $\|\cdot\|_2$ for the root mean square Euclidean norm.

\begin{theorem}[Score error, discretization and boundary mass]\label{thm:mainjoint}
Suppose the strong solutions exist, the displayed norms are finite, and $\widehat s_u$ has deterministic spatial Lipschitz modulus $\ell(u)$ integrable in time and finite at grid points. Define
\begin{align*}
 \epsilon_{\rm sc}^2&=\int_0^T\|\widehat s_u(Y_u)-s_u(Y_u)\|_2^2\,du,
 & L_*^2&=\int_0^T\exp\left(2\int_u^T\ell(v)\,dv\right)du,\\
 w_j&=\prod_{k=j+1}^{N-1}\mathrm{Lip}(\Psi_k),
 & m_A(h)&=\P(\mathrm{dist}(Y_T,\partial A)\le h).
\end{align*}
With empty products equal to one, set
\[
 \epsilon_{\rm disc}=\sum_{j=0}^{N-1} w_j
 \left\|\int_{u_j}^{u_{j+1}}
   [\widehat s_v(\bar Y_v)-\widehat s_{u_j}(\bar Y_{u_j})]\,dv\right\|_2 .
\]
Then for $a=L_*\epsilon_{\rm sc}+\epsilon_{\rm disc}$,
\begin{equation}\label{eq:scoremargin5}
 \|\widehat Y_N-Y_T\|_2\le a,\qquad
 \delta\le\min\{1,\inf_{h>0}[m_A(h)+a^2/h^2]\}.
\end{equation}
\end{theorem}
\begin{proof}
Subtracting the two stochastic equations cancels the noise. Insert $\widehat s_u(Y_u)$ in the drift difference and apply Gronwall's inequality to bound the endpoint distance by the integral of $|\widehat s_u(Y_u)-s_u(Y_u)|$ against $e^{\int_u^T\ell(v)dv}du$. Cauchy--Schwarz and expectation give $L_*\epsilon_{\rm sc}$. At each Euler step, adding and subtracting $\Psi_j(\bar Y_{u_j})$ propagates the previous error by at most $\mathrm{Lip}(\Psi_j)$ and adds the local integral error. Iteration gives $\epsilon_{\rm disc}$. If the labels differ, the segment joining the two endpoints meets $\partial A$. Either the reference endpoint is within $h$ of this boundary or the displacement exceeds $h$. Apply Markov's inequality.
\end{proof}

If $m_A(h)\le c h^\gamma$ near zero for some $\gamma>0$, the choice $h=a^{2/(\gamma+2)}$ gives $\delta=O(a^{2\gamma/(\gamma+2)})$ as $a\downarrow0$. If the numerical classifier uses a different set $\widehat A$, the bound for label disagreement acquires the extra term $\P(\widehat Y_N\in A\triangle\widehat A)$.

\paragraph{Denoising loss.}
Suppose $Y_u$ has the density $\rho_v$ of $Z_v=Y_{\rm clean}+\sqrt v\,G$ for independent standard Gaussian $G$, and the reference drift is $s_u=\nabla\log\rho_v$, where $u=v_{\max}-v$. Differentiating the convolution gives $s_u(Z_v)=\E[-G/\sqrt v\mid Z_v]$. For $\mathcal D_v(a)=\|a_u(Z_v)+G/\sqrt v\|_2^2$, orthogonality and a change of variables yield
\[
 \epsilon_{\rm sc}^2=\log(v_{\max}/v_{\min})\,
 \E_v\!\left[v\{\mathcal D_v(\widehat s)-\mathcal D_v(s)\}\right],
 \qquad \log v\sim{\rm Unif}[\log v_{\min},\log v_{\max}] .
\]
For a loss averaged over coordinates, as in Appendix~\ref{app:mnist12}, the right side must also be multiplied by the state dimension. Only the excess above $\mathcal D_v(s)$ measures score error. The experiments evaluate recall relative to the numerical teacher, whose measured denoising loss includes the irreducible term.

\subsection{Projection of the label error}
Write $\widehat p=\P(\widehat C=1\mid X)$, $\widehat M=\E[\widehat C B\mid X]=\widehat p\,\widehat R$ with $\widehat R=0$ where $\widehat p=0$, and $\widehat{\mathcal R}(f)=\E[\|f-\widehat R\|_F^2\mid\widehat C=1]$. Suppose both $\alpha$ and $\widehat\alpha=\P(\widehat C=1)$ are positive. Define $\widehat\Delta_P$ by replacing $M$ with $\widehat M$ in \eqref{eq:advstar}. We retain $\widehat G$ for the gain of the fitted line evaluated against $C$.

\begin{theorem}[Error of the fitted observation]\label{thm:joint5}
Let $K$ be the normalization of $Pf$ in \eqref{eq:labk8}, with $\widehat{\mathcal R}(f)<\infty$. Write $\mathbb R_+K=\{aK:a\ge0\}$ and $e_C^2=\delta-\E(p-\widehat p)^2$. Then
\begin{equation}\label{eq:joint5}
 \sqrt{\ell_P(K)}
 \le\left(\E\,\mathrm{dist}_F^2(PM,\mathbb R_+K)\right)^{1/2}
 \le e_C+\sqrt{\widehat\alpha\,\widehat{\mathcal R}(f)} .
\end{equation}
Moreover $|\sqrt{\Delta_P}-\sqrt{\widehat\Delta_P}|\le e_C$. If $f=Pf$, the right side of \eqref{eq:joint5} also bounds $\sqrt{G_{\rm ad}-\widehat G-\mathcal T}$ for the reference label.
\end{theorem}
\begin{proof}
The coordinates of $M-\widehat M$ are the conditional inner products of $C-\widehat C-(p-\widehat p)$ with the entries of $B$. The conditional Bessel inequality gives
\[
 \E\|M-\widehat M\|_F^2\le \E\operatorname{Var}(C-\widehat C\mid X)
 =\delta-\E(p-\widehat p)^2 .
\]
The ray contains $\widehat p Pf$ even when $Pf=0$. The triangle inequality gives
\[
 \|PM-\widehat p Pf\|_{L^2}
 \le \|M-\widehat M\|_{L^2}+\|\widehat p(\widehat R-f)\|_{L^2}
 \le e_C+\sqrt{\widehat\alpha\,\widehat{\mathcal R}(f)},
\]
where the last inequality uses $\widehat p^2\le\widehat p$. Apply the common-line distance formula in \cref{app:energy6} for the gap estimate. If $f=Pf$, one may begin with $M$ in place of $PM$ and use the same point on the ray. Then \cref{thm:budget} gives the full within-basis residual.
\end{proof}
By \eqref{eq:advstar}, if $\sqrt{\widehat\Delta_P}>2e_C+\sqrt{\widehat\alpha\,\widehat{\mathcal R}(f)}$, the fitted line has strictly higher affine gain for $C$ than any fixed line in $P$. For fixed teachers and matched launch laws, if $\E_{\rm train}\widehat{\mathcal R}(f)\le\mathcal U_n$ as in \cref{thm:rankreuse}, Jensen's inequality gives $\E_{\rm train}\ell_P(K)\le(e_C+\sqrt{\widehat\alpha\,\mathcal U_n})^2$.

\paragraph{Recall under a change of label.}
Fix a decision $D$ on the coupled paths. The two laws conditional on a positive label have densities $C/\alpha$ and $\widehat C/\widehat\alpha$ with respect to the common law. Their overlap integrates to $\P(C=\widehat C=1)/\max(\alpha,\widehat\alpha)$. Total variation therefore gives
\begin{equation}\label{eq:recalltransfer5}
 |\Rec_C(D)-\Rec_{\widehat C}(D)|
 \le\frac{\delta+|\alpha-\widehat\alpha|}{2\max(\alpha,\widehat\alpha)} .
\end{equation}
When both labels are rare, even a small unconditional disagreement may give a large bound. In the image studies, agreement between the additional classifiers and the numerical teacher does not determine the error relative to an ideal score.

\paragraph{Transfer under partial observation.}
Keep the kernel $K(X)$, the map from the full initial state to $X$ and the conditional law of $(B,\widehat C)$ given that state fixed. Suppose $B$ is standard Gaussian conditionally on each initial state. For a law $\nu$ of the full initial state put
$\mathcal J_\nu=\E_\nu\mathrm{dist}_F^2(\E_\nu[\widehat C B\mid X],\mathbb R_+K(X))$.
Along any fixed unit direction the conditional first moment of $\widehat C B$ is at most the expected positive part of a standard normal, $a_0=1/\sqrt{2\pi}$. Thus the conditional mean has norm at most $a_0$ given the full state and also given $X$. Subtracting its projection onto the ray gives a residual in the polar half-space. Completing the square with this residual as optimizer yields
\[
 \mathcal J_\nu=\sup_{\|V(X)\|_F\le a_0,\ \langle V(X),K(X)\rangle_F\le0}
 \E_\nu[2\widehat C\langle B,V(X)\rangle_F-\|V(X)\|_F^2].
\]
Given the full state the expected integrand lies in $[-3a_0^2,a_0^2]$. Its oscillation is therefore at most $4a_0^2=2/\pi$, uniformly in $V$. It follows that $|\mathcal J_{\nu_1}-\mathcal J_{\nu_2}|\le(2/\pi)\sup_A|\nu_1(A)-\nu_2(A)|$. The bound compares the full initial laws because unobserved coordinates can change the conditional moment even when the two laws of $X$ agree.

\section{Nonlinear decisions and fixed output rates}\label{app:nonlinear6}

\subsection{Gaussian projection and posterior regret}\label{app:posterior19}
Condition on the fit. Given a sub-$\sigma$-field $\mathcal I$ of $\sigma(X,\mathcal W)$, write $\eta_{\mathcal I}=\E[C\mid\mathcal I]$. For any real $c$, a decision $D$ of mass $\beta$ based on $\mathcal I$ and independent private randomness satisfies
\[
 \E[CD]=c\beta+\E[(\eta_{\mathcal I}-c)D]\le c\beta+\E(\eta_{\mathcal I}-c)_+ .
\]
Choose $c$ so that $\P(\eta_{\mathcal I}>c)\le\beta\le\P(\eta_{\mathcal I}\ge c)$. Selecting above $c$ and randomizing at ties to fill the remaining mass attains equality. The cutoff may depend on the chosen line.

To measure what is lost by fixing the line, consider a square-integrable payoff $Y$. Its conditional expectation $f=\E[Y\mid X,\mathcal W]$ has the expansion
\[
 f=\E[Y\mid X]+\sum_{j\ge1}\mathcal I_j(T_j(X)).
\]
Here $T_j(X)$ is an $X$-measurable symmetric tensor of order $j$. For a unit vector $u$, $\mathcal I_j$ maps $u^{\otimes j}$ to the normalized Hermite polynomial $\mathrm{He}_j(Z_u)/\sqrt{j!}$. Matching powers in
$\E[\exp(aZ_u-a^2/2)\exp(bZ_v-b^2/2)]=\exp(ab\langle u,v\rangle)$
and polarizing gives an isometry on symmetric tensors, with different degrees orthogonal. Products of Hermite polynomials are complete on each finite set of independent Gaussian coordinates. Conditioning on $X$ and successively more coordinates of an orthonormal basis gives the expansion in $L^2$, since $\mathcal W$ is independent of $X$ \citep[see also][]{bietti2025gaussian}.

Let $T_{j,(1)}:\mathcal H^{\otimes(j-1)}\to\mathcal H$ contract the last $j-1$ indices. Define
\[
 Q_Y=\sum_{j\ge1}\E T_{j,(1)}T_{j,(1)}^*,\qquad
 \delta_Y=\operatorname{tr}(Q_Y)-\lambda_1(Q_Y).
\]
The series converges in trace norm since the summands are positive and their traces sum to $\E\operatorname{Var}(f\mid X)$. Conditioning on $X,Z_k$ for a fixed unit $k$ retains the coefficient $\langle T_j,k^{\otimes j}\rangle$ in degree $j$. Its absolute value is at most $\|T_{j,(1)}^*k\|$. Thus
\begin{align}
 \E\operatorname{Var}(Y\mid X,Z_k)
 &=\E\operatorname{Var}(Y\mid X,\mathcal W)
   +\sum_{j\ge1}\E[\|T_j\|^2-|\langle T_j,k^{\otimes j}\rangle|^2]\nonumber\\
 &\ge \E\operatorname{Var}(Y\mid X,\mathcal W)+\delta_Y .
 \label{eq:residual6}
\end{align}
If $\delta_Y=0$, take a leading unit eigenvector $k$ of $Q_Y$, arbitrary if $Q_Y=0$. The expected squared residuals off this line in the first index sum to zero. Each therefore vanishes almost surely, and symmetry gives $T_j(X)\in\mathbb R k^{\otimes j}$ for every $j$. Thus $f$ is measurable with respect to $(X,Z_k)$. Conversely such a representation gives $\delta_Y=0$. For $Y=D_a$, each tensor is $c_j(X)K_X^{\otimes j}$ and the conditional Parseval identity gives $\sum_{j\ge1}c_j(X)^2=a_X(1-a_X)$, hence $Q_Y=Q_a$.

\paragraph{Regret of a fitted decision.}
Let $F=\one_{\{\eta>c\}}$ have mass $\beta$ as in \cref{thm:bayes6}. The tensor definition of $Q_F$ applies even when no single adaptive projection determines $F$. Put
\[
 B_c(d)=\int_0^1[d-\P(|\eta-c|\le u)]_+\,du.
\]
For any adaptive decision $D_a$ of mass $\beta$ based on $(X,\mathcal W)$ and independent private randomness,
\[
 \alpha\left(\Rec(D_a)-\sup_{D\in\mathcal F_{\rm fix}(\beta)}\Rec(D)\right)
 \ge B_c(2\Lambda_\beta(\delta_F))-\E[|\eta-c|\one_{\{D_a\ne F\}}].
\]
\begin{proof}
For $D\in\mathcal F_{\rm fix}(\beta)$, \eqref{eq:residual6} gives $\operatorname{Var}(\E[F\mid X,Z_k])\le v-\delta_F$. Private randomness leaves this conditional mean unchanged. Cauchy--Schwarz yields $\E[FD]\le\beta^2+\sqrt{v(v-\delta_F)}$, hence $\P(F\ne D)\ge2\Lambda_\beta(\delta_F)$. For any admissible rule of mass $\beta$,
\[
 \E[C(F-D)]=\E[(\eta-c)(F-D)]=\E[|\eta-c|\one_{\{F\ne D\}}].
\]
The mass of disagreement outside $\{|\eta-c|\le u\}$ is at least $[\P(F\ne D)-\P(|\eta-c|\le u)]_+$. Integrating in $u$ from zero to one bounds the regret of each fixed-line rule from below. Subtracting the regret of $D_a$ gives the assertion.
\end{proof}
If $\P(|\eta-c|\le u)\le A u^\gamma$ for $0<u\le1$, $A\ge1$, $\gamma>0$, integration gives $B_c(d)\ge\gamma A^{-1/\gamma}d^{1+1/\gamma}/(1+\gamma)$ for $0\le d\le1$. With ties the regret bound still holds for any full-information threshold indicator of mass $\beta$ that splits the ties measurably. Disagreement on the tie set contributes no regret.

\subsection{Noise and state energies}
Let $\mathsf P_a$ denote the Ornstein--Uhlenbeck semigroup acting on the Gaussian coordinates alone, with multiplier $e^{-aj}$ at degree $j$. Then
\[
 Q_Y=2\int_0^\infty \E[\nabla_{\mathcal W}\mathsf P_a f\otimes\nabla_{\mathcal W}\mathsf P_a f]\,da .
\]
Here $\nabla_{\mathcal W}$ is the gradient in the Gaussian coordinates. Differentiation contracts one tensor index with factor $\sqrt j$. Orthogonality removes cross terms and $2\int_0^\infty j e^{-2aj}\,da=1$. Boundedness of $j e^{-2aj}$ for fixed $a>0$ gives a square-integrable derivative, and summability of the traces gives convergence of the integral in trace norm. Gradient methods also give upper bounds for smooth approximation errors \citep{zahm2020gradient}. The lower bound \eqref{eq:residual6} requires no derivative of the indicator.

For $Y=C$ the first tensor is $T_1=g_X$ by \eqref{eq:generic}. For each fixed line the trace lost in the first tensor index is a sum of nonnegative contributions. Keeping only degree one and applying the contraction $P\mathcal B^*$ to the field and the line gives
\[
 \delta_C\ge\inf_{\|k\|_{\mathcal H}=1}\E\,\mathrm{dist}_{\mathcal H}^2(g_X,\mathbb R k)\ge\Delta_P .
\]
In the killing model of \cref{app:lifetime}, suppose the underlying diffusion path is a measurable function of $(Y_s,\mathcal W)$. Write $C=H_s+M^{\rm c}+M^{\rm d}$, where $M^{\rm c}$ is the Brownian integral and $M^{\rm d}=-\int_s^t h_r\,dJ_r^{\rm d}$. Given $(Y_s,\mathcal W)$ the unkilled path is specified. Averaging over the independent clock gives $\E[M^{\rm d}\mid Y_s,\mathcal W]=0$ by compensation at the resulting deterministic hazard. Independence of the increments also gives $\E[H_s\mid X,\mathcal W]=p(X)$. Thus
\[
 C-\E[C\mid X,\mathcal W]
 =(H_s-p(X))+M^{\rm d}+(M^{\rm c}-\E[M^{\rm c}\mid X,\mathcal W]).
\]
The first two terms are orthogonal to each other, to $M^{\rm c}$ by martingale orthogonality, and to functions of $(X,\mathcal W)$ by the conditional means just calculated. Since $\E[(M^{\rm d})^2]=\mathcal K$, \eqref{eq:residual6} yields, for every fixed unit $k\in\mathcal H$,
\[
 \E\operatorname{Var}(C\mid X,Z_k)
 \ge \E\operatorname{Var}(H_s\mid X)+\mathcal K+\Delta_P .
\]

\subsection{Oriented moments and Gaussian tails}\label{app:orient8}
\begin{proof}[Proof of \cref{prop:orient8}]
Condition on $X$ and write $Z=Z_K$. For $0<p<1$, put $z=\Phi^{-1}(1-p)$. Since $D_p$ and $C$ have equal conditional mass, false positives and false negatives each have mass $a\le\min(p,1-p)$. Thus
\[
 \mathcal J(p)-u_X=\E[(Z-z)(D_p-C)\mid X]=\E[|Z-z|\one_{\{C\ne D_p\}}\mid X].
\]
The least costly errors on each side of $z$ fill the adjacent interval of Gaussian mass $a$ \citep[see the proof of Proposition~4]{barchiesi2017sharp}. Indeed, let $b(Z)$ be the error probability given $X,Z$ and $b_*$ the interval indicator on that side. With $d$ its outer distance from $z$, $(|Z-z|-d)(b-b_*)\ge0$ there and $b-b_*$ integrates to zero. The case of a whole half-line follows by passage to the limit. Integrating over both intervals gives
\[
 \mathcal J(p)-u_X\ge 2\mathcal J(p)-\mathcal J(p-a)-\mathcal J(p+a)
 =\int_{-a}^{a}\frac{a-|v|}{\mathcal J(p+v)}\,dv
 \ge\frac{a^2}{\mathcal J(p)} .
\]
The identity follows from $\mathcal J''=-1/\mathcal J$, with endpoint limits. For $a>0$ apply Jensen's inequality to the convex function $1/\mathcal J$ under the normalized triangular weight. At $p=0,1$, $C=D_p$ almost surely and $\mathcal J(p)=u_X=0$. Finally, the conditional mismatch is $2a$ and the nested thresholds $D_p,D_q$ differ on mass $|p-q|$. Averaging proves the claim.
\end{proof}

For $K=PK$ as in \eqref{eq:labk8}, write $u_X=\langle M(X),K\rangle_F$ and put $e_+^2=\E\,\mathrm{dist}_F^2(PM,\mathbb R_+K)=\operatorname{tr}(A_P)-\E[(u_X)_+^2]$. The signed moment at conditional mass $p$ is at most $\mathcal J(p)$ in every unit direction, so $|u_X|\le\|PM\|_F\le \mathcal J(p)$. Since $s(s-u)\le2[s^2-(u_+)^2]$ for $|u|\le s$, Jensen's inequality gives
\[
 \P(C\ne D_q)\le
 2\sqrt{2\{\E[\mathcal J(p)^2]-\operatorname{tr}(A_P)+e_+^2\}}+\E|p-q| .
\]
Equation~\eqref{eq:joint5} controls the ray error. The term $\E|p-q|$ may remain positive even when the marginal rates agree.

\subsection{Separation of affine gain and recall}\label{app:symmetric6}
\paragraph{Positive affine gap with a fixed optimal decision.}
Let $X$ be uniform on $\{2,3\}$ and independent of $B\sim N(0,I_3)$. Let $F$ indicate a symmetric two-sided tail of $B_1$ of mass $0<\alpha<1$ and $G$ the upper tail of $B_X$ of the same mass. A coin independent of $(X,\mathcal W)$ selects $C=F$ with probability $1-\epsilon$ and $C=G$ otherwise, where $0<\epsilon<1/2$. The conditional first moment $\epsilon \mathcal J(\alpha)e_X$ gives a positive affine gap with all coordinates available. Yet $(1-\epsilon)F+\epsilon G$ ranks every $F=1$ above every $F=0$. At rate $\alpha$, the fixed first axis attains optimal recall $1-\epsilon+\epsilon\alpha$. Thresholding along the conditional first moment gives only $\epsilon+(1-\epsilon)\alpha$.

\paragraph{Zero affine gap with a strict recall advantage.}
With $B,X$ as in \eqref{eq:example8}, set $z=\Phi^{-1}(.995)$ and $F=\one_{\{|B_X|>z\}}$. With probability $.8$ use $F$ and otherwise draw a Bernoulli$(.01)$ label. Both auxiliary draws are independent of each other and of $(X,\mathcal W)$. Symmetry gives $g_X=0$ and $Q_F$ has four equal positive eigenvalues. At rate $.01$ the fixed-line recall bound for $F$ gives $.8(.505)+.002=.406$ for the noisy label. The adaptive decision $F$ attains $.802$. Integrating $(x^2-1)\phi(x)$ over the two tails gives
\[
 \E[C(BB^\top-I_4)\mid X=i]=1.6z\phi(z)e_i e_i^\top .
\]
For each launch category a leading eigenvector of the average of $BB^\top-I_4$ on positive paths estimates this axis \citep{li1992phd}. The conditional means entering CSM vanish here. In ten independent fits with 200,000 natural training paths each, a two-sided threshold along the estimated axis gave $77.47\%$ mean population recall. We integrated bivariate Gaussian tails at the fitted directions using their components along $e_i$ as correlations. The same rule along the fitted conditional positive mean gave $31.27\%$.

\subsection{Comparing two scores at a fixed batch quota}\label{app:quota15}
Under a fixed quota, an additional selection displaces the path at the cutoff. Its label enters the denominator of empirical recall.

Condition on the fits. Let $S_a,S_f$ be scores on a fresh path with binary label $C$ of mean $\alpha>0$. For each marginal distribution function $G_j$, $j\in\{a,f\}$, define the randomized rank
\[
 U_j=1-G_j(S_j)+V_j\{G_j(S_j)-G_j(S_j^-)\}.
\]
Here $V_a,V_f$ are i.i.d.\ uniform on $[0,1]$ and independent of the scores and label. We use the same draws to break ties in the ranking. Each $U_j$ is uniform on $[0,1]$, with smaller values ranked first. The population recall difference at rate $t$ is
\[
 D(t)=\P(U_a\le t\mid C=1)-\P(U_f\le t\mid C=1).
\]
For scores $c(X)+Z_{K_j}$ with common offset $c(X)$ and unit directions chosen at launch, the marginal laws coincide since each $Z_{K_j}$ is standard normal given $X$.

On $n$ independent copies of the path, select the $k$ smallest ranks, $1\le k<n$. Let $H_j$ denote the hit count, $N$ the number of positives and $\widehat R_j=H_j/N$, set to zero for $N=0$. Draw $I$ uniformly from $\{0,\ldots,n-1\}$. Given $I$, draw $n-1$ independent competitors. The first $I$ have the law of $(U_a,C)$ and the remainder that of $(U_f,C)$. Write $T$ for their $k$th smallest rank and $L$ for the number of positives among all competitors except the one at $T$. Marginally $T\sim\mathrm{Beta}(k,n-k)$, and $L$ may depend on $T$.

\begin{theorem}[Recall under a fixed quota]\label{thm:quota15}
With the preceding conventions,
\begin{equation}\label{eq:quota15}
 \E[\widehat R_a-\widehat R_f]
   = n\alpha\,\E\!\left[\frac{D(T)}{1+L}\right],
 \qquad
 \frac{\E[H_a-H_f]}{n\alpha}=\E[D(T)].
\end{equation}
For fixed joint laws of rank and label, $\E\widehat R_a\ge\E\widehat R_f$ for every $n,k$ if and only if $D\ge0$ on $[0,1]$. In this case $D(t)>0$ at one interior point implies a strict expected gain for every such quota.
\end{theorem}

\begin{proof}
Replace the ranks $U_f$ by $U_a$ one row at a time. At replacement $i+1$ the other rows have the competitor law given $I=i$. Hold them fixed. Let $J$ be the label at $T$, $m=L+J$ their total positive count and $h$ their hits among the best $k$. Inserting $(U,C)$ gives recall
\[
 \frac{h+\one_{\{U\le T\}}(C-J)}{m+C},
\]
with $0/0=0$. Since the marginal law of $C$ is unchanged, the term $h/(m+C)$ cancels in expectation. The probability of inserting a positive ahead of the cutoff changes by $\alpha D(T)$. For a negative the change is $-\alpha D(T)$, since each marginal rank enters with probability $T$. Thus the conditional change in expected recall is
\[
 \alpha D(T)\left(\frac{1-J}{m+1}+\frac{J}{m}\right)
   =\frac{\alpha D(T)}{1+L},
\]
where $J/m=0$ if $m=0$. For hits the change is $\alpha D(T)$. Summing over replacements proves \eqref{eq:quota15}.

For $s<t$, both conditional rank distributions increase by amounts in $[0,(t-s)/\alpha]$, so $D$ is $1/\alpha$-Lipschitz. Sufficiency and strictness follow from the positive weight and full support of the beta law. Conversely, $|H_a-H_f|\le N$, so replacing $N$ by $n\alpha$ costs at most $\E|N-n\alpha|/(n\alpha)$. Using the mean and variance of $T$ gives
\[
 \left|\E[\widehat R_a-\widehat R_f]-D(k/n)\right|
 \le \sqrt{\frac{1-\alpha}{n\alpha}}+
       \frac1\alpha\sqrt{\frac{k(n-k)}{n^2(n+1)}} .
\]
Take $n\to\infty$ along quotas with $k/n\to t$ for each $0<t<1$. At the endpoints $D$ vanishes.
\end{proof}

\paragraph{A local condition.}
A gain near $k/n$ may suffice even when the curves cross elsewhere. If $D\ge\delta>0$ on an interval $A$, then
\[
 \E[\widehat R_a-\widehat R_f]\ \ge\
 \delta\{1-(1-\alpha)^n\}-(1+\delta)n\alpha\,\P(T\notin A).
\]
Indeed $D(T)\ge\delta-(1+\delta)\one_{\{T\notin A\}}$ and $(1+m)^{-1}\le(1+L)^{-1}\le1$. Since $m\sim\mathrm{Bin}(n-1,\alpha)$, integrating $\E[x^m]=(1-\alpha+\alpha x)^{n-1}$ from zero to one gives the first term after multiplication by $n\alpha\delta$.

\section{Estimation in the Gaussian group model}\label{app:moreest}
\subsection{Pooling the coordinates outside a signal subspace}
\begin{proposition}[Restriction of the centered slope]\label[proposition]{prop:slope13}
In \eqref{eq:two11} suppose both normals are supported on the first $k$ axes, $2\le k<d$. Use the group mean on these axes and the pooled mean elsewhere. Given nonempty groups, this rule strictly improves expected affine gain and expected recall at threshold $z$ over the unrestricted group fit.
\end{proposition}
\begin{proof}
Condition on the counts and the first $k$ training coordinates. In group $x$ the two estimates have the same positive component $\overline Y_x$ along $u_x$. Beyond $k$ their squared norms have laws $\chi^2_{d-k}/n$ and $\chi^2_{d-k}/N_x$ respectively. Since $N_x<n$, the first law is strictly smaller in stochastic order. Both squared correlation and recall strictly decrease with the added squared norm. Averaging over the first $k$ coordinates and the two groups proves both assertions.
\end{proof}

Conditional on the counts alone, the squared norm of the component orthogonal to $u_x$ has law $\chi^2_{k-1}/N_x+\chi^2_{d-k}/n$ with independent terms. For $n/d\to\tau\in(0,\infty)$ and $k/d\to\gamma$, its conditional mean tends in probability to $(1+\gamma)/\tau$ and its conditional variance vanishes in probability. This multiplies both critical ratios by $(1+\gamma)/2$ for $\omega>0$. Conversely, moving the sign-dependent coordinate past $k$ makes the restricted fit converge to $e_1$ for fixed $d$ as $n\to\infty$. Its limiting recall $H(\omega)$ is strictly below one for $\omega>0$.

\subsection{Choosing a subspace on the fitting sample}\label{app:learn17}
In the $g$-group model of \cref{sec:opt17} we use the same positive observations to choose a projector and estimate the directions. Fix a nonempty finite list $\mathcal Q$ of projectors independently of these observations. Let $N_j$ count observations in group $j$. When all groups are represented, for $Q\in\mathcal Q$ of rank $k$ put
\[
 y_j=\bar B_j/m,\qquad w_j=\{\bar B+Q(\bar B_j-\bar B)\}/m,\qquad
 s_{jk}=\frac{k/N_j+(d-k)/n}{m^2}.
\]
Since the pooled and group means share observations, $y_j^\top w_j$ contains a noise term even when $Q=0$. Subtract its leading term and set
\[
 \widehat{\mathcal H}(Q)=\frac1g\sum_j h\left(\left[\frac{y_j^\top w_j-s_{jk}}{\|w_j\|}\right]_{[-1,1]}\right).
\]
The brackets denote clipping to $[-1,1]$. Choose the first maximizer in the list, taking a summand to be zero when $w_j=0$. If a group is empty, return the first candidate.

\begin{theorem}[Selection using positive paths]\label{thm:learn17}
In the Gaussian group model fix $g,z,b$ and bound $d/n$ above and away from zero. There exist constants $c,C>0$ depending only on these bounds and $g,z,b$ such that, for $t=\log(100g|\mathcal Q|/\delta)\le cn$ and $0<\delta<1$, with probability at least $1-\delta$,
\[
 \max_{Q\in\mathcal Q}
 \max\{|R_Q-\mathcal H(Q)|,\,|\widehat{\mathcal H}(Q)-R_Q|\}
 \le C\sqrt{t/n}.
\]
Consequently the rule maximizing $\widehat{\mathcal H}$ loses at most $2C\sqrt{t/n}$ in population recall against the best fit in the list. The bound requires no concavity assumption.
\end{theorem}
\begin{proof}
Condition on the list. The groups remain uniform on positive paths. With failure probability at most $2g e^{-t}$, $|N_j/n-1/g|\le\sqrt{t/(2n)}$ for all $j$, by the Bernoulli exponential bound. Take $c$ small so that $N_j\ge n/(2g)$ and condition on these counts. Write $a_j=(m^2 N_j)^{-1}$ and couple
\[
 y_j=u_j+G_j+e_j,\qquad G_j\sim N(0,a_j I_d)
\]
with independent $G_j$. Only the coordinate along $u_j$ was truncated. Replace its centered noise by an independent Gaussian to get $G_j$ and put the difference in $e_j$. A standard normal conditioned to exceed $z$ and centered at $m$ has moment generating function $e^{s^2/2-sm}\Phi(s-z)/\alpha\le e^{s^2/2}$, since $\log\Phi$ is concave with derivative $m$ at $-z$ (differentiate and use $\phi(x)+x\Phi(x)>0$). Thus $\max_j\|e_j\|=O(\sqrt{t/n})$ except on an event of probability at most $2ge^{-t}$.

Put $G_*=\sum_i(N_i/n)G_i$ and $\xi_j=QG_j+(I-Q)G_*$. Then $w_j=v_j+\xi_j+O(\sqrt{t/n})$ in norm, using the count bound. Both $\mathrm{Cov}(\xi_j)$ and $\mathrm{Cov}(G_j,\xi_j)$ equal $a_j Q+(nm^2)^{-1}(I-Q)$. Their trace $s_{jk}$ differs from $\nu_k$ by $O(\sqrt{t/n})$.

For each group and candidate, the centered squared norms of $G_j,\xi_j,G_j+\xi_j$ and their scalar products with $u_j,v_j$ are all $O(\sqrt{t/n})$ except on an event of probability at most $18e^{-t}$. Indeed all three Gaussian covariances have norm $O(1/n)$ and trace $O(1)$. For eigenvalues $\lambda_i$, the log moment generating function of the centered squared norm is $\sum_i[-s\lambda_i-\frac12\log(1-2s\lambda_i)]\le 2s^2\sum_i\lambda_i^2$ when $|s|\max_i\lambda_i\le1/4$. Apply the exponential bound at $|s|$ proportional to $\sqrt{nt}$, and the Gaussian tail bound to the linear terms.

A union bound and polarization now give, for every group and candidate,
\[
 \max\left\{\big|\|w_j\|^2-\|v_j\|^2-\nu_k\big|,\,
 |y_j^\top w_j-s_{jk}-u_j^\top w_j|,\,
 |u_j^\top(w_j-v_j)|\right\}\le C_1\sqrt{t/n} .
\]
Since $\|v_j\|\le\sqrt2$ and $\nu_k$ is bounded below, the limiting ratios stay in a compact subset of $(-1,1)$. For sufficiently small $c$ this holds also for the perturbed ratios. We now use the bounded derivative of $h$ on this set to compare the two maximizers.
\end{proof}

If $\log|\mathcal Q|=o(n)$ and the list contains the contrast space, the selected fit attains the limit in \cref{thm:optimal17} under its threshold condition. Indeed take $\delta=n^{-1}$. The simultaneous bound compares the selected fit to the contrast fit from below and to \eqref{eq:envelope17} from above.

Independence of the list and the sample is essential even for a single candidate, as the empirical contrast following \cref{prop:known} shows.

\subsection{Expected recall loss at finite sample size}\label{app:bias19}

For one prespecified projector, \cref{thm:learn17} bounds the random error by $O_{\P}(n^{-1/2})$. The error in expected recall admits a finer bound.

\begin{proposition}\label[proposition]{prop:bias19}
Fix $g,z,b$ and impose the aspect ratio bounds of \cref{thm:learn17}. Uniformly over the normals and all projectors independent of the fitting sample,
\[
 \big|\E R_Q-\E\mathcal H(Q)\big|\le C/n.
\]
If $\chi_*<2$, there are constants $c,C>0$ depending only on $g,z,b$ and the aspect ratio bounds such that
\[
 c\,\E[L_Q+x]-C/n\ \le\ F_{\nu_0}(1)-\E R_Q\ \le\ C\,\E[L_Q+x]+C/n .
\]
\end{proposition}
\begin{proof}
Condition on $Q$. It suffices to consider large $n$, as the constants can absorb finitely many small sample sizes. Let $\mathcal G=\{\min_i N_i\ge n/(2g)\}$. Its complement has exponentially small probability. On $\mathcal G$, symmetry gives $\E[N_i/n\mid\mathcal G]=1/g$. The second and fourth centered moments of $N_i/n$ are $O(n^{-1})$ and $O(n^{-2})$ respectively, by expanding sums of independent centered indicators before conditioning. Taylor expansion of the reciprocal on $[1/(2g),1]$ gives $\E[1/N_i\mid\mathcal G]=g/n+O(n^{-2})$.

Given the counts, $w_j$ has mean $\mu_j=Qu_j+(I-Q)\sum_i(N_i/n)u_i$. The conditional covariance of $y_i$ is
\[
 \{I-m(m-z)u_i u_i^\top\}/(N_i m^2),
\]
by integration of the truncated normal density. The isotropic terms contribute $s_{jk}$ to the trace of the covariance of $w_j$, and the rank-one terms contribute $O(1/n)$ on $\mathcal G$. Since $\E[\mu_j\mid\mathcal G]=v_j$ and $\E[\|\mu_j-v_j\|^2\mid\mathcal G]=O(n^{-1})$, the vectors
\[
 T_j=(u_j^\top w_j,\|w_j\|^2),\qquad \vartheta_j=(u_j^\top v_j,\|v_j\|^2+\nu_k)
\]
satisfy $\|\E[T_j\mid\mathcal G]-\vartheta_j\|=O(n^{-1})$.

We also have $\E[\|T_j-\vartheta_j\|^2\mid\mathcal G]=O(n^{-1})$. Indeed, in the coupling of \cref{app:learn17} write $w_j=v_j+\xi_j+e$. The count bounds and the one-dimensional sub-Gaussian errors give $\E[\|e\|^4\mid\mathcal G]=O(n^{-2})$. Given the counts, $\xi_j$ has covariance $V$ with $\|V\|_{\rm op}=O(n^{-1})$ and trace $s_{jk}=O(1)$. Thus $\operatorname{Var}(\|\xi_j\|^2\mid (N_i))=2\,\operatorname{tr}(V^2)=O(n^{-1})$. The mean square of $s_{jk}-\nu_k$ on $\mathcal G$ is $O(n^{-1})$ by the same reciprocal bound. Expanding the squared norm and applying Cauchy--Schwarz to terms containing $e$ proves the claim.

The map $(a,t)\mapsto h(a/\sqrt t)$ has uniformly bounded first and second derivatives on a fixed neighborhood of the possible $\vartheta_j$, since $\nu_k$ is bounded away from zero and $\|v_j\|\le\sqrt2$. Outside this neighborhood the recall is bounded, so the error from its affine Taylor polynomial is still bounded by a constant times $\|T_j-\vartheta_j\|^2$, including the fallback. Averaging proves the first assertion.

For the lower bound use \eqref{eq:loss19} with $p<3$. For the upper bound expand $v\mapsto h(u_j^\top v/\sqrt{\|v\|^2+\nu_k})$ at $u_j$. On the ball of radius $\sqrt2$ its Hessian has bounded operator norm. Its gradient at $u_j$ is a common multiple of $u_j$. Both the average of $u_j^\top(u_j-v_j)$ and the average squared displacement equal $L_Q$. Finally $|F_{\nu_k}(1)-F_{\nu_0}(1)|\le Cx$.
\end{proof}

Writing $\Sigma_\Delta=g^{-1}\sum_j(u_j-\bar u)(u_j-\bar u)^\top$, we have
$L_Q+x=\operatorname{tr}((I-Q)\Sigma_\Delta)+(g-1)\operatorname{rank}(Q)/d$.
A minimizer of this expression projects onto the eigenvectors of $\Sigma_\Delta$ with eigenvalues above $(g-1)/d$, with ties settled arbitrarily. The error term can be as large as the cost of a single direction, so this rule does not identify the exact best finite-sample rank.

\paragraph{Size of the approximation error.}
For $\rho=.6$ and $\alpha=\beta=.01$ in \eqref{eq:two11}, we sampled the sufficient statistics of 16,384 independent fits at each $n=d$. We used the truncated means and independent Gaussian sums in \cref{app:reference12}, integrating test recall conditional on the fitted directions. For the contrast projector, the difference between mean recall and $\mathcal H(Q)$ was $0.5325$, $0.1356$, $0.0365$ and $0.0129$ pp at $n=64,256,1024,4096$, respectively. The corresponding Monte Carlo standard errors were $0.022$, $0.011$, $0.006$ and $0.003$ pp. Across the pooled fit, the contrast line, the line through $e_1+e_2$ and the unrestricted fit, the largest absolute error at each size occurred on the contrast line. This calculation concerns a single configuration of normals.

\subsection{Proof of \cref{prop:accuracy}}\label{app:accuracy}
\begin{proof}
The true unit normal satisfies every training inequality strictly almost surely. In a nonempty group the minimizer in \eqref{eq:minnorm} is unique and has norm strictly between zero and one. Normalization therefore retains every training positive. The optimality conditions express the minimizer as a nonnegative linear combination of active rows. By conic Carath\'eodory at most $d$ rows suffice. Removing any other observation preserves this certificate and hence the minimizer. On $n+1$ positive pairs there can thus be at most $2d$ leave-one-out misses across the two groups. Exchangeability proves the upper bound.

For the converse put $\delta=\min\{1/2,(d-2)\log 2/(24n)\}$ and $h=\delta/z$. Choose a maximal $1/2$-separated set of $M$ points $v$ in the unit ball of $\{e_1,e_2\}^\perp$. Balls of radius $1/2$ cover the unit ball, so $M\ge2^{d-2}$. Use the frames
\[
 U_v=\big[\sqrt{1-h^2\|v\|^2}\,e_1+hv,\ e_2\big]
\]
and write $P_v$ for the law of a positive pair under this frame. For two distinct frames the angle $t$ between corresponding normals is the same in both groups. It lies between $h/(2\sqrt2)$ and $2\arcsin h\le\pi/3$, by the chord distance and the angles to the central frame $U_0$. Hence by \cref{lem:tail},
\[
 \|P_v-P_{v'}\|_{\rm TV}=1-H_z(t)
 \ge 2\Phi\big(\delta/(4\sqrt2)\big)-1\ge\delta/16 .
\]
The last inequality follows by bounding the normal density below on $[0,1/10]$.

The laws have different supports. To bound the information in one observation let $P$ be the common unconditioned law of $(X,B)$, $S=u_{0,X}^\top B$ the projection on the central normal, and define
\[
 \frac{dR}{dP}=Z^{-1}\exp\{-(z-S)_+/h\}.
\]
Since $\phi(z-s)\le\phi(z)e^{zs}$ for $s\ge0$ and $m_z\le2z$,
$Z\le\alpha+\phi(z)h/(1-zh)\le\alpha(1+4\delta)$.
Under $P_v$ we have $S=rT+\sigma N$, where $T$ is standard normal conditioned to exceed $z$, $N$ is an independent standard normal, $r\ge\sqrt{1-h^2}$ and $\sigma=\sqrt{1-r^2}\le h$. Bounding the density of $T-z$ by $m_z$ and integrating over the positive half-line gives
\[
 \E_v(z-S)_+
 \le \frac{m_z}{2r}\E[(z(1-r)-\sigma N)_+^2]
 \le\frac{z}{r}(z^2h^4+h^2)\le 2\delta h .
\]
Thus $\mathrm{KL}(P_v\Vert R)=\log(Z/\alpha)+\E_v(z-S)_+/h\le6\delta$.

For a uniform index, the mutual information with the sample is bounded by the average divergence to $R^{\otimes n}$, at most $6n\delta\le(\log M)/4$. Independent fitting randomness adds no information. Fano's inequality \citep{yu1997assouad} gives error probability at least $1-1/4-\log 2/\log M\ge1/2$ for any decoder. Given a fit, let $Q$ have density $\P(D=1\mid X,B,\text{fit})/\alpha$ relative to $P$. It is a probability measure by the rate constraint, and integrating the minimum of the two densities gives $\|P_v-Q\|_{\rm TV}=1-\Rec_v(D)$. Choose the law $P_v$ closest to $Q$ in total variation. A decoding error implies a miss probability of at least $\delta/32$ by the triangle inequality. Averaging and taking the worst orientation proves the claim.
\end{proof}

\subsection{Proof of \cref{thm:minnorm}}\label{app:minnorm}
\begin{proof}
Write $\delta=\tau/2$ and $F(\kappa,t)=\sqrt{\delta M(\kappa,t)}-t$. The triangle inequality in $L^2$ makes $F$ convex. For $t>0$ it increases strictly from $-t$ to infinity as $\kappa$ increases. Thus $\{F\le0,\ t\ge0\}$ is the hypograph $\kappa\le K(t)$ of a concave function with $K(0)=0$. Jensen's inequality gives $K(t)\le1+t/\sqrt\delta$. Also
\[
 t^{-2}M(ct,t)=\E[(c+G_0-E/t)_+^2]\longrightarrow0
 \qquad(t\downarrow0)
\]
for every fixed $c$, by dominated convergence. Hence $K(t)>ct$ for small positive $t$, and continuity of $F$ gives $K(t)\to0$. It follows that $K(t)-t^2/2$ has a unique maximizer $s_\tau>0$.

\paragraph{Feasibility at a fixed radius.}
Condition on a group of size $m$ with $m/p\to\delta$, where $p=d-1$. Rotate its normal to the first axis. Its rows are $(z+E_i/z,A_i)$, where $A\in\mathbb R^{m\times p}$ has i.i.d.\ standard normal entries and is independent of the excesses $E_i$. These are independent with density
$(m_z/z)\exp(-x-x^2/(2z^2))$ on $x>0$, bounded by $2e^{-x}$ for $z\ge1$ and converging to $e^{-x}$. With $w=(1-\kappa/z^2,u/z)$ the problem in \eqref{eq:minnorm} becomes
\[
 \max_{\kappa,u}\ \left\{ \kappa-\frac{\kappa^2}{2z^2}-\frac{\|u\|^2}{2}\right\},
 \qquad Au\ge r(\kappa),\quad r_i(\kappa)=\kappa-(1-\kappa/z^2)E_i .
\]
At the optimum $(\widehat \kappa,\widehat u)$ put $\widehat s=\|\widehat u\|$. Comparison with $(0,0)$ and averaging the constraints give
$\widehat s^2/2\le\widehat \kappa\le\overline E+\|\overline A\|\sqrt{2\widehat \kappa}$,
where bars denote row averages. Since $\overline E\to1$ and $\|\overline A\|\to1/\sqrt\delta$ in probability, a fixed compact rectangle contains $(\widehat \kappa,\widehat s)$ with probability tending to one.

Fix $\kappa,b>0$ and let $\Delta_m$ be the probability simplex. Feasibility at $\|u\|\le b$ is equivalent to $P\le0$, where
\[
 P=\min_{\|u\|\le b}\max_{\lambda\in\Delta_m}
 \lambda^\top(r(\kappa)-Au).
\]
Both sets are compact and convex. Given the excesses, the offset is affine in each variable. The convex Gaussian min--max theorem \citep[Theorem~6.1(i),(ii)]{thrampoulidis2016precise} compares $P$ with
\[
 T=\min_{0\le t\le b}\max_{\lambda\in\Delta_m}
 \{\lambda^\top(r(\kappa)+tg)-t\|h\|\,\|\lambda\|\},
\]
where $g\in\mathbb R^m$ and $h\in\mathbb R^p$ are independent standard Gaussian vectors, jointly independent of the excesses. Indeed, at norm $t$, choosing $u$ opposite to $h$ minimizes the auxiliary objective for every $\lambda$. Integrating the two comparisons gives
$\P(P\le0)\le2\P(T\le0)$ and $\P(P>0)\le2\P(T\ge0)$, taking the first cutoff down to zero.

Uniformly on $[0,b]$,
\[
 \frac{\|(r(\kappa)+tg)_+\|-t\|h\|}{\sqrt p}
 \xrightarrow{\P}F(\kappa,t).
\]
The density bound gives convergence of the second moments and bounded fourth moments, hence pointwise convergence by Chebyshev's inequality. A finite mesh suffices since the Lipschitz constant is at most $(\|g\|+\|h\|)/\sqrt p=O_{\P}(1)$. If $F(\kappa,t)<0$ somewhere, Cauchy--Schwarz gives $T<0$ with probability tending to one. If $F(\kappa,t)>0$ throughout, take $\lambda$ proportional to $(r(\kappa)+tg)_+$ at each $t$. With probability tending to one, the inner maximum is positive everywhere. Its minimum is then positive by compactness. Thus, with $J(b)=\max_{0\le t\le b}K(t)$, the probability of feasibility tends to one for $\kappa<J(b)$ and to zero for $\kappa>J(b)$.

\paragraph{The fitted angle.}
Continuity of $J$ gives $\widehat \kappa\le J(\widehat s)+o_{\P}(1)$. Indeed, partition the compact range of $\widehat s$ into intervals on which $J$ varies by at most $\varepsilon$. At each right endpoint $b$ the value $\kappa=J(b)+\varepsilon$ is infeasible with high probability. Use monotonicity in the radius and in each $r_i(\kappa)$. Conversely $\kappa=K(s_\tau)-\varepsilon>0$ is feasible at radius $s_\tau$ with high probability. For $t$ attaining $J(b)$,
\[
 J(b)-b^2/2=K(t)-t^2/2-(b^2-t^2)/2\le K(s_\tau)-s_\tau^2/2,
\]
with equality only at $b=t=s_\tau$. Since the penalty $\widehat \kappa^2/(2z^2)$ vanishes in probability, the two bounds and compactness give $\widehat s\to s_\tau$ in probability. The angle $\theta$ satisfies $z\tan\theta=\widehat s/(1-\widehat \kappa/z^2)$ with probability tending to one. Apply \cref{lem:tail}. The argument holds along every deterministic count sequence with $m/p\to\delta$, hence also for the binomial counts by conditioning. Empty groups have vanishing probability. Rotation invariance on nonempty groups and bounded recall give uniformity and convergence in mean.

\paragraph{The crossing.}
Put $Y=\kappa+tG_0$, $B_*=\E[(Y-E)_+]$ and $P_*=\P(Y>E)$. Integration over $E$ gives $B_*+P_*=L(\kappa,t)$. Since $M_\kappa=2B_*$ and Gaussian integration by parts gives $M_t=2tP_*$, implicit differentiation at $\kappa=K(t)$ yields
\[
 (K(t)-t^2/2)'=\frac{M(\kappa,t)-t^2 L(\kappa,t)}{tB_*}.
\]
For fixed $t>0$, the ratio $M/L$ is the mean of the strictly increasing function
$a\mapsto\E[(a-E)_+^2]/a$ under a density proportional to $a\exp(\kappa a/t^2-a^2/(2t^2))$ on $a>0$. Exponential tilting therefore makes the ratio strictly increasing in $\kappa$. Bounding the exponential density by one gives
\[
 M(0,t)\le\tfrac13\E[(tG_0)_+^3]=\tfrac23 t^2L(0,t).
\]
As $\kappa\to\infty$, $M\ge(\kappa-1)_+^2$ and $L\sim\kappa$. Thus $\kappa_0$ exists and is unique. Since $K(t_0)$ decreases strictly with $\delta$, the derivative at $t_0$ is negative exactly when $\delta>1/L(\kappa_0,t_0)$. Strict concavity gives the assertion.
\end{proof}

\section{Spatial width and the support of adaptation}\label{app:spatial13}
\subsection{Proof of \cref{prop:width13}}\label{app:width13}
\begin{proof}
For each line $L$ at width $D$, its projection onto the first $d$ coordinates is a line or the zero subspace. In either case $\mathrm{dist}(m_d,\mathrm{proj}_d L)\le\mathrm{dist}(m_D,L)$. Enlarge the zero subspace to any line if necessary and minimize the expected squared distance over $L$. By \cref{thm:adaptstar} this gives $\Delta_d\le\Delta_D$. Extending a minimizing line at width $d$ by zeros adds $\E\|h\|^2$ to its loss, giving the upper bound.

Take one time mode, $B\sim N(0,I_3)$, an independent $X$ uniform on $\{1,2\}$, and an independent Bernoulli variable $J$ of mean $a\in(0,1/2)$ hidden from both observers. Write $b=1-a$, $z=\Phi^{-1}(1-\alpha)$ and $F_i=\one_{\{B_i>z\}}$. Set
\[
 C=JF_X+(1-J)F_3,\qquad m_3=\phi(z)(ae_X+be_3).
\]
At width two omit the third coordinate. At either width the mean and the centered part of $m_d$ are orthogonal. The latter lies on the line through $e_1-e_2$ and has squared norm $\phi(z)^2a^2/2$. The squared norm of the mean is at least this large. Since these two squared norms are the nonzero eigenvalues of $A_d$, we have $\Delta_2=\Delta_3=\phi(z)^2a^2/2$, although the fraction $\Delta_d/\operatorname{tr}(A_d)$ decreases.

At width two, $F_3$ is independent of the observations and contributes $b\alpha$ to every rule's recall. For $F_X$ the adaptive observer recovers every positive. By \cref{thm:line11} at $\omega=\pi/4$, the best fixed observer recovers a fraction $(1+\alpha)/2$. The advantage is $a(1-\alpha)/2$. At width three the posterior $aF_X+bF_3$ exceeds $1/2$ exactly on $F_3$. This fixed decision has mass $\alpha$ and attains the optimum $b+a\alpha$ given $(X,B)$. For any $2\le d<D$, place the third signal at index $d+1$ and fill the remaining coordinates with independent standard normals. They leave these optima unchanged since a decoder can simulate their contribution to any projection using private randomness.
\end{proof}

\paragraph{Conditional and pooled directions.}
The pooled mean can give higher recall than the conditional mean. Write $c_i=\langle k(X),e_i\rangle$ for a nonnegative unit direction padded by zeros as needed. Its recall at cutoff $z$ is
\[
 \E\big[aH(\arccos c_X)+bH(\arccos c_3)\big],
\]
by conditioning on $X,J$. At width three the two directions are proportional to $ae_X+be_3$ and $a(e_1+e_2)/2+be_3$. Their angles to $e_3$ are $\arctan(a/b)$ and $\arctan(a/(\sqrt2 b))$. By \cref{app:gauss11}, $H'(0+)=-\phi(z)\phi(0)/\alpha$ and $H'$ is bounded near $\pi/2$. Both values of $c_X$ are $O(a)$, so the first terms differ by $O(a^2)$. Expanding the second term at zero gives a recall difference (conditional minus pooled) of $-(1-1/\sqrt2)a\phi(z)\phi(0)/\alpha+o(a)$ as $a\downarrow0$. At width two it is $a(1-H(\pi/4))>0$.

More generally write $\ell_d,\ell_D$ for the fitted losses in \eqref{eq:advstar} at the two widths. The fitted affine advantage decreases exactly when $\ell_D-\ell_d>\Delta_D-\Delta_d$. Estimating $P$ separately at each width may produce nonnested spaces even at the same temporal rank.

\paragraph{A finite quota.}\label{app:batch6}
Consider either class of directions, fixed or adaptive. Write $R$ for the supremum of its population recall at rate $\beta$. A single map $X\mapsto K_X$ from this class is chosen before drawing $n$ independent test paths and applied separately to each. The decoder sees all pairs $(X,Z_K)$ and selects exactly $k=n\beta$ indices, with $k$ integral. Let $V_n$ be the supremum, over both the map and decoder, of expected hits divided by $n\alpha$. Then
\[
 0\le R-V_n\le\frac{\sqrt{k(1-\beta)}}{2n\alpha}.
\]
Take an independent uniform index in the batch. Its selection probability is $\beta$ and its joint probability of selection and a positive label is the expected hit count divided by $n$. A single-path decoder can simulate the index and the other observations privately. Thus $V_n\le R$. Conversely, applying a population rule independently gives $L\sim\mathrm{Bin}(n,\beta)$ selections. Enforcing the quota costs at most $(L-k)_+$ hits, with expectation at most $\E|L-k|/2\le\sqrt{k(1-\beta)}/2$. Taking suprema proves the upper bound.

The best expected empirical recall differs from $V_n$ by at most $\frac12\sqrt{(1-\alpha)/(n\alpha)}$. Indeed, for a given rule with $H$ hits and $N$ positives, the difference is $\E[(H/N)(1-N/(n\alpha))]$, with $0/0=0$. Since $0\le H/N\le1$ and the second factor has mean zero, either sign is bounded by $\E|N-n\alpha|/(2n\alpha)$.

At $a=.2$, $\alpha=\beta=.01$ and $n=100{,}000$, the advantage in optimal expected hits is at least $99-\sqrt{990}/2>83$ on two axes and at most $\sqrt{990}/2<16$ on three. For expected empirical recall the respective bounds are $5.18$ and $4.72$ percentage points, rounded outwards.

\subsection{Spatial support of the adaptive slope}\label{app:support13}
Compare two ridge fits before truncation or validation. Both retain the intercept on all $d$ axes and agree on the first $k$. Only one fits slopes on the last $d-k$ axes. Condition on the design, here the full set of $n$ positive launches. Let $Y_i$ consist of the last $d-k$ columns of $B_i$. Write $Y_i=R_i+E_i$, where $R_i$ is the conditional mean. Assume that the residuals are independent across paths and $\E[E_iE_i^\top]=W$ for every $i$. Columns may be correlated.

For the centered matrix $Z$ of launch features, let $n\lambda_j>0$ and $u_j=(u_{ij})$ be the positive eigenvalues and corresponding orthonormal eigenvectors of $ZZ^\top$. With a fixed ridge penalty $\lambda>0$ in the average loss, put
\[
 h_j=\frac{\lambda_j}{\lambda_j+\lambda},\qquad
 H_j=n^{-1/2}\sum_i u_{ij}R_i,\qquad
 \widehat H_j=n^{-1/2}\sum_i u_{ij}Y_i .
\]
\begin{proposition}[Cost of extending the slope]\label[proposition]{prop:support13}
Let $P$ be a common orthogonal time projector of rank $r$, independent of the responses given the design. Conditional on $P$ and the design, the increase in expected squared error, averaged over the $n$ observed launches with targets $R_i$, is
\[
 \frac{\sum_j h_j^2}{n}\,\operatorname{tr}(PW)
 -\sum_j h_j(2-h_j)\|P H_j\|_F^2 .
\]
For isotropic errors of variance $\sigma_B^2$ the first term is $r(d-k)\sigma_B^2\sum_j h_j^2/n$.
\end{proposition}
\begin{proof}
The ridge smoother $ZZ^\top(ZZ^\top+n\lambda I)^{-1}$ adds the coefficient $\sqrt n\,h_jP\widehat H_j$ along $u_j$. Since $u_j$ is orthogonal to the constant vector, the common intercept cancels. Expanding the squared errors gives the realized increase $\operatorname{tr}(P D_{\rm time})$, where
\[
 D_{\rm time}=\sum_j\big[h_j^2\widehat H_j\widehat H_j^\top
 -h_j(\widehat H_j H_j^\top+H_j\widehat H_j^\top)\big].
\]
Now $\E\widehat H_j=H_j$ and $\E[(\widehat H_j-H_j)(\widehat H_j-H_j)^\top]=W/n$ by independence.
\end{proof}
If the same responses determine the common projector $\widehat P$, the expected increase is the average of the expression in \cref{prop:support13} over $\widehat P$ plus
\[
 \E\,\operatorname{tr}\big[(\widehat P-P_0)(D_{\rm time}-\E D_{\rm time})\big]
\]
for any fixed $P_0$, by expanding the trace. Cauchy--Schwarz bounds its magnitude by
$(\E\|\widehat P-P_0\|_F^2\,\E\|D_{\rm time}-\E D_{\rm time}\|_F^2)^{1/2}$ when finite. For i.i.d.\ Gaussian errors on the full response, the pooled mean is independent of the centered contrasts. The correction then vanishes if the time basis, including tie breaking, uses only the mean and the design. Conditioning on a positive event can destroy this independence.

\subsection{Signal location and the cost of fitting additional axes}\label{app:controls13}
Each block of \cref{tab:controls13} uses one 784-dimensional model. We observe the first $d$ coordinates. The estimator A averages positive observations separately within each group, F pools both groups, and S replaces the entries of A after coordinate 32 by those of F. We normalize each estimate and threshold at $z=\Phi^{-1}(.99)$. For each of 128 seeds we draw nested samples of positive paths, sharing their Gaussian sums across widths. We integrate population recall at the fitted correlations, averaging over the unobserved Bernoulli switch in the mixture.

\begin{table}[!htbp]
\centering\small
\caption{Nested observations at one percent output rate. The loss is $\ell_P(K)/\phi(z)^2$ for A. Recalls are percentages. Fixed$^*$ optimizes recall over all fixed lines and decoders at the given width. Paired differences and pointwise 95\% intervals are in pp.}\label{tab:controls13}
\setlength{\tabcolsep}{3pt}
\begin{tabular*}{\linewidth}{@{\extracolsep{\fill}}lrrrrrrrrr@{}}\toprule
Signal & $d$ & $n$ & Loss & A & F & S & Fixed$^*$ & A$-$F & Interval\\\midrule
Early & 32 & 10000 & .00087 & 96.90 & 89.15 & 96.90 & 89.45 & $+7.75$ & $[7.71,7.79]$\\
Early & 784 & 10000 & .02156 & 84.41 & 84.65 & 88.70 & 89.45 & $-0.24$ & $[-0.27,-0.21]$\\
Early & 784 & 20000 & .01096 & 88.88 & 86.78 & 91.97 & 89.45 & $+2.10$ & $[2.07,2.13]$\\
Early & 784 & 50000 & .00442 & 92.94 & 88.26 & 94.90 & 89.45 & $+4.68$ & $[4.66,4.70]$\\
\addlinespace[2pt]
Mixture & 32 & 10000 & .00089 & 17.66 & 6.13 & 17.66 & 10.90 & $+11.53$ & $[11.49,11.57]$\\
Mixture & 784 & 10000 & .02142 & 55.71 & 62.21 & 57.77 & 80.20 & $-6.51$ & $[-6.55,-6.46]$\\
Mixture & 784 & 50000 & .00437 & 59.27 & 64.89 & 59.76 & 80.20 & $-5.62$ & $[-5.64,-5.59]$\\
\bottomrule\end{tabular*}
\end{table}

In the Early model, \eqref{eq:two11} with $\rho=.1$, the first two coordinates carry the entire signal. The normalized affine gap stays at $.01$. Adding nuisance axes increases the angular error in \eqref{eq:ratio11}. With 10,000 positives, A and F give similar recall at full width. With twice the sample, A improves on F but remains below the best fixed line. The effect of restricting the slope depends on the location of the contrast. Swapping axes 2 and 784 at full width leaves A and F unchanged but lowers S from $94.90\%$ to $88.21\%$ at 50,000 positives.

For the mixture of \cref{prop:width13}, take $a=.2$ and put the common coordinate last. The normalized affine gap stays at $.02$. At 50,000 positives and full width, A exceeds the best fixed affine gain but falls short of F in recall. Even with population means, their recalls are $60.29\%$ and $65.66\%$. Increasing the width adds only estimation error in the Early model. In the mixture it also changes the optimal decision.

\subsection{Validation and normalized observations}\label{app:select17}
\paragraph{Selection on fresh positives.}
Condition on the fit in \cref{prop:select17}, including the time basis. Assume $A_0,L$ are square integrable under the positive law. Average the summand defining $D$ over $m_v$ i.i.d.\ positives independent of training to obtain $\widehat D=m_v^{-1}\sum_i D_i$. Among the first $k$ eigenvectors of $\widehat D$ in decreasing eigenvalue order, project onto those with eigenvalue strictly above $\varepsilon\ge0$. Denote the projector by $\widehat Q$ and break ties measurably. On $\|\widehat D-D\|_{\rm op}\le\varepsilon$,
\begin{equation}\label{eq:regret17}
 \mathcal R(f_{\widehat Q})\le
 \inf_{\operatorname{rank}(Q)\le k}\{\mathcal R(f_Q)+2\varepsilon\,\operatorname{rank}(Q)\}.
\end{equation}
Indeed $\widehat Q$ maximizes $\operatorname{tr}(Q\widehat D)-\varepsilon\,\operatorname{rank}(Q)$ over ranks up to $k$. For every such orthogonal projector, $|\operatorname{tr}(Q(\widehat D-D))|\le\varepsilon\,\operatorname{rank}(Q)$. The penalized objective therefore lies between $\operatorname{tr}(QD)-2\varepsilon\,\operatorname{rank}(Q)$ and $\operatorname{tr}(QD)$. Apply \cref{prop:select17}. The choice $Q=0$ recovers Frozen.

Given a conditional bound $\E_+\|D_i-D\|_F^2\le V<\infty$, independence gives $\E_+\|\widehat D-D\|_F^2\le V/m_v$. Hence $\varepsilon=\sqrt{V/(m_v\delta)}$ suffices with probability at least $1-\delta$ by Markov's inequality. For exact rank the leading empirical projector satisfies \eqref{eq:subspace12} by symmetry of $D$.

\paragraph{Cost at the training launches.}
Use the model of \cref{app:support13} with all $d$ columns and fix $P,Q$ independently of the responses given the design. Suppose $V_P=\E[E_i^\top P E_i]$ is common across paths. Relative to the pooled intercept, the expected reduction in mean squared error from the untruncated ridge slope is $\operatorname{tr}(QD_{\rm des})$, where
\[
 D_{\rm des}=\sum_j\left[h_j(2-h_j)H_j^\top P H_j-\frac{h_j^2}{n}V_P\right].
\]
The added coefficient is $\sqrt n\,h_jP\widehat H_j Q$. Expand the square as before, using $Q^2=Q$ and $\E[\widehat H_j^\top P\widehat H_j]=H_j^\top P H_j+V_P/n$. Thus for known $V_P$, replacing $H_j$ by $\widehat H_j$ and $h_j^2V_P/n$ by $2h_jV_P/n$ gives an unbiased estimate of $D_{\rm des}$. Using the same data for selection can introduce bias. For coordinate blocks \cref{prop:support13} reports the increase in error, hence the opposite sign.

\paragraph{Normalization.}
The ray through $K$ contains $p f_Q$ because $P f_Q=f_Q$. Thus $\ell_P(K)\le e_+^2\le\alpha\mathcal R(f_Q)$ by \cref{thm:budget,app:orient8}. These criteria can rank the fits differently. In \eqref{eq:two11} take $\omega=\pi/4$ and write $R=c(e_1+Xe_2)$, $c=\phi(z)/(\sqrt2\,\alpha)$. Fit $A_0=ce_1$ and $L=3cXe_2$. Relative to Frozen, keeping the second axis increases regression error by $3c^2$ but raises the correlation with $u_X^\top B$ from $1/\sqrt2$ to $2/\sqrt5$. Both affine gain and recall at threshold $z$ increase (\cref{app:gauss11}).

For an exact formula assume $A_0,L$ are square integrable under the original law and $f_Q\ne0$ almost surely for each admissible $Q$. For bounded measurable $a=a(X)$ put
\begin{align*}
 J_a(Q)&=\E[2a\langle CB,f_Q\rangle_F-a^2\|f_Q\|_F^2],\\
 D(a)&=\E[aC(B^\top L+L^\top B)-a^2(A_0^\top L+L^\top A_0+L^\top L)].
\end{align*}
Then $J_a(Q)=J_a(0)+\operatorname{tr}(QD(a))$. Completing the conditional square gives the scale $\langle M,f_Q\rangle_F/\|f_Q\|_F^2$. Clipping it to $[-\ell,\ell]$ yields conditional gains increasing to the projection energy as $\ell\uparrow\infty$. Thus $\widehat G(Q)=\sup_a J_a(Q)$. Interchanging suprema gives
\[
 \sup_{\operatorname{rank}(Q)\le k}\widehat G(Q)=\sup_a\left\{J_a(0)+\sum_{i=1}^k[\lambda_i(D(a))]_+\right\}.
\]
Restricting $a$ to nonnegative values gives the corresponding ray energy. A single choice of scale need not attain the outer supremum.

\paragraph{Computation.}
Write $U^\top L=\sum_{j=1}^q x_j W_j$ in centered features. Stack the $r\times d$ blocks $W_j$ and the validation averages $C_j=\overline{x_jU^\top(B-A_0)}$ vertically into $W,C_*$. Then $\widehat D=W^\top C_*+C_*^\top W-W^\top(\overline{xx^\top}\otimes I_r)W$. Its range lies in the joint row span of $W,C_*$, of dimension at most $2qr$ (128 for $q=32,r=2$). The main image comparisons truncate each masked slope anew. Section~\ref{app:shrink20} also studies a learned projector.

\paragraph{Direct validation of recall.}
For $M_0$ rules of rate $\beta$ fixed in advance, Hoeffding's inequality and a union bound give simultaneous recall errors at most $\sqrt{\log(2M_0/\delta)/(2m_v)}$ on $m_v$ fresh positives with probability $1-\delta$. The empirical maximizer thus loses at most twice this bound in recall. Fitting cutoffs on those positives would require a different argument.

\subsection{A local criterion for recall}\label{app:local19}
Condition on the fit, with $B$ standard Gaussian given $X$. Let $A_0=PA_0\ne0$ be the fixed intercept, $a=\|A_0\|_F$, $k=A_0/a$, and $L(X)=PL(X)$ with $\E\|L\|_F<\infty$. For a spatial orthogonal projector $Q$ common to all launches, normalize $A_0+tL(X)Q$ to obtain $K_t$, with the convention in \eqref{eq:labk8}. Put
\[
 D_{t,Q}=\one_{\{\langle K_t,B\rangle_F>b(X)\}},\qquad Z=\langle k,B\rangle_F,\qquad B_\perp=B-Zk .
\]
Each finite cutoff $b=b(X)$ fixes the rate $\beta=\E\Phi(-b)$ for every $t,Q$. Write $D_0$ for the rule at $t=0$ and $\operatorname{sym}(H)=(H+H^\top)/2$.

\begin{proposition}[Boundary moment]\label[proposition]{prop:local19}
Suppose $\eta(x,v,z)=\P(C=1\mid X=x,B_\perp=v,Z=z)$ has a version continuous in $z$ at $b(x)$ for almost every $(x,v)$. Then, uniformly over $Q$ at fixed dimension,
\[
 \alpha a\{\Rec(D_{t,Q})-\Rec(D_0)\}
 =t\,\operatorname{tr}(Q D_\partial)+o(|t|),\qquad
 D_\partial=\operatorname{sym}\E[\phi(b)\eta(X,B_\perp,b)L^\top B_\perp].
\]
The maximal derivative at rank $j$ is $\sum_{i=1}^j\lambda_i(D_\partial)/(\alpha a)$. A leading spectral projector attains it. For rank at most $j$, keep only positive eigenvalues among these $j$. A positive derivative yields strict improvement for all sufficiently small $t>0$.
\end{proposition}
\begin{proof}
Given $X,B_\perp$, the variable $Z$ is standard normal. Put $U=LQ$. For $|t|\|L\|_F\le a/2$ the new cutoff on $Z$ is
\[
 b_t=\frac{b\|A_0+tU\|_F-t\langle U,B_\perp\rangle_F}{a+t\langle U,k\rangle_F},
 \qquad b'_0=-\langle U,B_\perp\rangle_F/a .
\]
The conditional change in hit probability is $\int_{b_t}^b\eta(X,B_\perp,z)\phi(z)\,dz$. At fixed $X$ its difference quotient is dominated by $2(|b|+\|B_\perp\|_F)\|L\|_F/a$, by the reverse triangle inequality and $\phi(0)<1/2$. For the outer expectation let $\gamma$ be the angle between $k$ and $K_t$. At fixed radius in their plane, the two selection regions are arcs differing by a rotation through $\gamma$. Their symmetric difference has angular length at most $2\gamma$. Thus
\[
 \P(D_{t,Q}\ne D_0\mid X)\le \gamma/\pi
 \le \tfrac12\|K_t-k\|_F\le |t|\|L\|_F/a ,
\]
also for collinear directions or a zero fit. Dominated convergence now gives the trace formula. The argument holds along every $t_n\to0$, $t_n\ne0$, and $Q_n\to Q$, since $(b_{t_n}-b)/t_n$ then has the same limit for $U=LQ$. Compactness gives uniformity. Apply the eigenvalue argument of \cref{thm:targets}.
\end{proof}

The matrix also has the representation
\[
 D_\partial=\lim_{h\downarrow0}\frac{\alpha}{2h}\operatorname{sym}\E_+
 \big[\one_{\{|Z-b|\le h\}} L^\top B_\perp\big].
\]
Indeed, conditioning on $X,B_\perp$ averages $\eta\phi$ over the slab, with integrable envelope $\phi(0)\|L\|_F\|B_\perp\|_F$. If $D_0$ is optimal among fixed lines, a positive derivative yields a strict advantage over every such line at the same population rate.

\paragraph{A finite step.}
Suppose $z\mapsto\eta(x,v,z)\phi(z)$ is $M_0$-Lipschitz for almost every $(x,v)$. Put $c=\|L\|_F/a$ and assume $C_0=\E[c^2\{3+|b|+M_0(4+b^2)/2\}]<\infty$. Then for every $Q,t$,
\[
 \left|\alpha\{\Rec(D_{t,Q})-\Rec(D_0)\}
        -\frac{t}{a}\operatorname{tr}(Q D_\partial)\right|\le C_0t^2 .
\]
Indeed, given $X$ with $|t|c\le1/2$, put $w=\langle U,k\rangle_F/a$, $Y=\langle U,B_\perp\rangle_F/a$ and $\sigma^2=\E[Y^2\mid X]\le c^2$. Then
\[
 \Delta=b-b_t=\frac{tY}{1+tw}
 -b\left(\sqrt{1+\frac{t^2\sigma^2}{(1+tw)^2}}-1\right).
\]
The bracket is at most $2t^2c^2$. Since $Y$ is centered, $\E[|\Delta-tY|\mid X]\le2t^2c^2(1+|b|)$ and $\E[\Delta^2\mid X]\le t^2c^2(4+b^2)$. Replacing the integral above by $tY\eta(X,B_\perp,b)\phi(b)$ costs at most $\phi(0)|\Delta-tY|+M_0\Delta^2/2$. For $|t|c>1/2$ the angular bound and the linear term together cost at most $(1+\phi(0))|t|c\le3t^2c^2$ in conditional expectation. Averaging proves the estimate. In particular, for $t>0$ the gain is strict whenever $\operatorname{tr}(Q D_\partial)>a C_0t$.

\paragraph{A reversal.}
Let $X$ be a fair sign independent of three i.i.d.\ standard normals $Z,V,E$. Put $Y=XV$ and take the event $E\le .2Y+.7\sin Y+1.4Z-3.7$. At output rate $.01$, threshold $(Z+.8tY)/\sqrt{1+.64t^2}$. With $b=\Phi^{-1}(.99)$ and $p(y,z)=\Phi(.2y+.7\sin y+1.4z-3.7)$, \cref{prop:local19} gives the derivative at zero as $.8\phi(b)\E[Yp(Y,b)]/\alpha=.19828$ to five decimals. Integrating in coordinates along and perpendicular to the score gives a gain of $4.35$ pp at $t=.3$ and a loss of $8.67$ pp at $t=2$.

\subsection{Invariance and local recall under a fixed quota}\label{app:batch21}

Consider a batch of $n$ paths. On path $i$ the student ranks by
$S_i=c_i+\langle K_i,B_i\rangle_F$ and flags the largest $k$ scores. Let $\mathcal G$ contain the fit, the initial states, the source labels and any auxiliary draws used to choose the directions, all available before the reverse noise. Assume that conditional on $\mathcal G$ the matrices $B_i$ have independent standard Gaussian entries across all paths. The offsets $c_i$ are finite, the directions have unit norm, and both are $\mathcal G$-measurable. We keep the offsets fixed when comparing two rules.

\begin{proposition}[Labels fixed before the noise]\label[proposition]{prop:source21}
All admissible directions give the same conditional law for the set of flagged indices given $\mathcal G$. In particular, every source label in $\mathcal G$ has the same expected hit count and expected empirical recall under the two rules. For binary path labels $C_i$, let $W_i=C_i/\max(1,\sum_j C_j)$ and write $D_i,D'_i$ for the two flag indicators. Then
\[
 \E[\widehat R-\widehat R']
 =\sum_i \E\!\left[(W_i-\E[W_i\mid\mathcal G])(D_i-D'_i)\right].
\]
\end{proposition}
\begin{proof}
Conditional on $\mathcal G$ the score vector has law $N((c_i)_{i=1}^n,I_n)$ under either rule. Ranking is a common measurable map of that vector. In particular $\E[D_i-D'_i\mid\mathcal G]=0$. Subtract the conditional mean of each weight in the recall difference. For a source label that weight is already $\mathcal G$-measurable.
\end{proof}

The two rules can still select different indices on a given batch. The teacher and a separate reader of the endpoint both use the reverse noise, so their labels need not have this invariance.

\paragraph{The effect of a small rotation.}
Now assume i.i.d.\ test paths given the fit. Use $K_t$ from \cref{app:local19}, write $S_t=c(X)+\langle K_t,B\rangle_F$ with a common finite offset, and let $G(s)=\E\Phi(s-c(X))$. Every $S_t$ has this distribution, with bounded continuous density $g=G'$. Put $U_t=1-G(S_t)$. For $n-1$ independent baseline competitors let $T$ be the $k$th smallest $U_0$ and $J$ the number of positive competitors other than the one at $T$. Define $w(u)\,du=\E[\one_{\{T\in du\}}/(1+J)]$.

\begin{proposition}[Derivative of expected batch recall]\label[proposition]{prop:quota21}
Let $1\le k<n$, $a=\|A_0\|_F>0$ and $\E\|L(X)\|_F<\infty$. For any binary event of probability $\alpha>0$,
\[
 \left.\frac{d}{dt}\E\widehat R_t\right|_{t=0}
 =\frac{\operatorname{tr}(QD_{n,k})}{\alpha a},\qquad
 D_{n,k}=n\alpha\,\operatorname{sym}\E_+[w(U_0)g(S_0)L^\top B_\perp].
\]
\end{proposition}
\begin{proof}
Define $w_t$ as $w$ but with the mixed competitors of \cref{thm:quota15}, replacing one baseline rule at a time. The quota identity and integration over the independent inserted path give
\[
 \E[\widehat R_t-\widehat R_0]=n\,\E\!\left[C\int_{U_t}^{U_0} w_t(u)\,du\right].
\]
To compute the density at $u$, condition first on the number of competitors evaluated with the new rule. Sum over the $n-1$ possible competitors at the cutoff. Each has uniform rank, and its label is omitted from $J$. Its contribution is the expectation of $1/(1+J)$ times the indicator that exactly $k-1$ of the other $n-2$ ranks fall below $u$, with $J$ counting positives in those $n-2$ rows. Average over the mixing count to obtain versions of $w_t$ and $w$. In particular $w_t\le n-1$. Moving $u$ by $h$ changes $w$ by at most $(n-1)(n-2)|h|$. Coupling each competitor with its baseline and using the angular bound in \cref{app:local19} at cutoff $G^{-1}(1-u)-c(X)$ gives
\[
 \sup_{0<u<1}|w_t(u)-w(u)|\le(n-1)(n-2)|t|\E\|L\|_F/a .
\]
Finally $-U'_0=g(S_0)\langle LQ,B_\perp\rangle_F/a$ and $|U_t-U_0|/|t|\le 2\phi(0)\|L\|_F\|B\|_F/a$. This envelope is integrable by conditioning on $X$. Dominated convergence gives the formula.
\end{proof}

This derivative requires no continuity of the event posterior. For $\operatorname{rank}(Q)\le j$, keep the positive eigendirections among the first $j$ to maximize the derivative. On each finite batch with distinct baseline scores the ranking is locally constant. We differentiate after averaging over batches. For example, when $k=1$, put $p_{>}(u)=\P(U_0>u,C=1)$. Expanding the weight $1/(1+J)=\int_0^1x^J\,dx$ gives
\[
 w(u)=(n-1)\int_0^1\{1-u-(1-x)p_{>}(u)\}^{n-2}\,dx.
\]
In the example of \cref{app:local19} this gives a derivative of $.18234$ for one selection in 100, compared with $.19828$ at a population rate of $.01$.

\paragraph{Population limit.}
Let $D_\partial(u)$ be the matrix in \cref{prop:local19} at $b_u(X)=G^{-1}(1-u)-c(X)$, defined by the posterior expression. Changing variables $u=1-G(S_0)$ conditional on $X,B_\perp$ gives $D_{n,k}=n\alpha\,\E[D_\partial(T)/(1+J)]$. If $k/n\to\beta\in(0,1)$ and the continuity assumption holds at $b_\beta$, the bounded matrix function is continuous at $\beta$ by domination. Now $T\sim\mathrm{Beta}(k,n-k)$ tends to $\beta$ in probability. For the total positive count $M\sim\mathrm{Bin}(n-1,\alpha)$, $M\le1+J\le M+1$. Thus $n\alpha/(1+J)\to1$ in $L^1$ by splitting at $M=n\alpha/2$ and using the exponential binomial tail. Hence $D_{n,k}\to D_\partial(\beta)$.

\section{Gaussian benchmarks and neural controls}\label{app:reference12}
\subsection{Fitting the temporal basis}
In \cref{alg:sep4}, Sep uses the left singular vectors of the positive sample mean $\widehat B_+$. We complete the orthonormal system numerically if the sample mean has insufficient rank. CSM estimates $S$ in \cref{sec:rank4} by averaging $\widetilde R\widetilde R^\top$ over the training positives, where $\widetilde R$ is the unrestricted ridge fit. Weighted CSM (WCSM) estimates $T$ by averaging $\widetilde p^2\widetilde R\widetilde R^\top$ over an independent sample of launches from the original law. Here $\widetilde p$ estimates the event probability given the launch.

\begin{algorithm}[!ht]
\caption{Separable LABK and its variants}\label{alg:sep4}
\begin{algorithmic}[1]
\STATE Fit $\widetilde p$ on the labeled launch sample and $\widetilde R$ on positives. Estimate $G_+$, $S$ or $T$ as above.
\FOR{each prescribed feasible rank $r$ in $\{1,2,4,8\}$}
\STATE Take the leading $r$ eigenvectors as $U$. Regress $U^\top B$ on positive launches by affine ridge. On the chosen spatial support truncate and shrink the slope, setting it to zero elsewhere.
\STATE Score each $f=Uf_U$ by the validation average of $\|f\|_F^2-2\langle B,f\rangle_F$ on positives.
\ENDFOR
\STATE Select the fit with the smallest validation loss. At a new launch, normalize by \eqref{eq:labk8} before observing the noise and apply the common decision rule.
\end{algorithmic}
\end{algorithm}

WCSM-A first selects one fit per rank on the validation positives. Among these fits it minimizes the average of $\|\widetilde p f\|_F^2-2C\langle B,\widetilde p f\rangle_F$ over all validation paths. The bound in \cref{app:rankproofs} covers only the first step.

\subsection{Gaussian sampling and projection error}
For \eqref{eq:two11}, draw a sign $x$, an independent $Y$ from the standard normal truncated to $(z,\infty)$ and an independent $V\sim N(0,1)$. Set $(B_1,B_2)=(Y\cos\omega-xV\sin\omega,xY\sin\omega+V\cos\omega)$. For the remaining coordinates we draw the sums of independent standard normals blockwise. For each fitted mean, take coordinates $3,\ldots,d$ as one row of $J$. Conditional on the fit, the contributions of these coordinates to the test projections have joint law $N(0,JJ^\top)$. Direct reconstruction at $d=32$ reproduced all 196 hit counts for the first seed.

We used common random numbers across angles, dimensions and sample sizes. Thus varying $\rho$ rotates each group mean and its normal together. This leaves the population recall of the fitted rule unchanged but alters that of the best fixed line. The four reversals in \cref{tab:exceptions11} were identified after fitting.
\begin{table}[!htbp]
\centering\small
\caption{Fits with positive mean normalized affine advantage $g=(\Delta_P-\ell_P)/\phi(z)^2$ and lower mean population recall than the optimal fixed line. Intervals are pointwise over 40 paired fits.}\label{tab:exceptions11}
\begin{tabular}{rrrrrrrr}\toprule
$d$ & $\rho$ & $n$ & $g$ & Fitted (\%) & Fixed (\%) & Gap (pp) & 95\% interval\\\midrule
128 & 0.6 & 100 & +0.1013 & 46.90 & 52.53 & -5.63 & $[-6.11,-5.14]$ \\
784 & 0.6 & 500 & +0.0545 & 42.39 & 52.53 & -10.14 & $[-10.35,-9.92]$ \\
3072 & 0.6 & 2000 & +0.0580 & 42.70 & 52.53 & -9.84 & $[-9.95,-9.72]$ \\
3072 & 0.4 & 5000 & +0.0129 & 59.59 & 62.45 & -2.86 & $[-2.98,-2.74]$ \\
\bottomrule\end{tabular}
\end{table}

At $\rho=.6$ and $\alpha=\beta=.01$ we drew 512 training samples at each size $n=d\in\{256,1024,4096\}$. We compared the zero and identity projectors with projections onto each coordinate line and onto the line through $e_1+e_2$. With the correction in \cref{thm:learn17}, the line through $e_2$ was the unique choice in all 1,536 fits. Without the correction, the identity and the projector onto $e_2$ always tied at an estimated recall of $100\%$, sometimes together with the tilted line. Breaking ties in favor of the identity gave the unrestricted fit, while favoring coordinate lines selected $e_2$ throughout. We also chose the coordinate with the largest absolute difference between group means on the first $\lceil\sqrt n\rceil$ positives and fitted the rule on the rest. This split-sample procedure selected $e_2$ in 509, 512 and 512 samples, respectively. At $d=4096$ it gave $62.68\%$ recall and the tilted line gave $46.83\%$. The Monte Carlo standard errors were below $0.016$ pp at this size.

\subsection{Neural controls at a fixed training budget}
The terminal statistics were the minimum of the two coordinates for the Gaussian mixture, the first coordinate for Two Moons and the third for the Swiss roll. For Digits we held out about $20\%$ of each class separately for each seed. We fitted PCA and a logistic classifier for the digit eight on the remaining images and thresholded its logit. Within each split we sampled eights with probability $.01$.

Each teacher started from a data point perturbed by Gaussian noise of standard deviation two and took 32 Euler steps down to variance $.01$. We calibrated the 99th percentile on 20,000 paths from the training law. Separate samples served to fit the launch classifier (96,000 paths), select the kernel (24,000 validation paths) and estimate its coefficients (nested positive samples). For Spectral we evaluated $\widetilde p(X)f(X)$ at 20,000 further independent training launches. After vectorization, we took the leading eigenvector of its empirical second moment in the same temporal subspace and oriented it toward the pooled mean. For the paired comparisons see \cref{tab:primary11}.

\begin{table}[!htbp]
\centering\small
\caption{Recall of Sep minus each control (pp) at 10,000 positives. The paired $t$ intervals use ten teacher seeds per task. We report pointwise intervals and Bonferroni intervals for 15 comparisons. W/T/L gives wins, ties and losses. The last columns give adjusted two-sided sign-test $p$-values and the range of means after omitting one seed.}\label{tab:primary11}
\setlength{\tabcolsep}{3pt}
\begin{tabular*}{\linewidth}{@{\extracolsep{\fill}}llrrrrrr@{}}\toprule
Task & Control & Mean & 95\% interval & Adjusted & W/T/L & $p$ & Leave one out\\\midrule
GMM & Frozen & +5.14 & $[4.50,5.78]$ & $[4.03,6.25]$ & 10/0/0 & 0.0293 & $[4.99,5.29]$ \\
 & Spectral & +5.11 & $[4.43,5.79]$ & $[3.92,6.30]$ & 10/0/0 & 0.0293 & $[4.93,5.33]$ \\
 & Independent & +8.84 & $[8.38,9.31]$ & $[8.03,9.66]$ & 10/0/0 & 0.0293 & $[8.71,8.95]$ \\
\addlinespace[3pt]
Moons & Frozen & +3.26 & $[2.88,3.65]$ & $[2.59,3.94]$ & 10/0/0 & 0.0293 & $[3.18,3.35]$ \\
 & Spectral & +3.48 & $[3.07,3.89]$ & $[2.77,4.19]$ & 10/0/0 & 0.0293 & $[3.38,3.57]$ \\
 & Independent & +6.79 & $[6.17,7.42]$ & $[5.71,7.88]$ & 10/0/0 & 0.0293 & $[6.71,7.04]$ \\
\addlinespace[3pt]
Swiss & Frozen & +2.93 & $[2.37,3.49]$ & $[1.95,3.91]$ & 10/0/0 & 0.0293 & $[2.82,3.13]$ \\
 & Spectral & +2.90 & $[2.40,3.40]$ & $[2.03,3.77]$ & 10/0/0 & 0.0293 & $[2.82,3.08]$ \\
 & Independent & +4.98 & $[4.66,5.30]$ & $[4.41,5.55]$ & 10/0/0 & 0.0293 & $[4.91,5.05]$ \\
\addlinespace[3pt]
Digits 8 & Frozen & +3.29 & $[2.50,4.07]$ & $[1.91,4.66]$ & 10/0/0 & 0.0293 & $[3.02,3.50]$ \\
 & Spectral & +3.76 & $[2.95,4.56]$ & $[2.35,5.17]$ & 10/0/0 & 0.0293 & $[3.47,3.94]$ \\
 & Independent & +6.41 & $[5.54,7.29]$ & $[4.89,7.94]$ & 10/0/0 & 0.0293 & $[6.10,6.59]$ \\
\addlinespace[3pt]
Digits 32 & Frozen & +1.93 & $[1.16,2.69]$ & $[0.59,3.26]$ & 10/0/0 & 0.0293 & $[1.74,2.09]$ \\
 & Spectral & +2.00 & $[1.18,2.81]$ & $[0.56,3.43]$ & 10/0/0 & 0.0293 & $[1.80,2.18]$ \\
 & Independent & +4.43 & $[3.74,5.12]$ & $[3.22,5.64]$ & 10/0/0 & 0.0293 & $[4.25,4.61]$ \\
\bottomrule\end{tabular*}
\end{table}

\paragraph{Additional fixed directions.}
We reused seeds 20--29 and the same data streams. For Validation the candidates were Frozen, the 32 directions given by Sep at the first 32 launches of the offset sample, and the negatives of all these directions. On the same validation set used to fit Sep, we chose the direction giving the most hits among 240 selections, breaking ties in the order listed.

For Ridge we used all paths up to and including the 10,000th training positive. We minimized mean squared error plus $.001$ times the squared slope norm, leaving the intercept free. Only the normalized slope entered the observation. The continuous response supplies more information per training path than the binary event. We also fitted this regression on all eight temporal modes as a sensitivity check. We designed these comparisons after seeing the original results. The two paired contrasts for each of the five tasks form a separate family of ten Bonferroni-adjusted intervals. For all 50 teachers, we reproduced the archived test counts and fitted ranks for the original four rules. Sep won on all ten seeds in each of the ten additional contrasts (two-sided sign test, adjusted $p=.0195$).

\FloatBarrier
\medskip

\section{Full-state MNIST and independent evaluation}\label{app:mnist12}
\subsection{Initial experiment and data partition}
The official MNIST split has 60,000 training and 10,000 test images, with 974 eights in the test set. Within each split we assigned probability $.01$ to eights and $.99$ to the other digits, sampling uniformly within each group. We diagonalized the weighted covariance of the training images. The teacher evolves in all 784 principal coordinates. The spatial width limits only the coordinates the student can observe.

For a clean centered and rotated image $z$, put $y=z+\sqrt u\,\epsilon$ for independent standard Gaussian $\epsilon$. Write $\lambda_i$ for the $i$th training variance, $q_i=\sqrt{\lambda_i+u}$ and $\kappa_i=\max(\lambda_i,.01)$. The network predicts the residual
\[
 v_i^\star=\frac{\sqrt{u}\,z_i-\lambda_i\epsilon_i}{\sqrt{\kappa_i}\,q_i},
 \qquad s_{\theta,i}(y,u)=-\frac{y_i}{q_i^2}
       +\frac{\sqrt{\kappa_i}}{\sqrt u\,q_i}v_{\theta,i}(y,u).
\]
The squared error $(v_{\theta,i}-v_i^\star)^2$ weighted by $\kappa_i/q_i^2$ is $u(s_{\theta,i}+\epsilon_i/\sqrt u)^2$. The network takes $y_i/q_i$ and five time features as inputs and has two tanh hidden layers of widths 128 and 96, followed by 784 outputs. We sampled $u$ log-uniformly from $[.01,4]$, ran 6,000 Adam updates with batches of 256 and averaged the parameters with exponential decay $.99$. The initial study used five previously fitted teachers and five new teachers trained independently under the same protocol. All ten shared a binary classifier with one hidden layer of 64 units fitted to clean training images.

For a decreasing geometric grid $u_0=4,\dots,u_{32}=.01$, set $\Delta_j=u_j-u_{j+1}$. We add Gaussian noise of standard deviation two to a source point and advance by $\Delta_j s_\theta(y_j,u_j)+\sqrt{\Delta_j}\epsilon_j$ with independent Gaussian increments. We call a path positive if the terminal logit exceeds its 99th percentile on 20,000 calibration paths. We fitted the launch classifier on 96,000 separate paths. Both classifiers used training data only.

\subsection{Conditional regression and matched observations}
The launch consists of the first 32 noisy coordinates divided by two. We summed successive pairs of Gaussian increments and standardized the 16 sums to unit variance. We retained the first eight orthonormal cosine modes. For each teacher we simulated training paths in blocks of 32,768 and kept the first $n$ positives in arrival order. All methods shared these nested samples and used positives from 24,000 further independent paths for validation. The sample size $n$ excludes calibration, launch fitting and validation.

We fitted the centered slope by ridge regression with penalty $.001$ in the mean squared loss. Besides the zero slope, we considered retaining $1,2,4,8$ or $32$ singular directions with multiplier $.25,.5,.75$ or $1$. We selected the fit minimizing the validation loss in Algorithm~\ref{alg:sep4}. For each spatial width $32,64,128,256,784$ and each temporal rank $1,2,4$ we estimated both the Sep and CSM bases. Rank eight is the common Full model. We also evaluated rank-one Sep without slope truncation or shrinkage (U1). Each rule and its two controls observe one scalar. Frozen sets the slope to zero. Independent evaluates the direction at an independent launch and keeps the original offset. The 100,000 test paths use images drawn with replacement.

\subsection{Outcomes and paired inference}
We trained two ten-class readers on the same clean images as the binary classifier, without teacher outputs. The primary reader is a ReLU network with hidden widths 256 and 128. The second is a linear softmax classifier on histograms of oriented gradients (HOG). Both receive the untruncated endpoint in pixel coordinates after inverse rotation. We count an endpoint as an eight if the reader ranks that class first. The true class is unknown.

The initial study compared rank-one Sep (S1) with Frozen at 784 axes and 10,000 positives on three prespecified outcomes. Teacher recall is the fraction of teacher positives selected. MLP precision and source precision are the fractions of the 1,000 selections that the primary reader classifies as eights and that started from eights, respectively. For paired seed differences we use $t_{9,1-.025/3}$ for approximate simultaneous intervals. Two-sided sign tests omit ties and use a three-fold adjustment. Other comparisons are exploratory. Since the training and test images and the binary classifier are shared, the intervals describe only variation across seeds for this dataset. See \cref{tab:curve12,tab:width12,tab:primary12}.

\setlength{\intextsep}{7pt}
\noindent\begin{minipage}{\linewidth}\captionsetup{type=table}
\centering\small
\caption{Rank-one Sep at 784 axes. Paths gives the mean number screened in thousands and $Z_0$ counts fits with zero slope. A (adaptive) and F (Frozen) give teacher recall (\%), followed by paired differences and pointwise 95\% intervals (pp). Dashes denote zero sample variance. The last three columns give percentages of flags labeled eight by each reader or by the original source label.}\label{tab:curve12}
\setlength{\tabcolsep}{2.9pt}
\begin{tabular*}{\linewidth}{@{\extracolsep{\fill}}rrrrrrrrrr@{}}\toprule
$n$ & Paths & $Z_0$ & A & F & A$-$F & Interval & MLP & HOG & Source\\\midrule
100 & 10.0 & 10 & 11.87 & 11.87 & 0.00 & -- & 13.92 & 4.21 & 1.54 \\
250 & 25.2 & 10 & 19.63 & 19.63 & 0.00 & -- & 17.28 & 4.60 & 1.62 \\
500 & 49.6 & 10 & 25.16 & 25.16 & 0.00 & -- & 17.82 & 4.46 & 1.64 \\
1000 & 98.2 & 10 & 29.51 & 29.51 & 0.00 & -- & 18.39 & 4.31 & 1.65 \\
2000 & 197.9 & 8 & 32.62 & 32.60 & +0.02 & $[-0.09,0.14]$ & 19.05 & 4.18 & 1.69 \\
5000 & 495.6 & 3 & 35.11 & 35.22 & -0.11 & $[-0.33,0.10]$ & 19.44 & 4.41 & 1.71 \\
10000 & 993.3 & 0 & 35.93 & 35.91 & +0.02 & $[-0.47,0.51]$ & 19.65 & 4.61 & 1.74 \\
\bottomrule\end{tabular*}
\end{minipage}\par\medskip
\noindent\begin{minipage}{\linewidth}\captionsetup{type=table}
\centering\small
\caption{Teacher recall (\%), paired gain (pp) and zero-slope count at 10,000 positives. S and C fix temporal rank for Sep and CSM. Full uses rank eight. Sep and CSM without a suffix select rank by validation. U1 keeps the full ridge slope.}\label{tab:width12}
\setlength{\tabcolsep}{5.8pt}
\resizebox{\linewidth}{!}{\begin{tabular}{@{}l*{5}{rrr}@{}}\toprule
&\multicolumn{3}{c}{32 axes}&\multicolumn{3}{c}{64 axes}&\multicolumn{3}{c}{128 axes}&\multicolumn{3}{c}{256 axes}&\multicolumn{3}{c}{784 axes}\\
\cmidrule(lr){2-4}\cmidrule(lr){5-7}\cmidrule(lr){8-10}\cmidrule(lr){11-13}\cmidrule(l){14-16}
Fit & A & A$-$F & $Z_0$ & A & A$-$F & $Z_0$ & A & A$-$F & $Z_0$ & A & A$-$F & $Z_0$ & A & A$-$F & $Z_0$\\\midrule
S1 & 16.07 & +2.22 & 0 & 17.67 & +1.95 & 0 & 19.40 & +1.82 & 0 & 20.30 & +1.40 & 0 & 35.93 & +0.02 & 0 \\
S2 & 16.09 & +2.02 & 0 & 18.42 & +2.09 & 0 & 20.50 & +1.76 & 0 & 23.02 & +1.47 & 0 & 47.58 & +0.75 & 0 \\
S4 & 16.01 & +2.02 & 0 & 17.75 & +1.48 & 0 & 19.73 & +1.37 & 0 & 22.23 & +0.91 & 0 & 45.95 & +0.14 & 5 \\
Full & 15.58 & +1.56 & 0 & 17.49 & +1.41 & 0 & 18.58 & +0.59 & 0 & 20.56 & +0.25 & 1 & 42.54 & -0.10 & 8 \\
\addlinespace[2pt]
C1 & 16.07 & +2.20 & 0 & 17.74 & +1.94 & 0 & 19.43 & +1.84 & 0 & 20.33 & +1.55 & 0 & 35.75 & -0.05 & 0 \\
C2 & 15.98 & +1.98 & 0 & 18.23 & +1.91 & 0 & 20.43 & +1.72 & 0 & 22.90 & +1.47 & 0 & 47.43 & +0.64 & 0 \\
C4 & 16.23 & +2.19 & 0 & 17.66 & +1.51 & 0 & 19.54 & +1.28 & 0 & 22.18 & +0.95 & 0 & 46.10 & +0.14 & 5 \\
\addlinespace[2pt]
Sep & 16.06 & +1.91 & 0 & 18.13 & +1.93 & 0 & 20.37 & +1.84 & 0 & 23.02 & +1.47 & 0 & 47.58 & +0.75 & 0 \\
CSM & 16.00 & +1.97 & 0 & 18.00 & +1.78 & 0 & 20.30 & +1.84 & 0 & 22.78 & +1.49 & 0 & 47.43 & +0.64 & 0 \\
\addlinespace[2pt]
U1 & 16.18 & +2.33 & 0 & 17.48 & +1.76 & 0 & 17.72 & +0.14 & 0 & 16.90 & -2.00 & 0 & 22.13 & -13.78 & 0 \\
\bottomrule\end{tabular}}
\end{minipage}\par

\medskip
\noindent\begin{minipage}{\linewidth}\captionsetup{type=table}
\centering\small
\caption{The initial three planned contrasts at 10,000 positives and full width, with temporal rank one. Entries are means across ten paired seeds. The difference and adjusted 95\% interval are in percentage points. W/T/L counts wins, ties and losses. The last column gives adjusted sign-test probabilities.}\label{tab:primary12}
\setlength{\tabcolsep}{3.5pt}
\begin{tabular*}{\linewidth}{@{\extracolsep{\fill}}lrrrrrr@{}}\toprule
Outcome & S1 (\%) & Frozen (\%) & Difference & Adjusted interval & W/T/L & $p$\\\midrule
Teacher recall & 35.93 & 35.91 & +0.02 & $[-0.61,0.65]$ & 4/2/4 & 1.000 \\
MLP precision & 19.65 & 19.53 & +0.12 & $[-0.39,0.63]$ & 5/1/4 & 1.000 \\
Source precision & 1.74 & 1.75 & -0.01 & $[-0.11,0.09]$ & 4/2/4 & 1.000 \\
\bottomrule\end{tabular*}
\end{minipage}\par

\subsection{Endpoint classification and source identity}
The MLP and HOG classifiers achieve $98.34\%$ and $98.56\%$ accuracy on 10,000 clean test images. Their respective recalls for the digit eight are $97.84\%$ and $98.25\%$. With independent Gaussian pixel noise of standard deviation $.1$, these recalls are $97.84\%$ and $40.55\%$. We therefore interpret the HOG results as a sensitivity check.

The MLP labels $7.44\%$ of the raw endpoints and $34.01\%$ of teacher positives as eights. The empirical bound in (C.3) averages $.954$. If we use the 1,000 largest reader probabilities for eight instead of top-class labels, S1 and Frozen recover $4.78\%$ and $4.72\%$ of that set at full width and 10,000 positives. Under the original top-class rule, MLP precision falls by $6.80$ pp when widening S1 from 32 to 784 axes, even as teacher recall increases.

For each path starting from an eight, we ranked the 974 test eights by squared distance to its endpoint. Among 10,000 S1 flags across teachers, 174 paths started from an eight. The MLP labeled 49 of those endpoints eight. The source was nearest in one case and among the first ten in 11 cases. For the 175 such paths selected by Frozen, the corresponding counts were one and ten. This post hoc check measures source retrieval and leaves open whether the endpoint is legible.

\FloatBarrier

\section{Width, sample size and new teachers}\label{app:repl13}
\subsection{Two cohorts of score teachers}
The experiment in \cref{app:mnist12} suggested a small advantage for rank-two Sep (S2) at 784 axes. Both cohorts used the same MNIST splits and binary classifier. All methods shared 100,000 fresh test paths per teacher.

\paragraph{Replication.}
We trained ten new score networks from independent initializations, each with fresh samples for calibration, launch regression, validation and kernel estimation. With 10,000 training positives per teacher, the primary comparison was between S2 and its Frozen control at 784 axes.

\paragraph{Learning curve.}
For each of the original ten teachers we extended the training sample from 10,000 positives to 20,000 and then 50,000 in arrival order. We retained the validation sample and refitted the rules at all three sizes. Let $g_d(n)$ denote the paired S2 recall difference against Frozen at width $d$. We compared the change $g_{784}(50000)-g_{784}(10000)$ both to zero and to the corresponding change at 32 axes. We applied the adjustment in \cref{app:mnist12} to these three follow-up comparisons as a separate family.

\subsection{Restriction of the spatial slope}
We restricted the slope to a subset of the spatial axes (Propositions~E.1 and~F.1). For a fitted rank-two temporal basis $U$, write $\widehat M_0$ for the projected positive sample mean and $L_j$ for the corresponding ridge slope matrix on launch coordinate $j$. Let $D_k$ project onto the first $k$ of the $d$ principal axes and $\bar x$ be the mean launch among training positives. Before slope truncation and shrinkage the fit is
\[
 f_k(x)=U\left(\widehat M_0+\sum_{j=1}^{32}(x_j-\bar x_j)L_jD_k\right).
\]
The matrix in parentheses is $2\times d$. We apply the same validation rule to the stacked slope after the restriction and normalize the entire fitted matrix once. Thus $k=d$ recovers S2 and $k=0$ gives its Frozen control. Restricting to $k=32$ leaves the spatial width of the mean unchanged. We also studied the complementary restriction to axes 33--784. In a separate comparison we held $U$ at its 784-axis estimate as we reduced the width, giving nested subspaces as in Proposition~\ref{prop:width13}.

\paragraph{Secondary holdout.}
After a pilot on one new teacher, we specified two comparisons for the remaining nine before examining their results. At 10,000 training positives, temporal rank two and 784 axes, we compared $k=32$ with $k=784$ and $k=0$ for the raw terminal event. We adjusted the two tests within this secondary family (see \cref{tab:holdout13}). The remaining contrasts are descriptive.

\paragraph{Reproducibility of the estimated moments.}
For each original teacher we estimated the temporal basis and launch covariance from the first 10,000 positives. Holding these estimates fixed, we fitted the projected mean and untruncated ridge slope separately on four further disjoint blocks of 10,000 positives each. For the slopes we weighted the launch coordinates by a square root of the reference covariance. Write $V_b$ for either array on block $b$. Conditional on the teacher and reference sample, the blocks are independent with the same law. The average of $\langle V_b,V_{b'}\rangle_F$ over the six unordered pairs therefore estimates the squared norm of the conditional mean. Subtracting this estimate from the mean squared norm gives the sample variance in Frobenius norm. This measures the reproducibility of the coefficients, which may still be systematically biased.

\paragraph{Terminal event.}
For the new teachers we also evaluated the denoised endpoint $y^{\rm c}=y+u s_\theta(y,u)$ at $u=.01$ after the last Euler step. This uses one further network evaluation without additional noise. We recalibrated the event threshold on $y^{\rm c}$, refitted the launch classifier using the new labels and estimated the kernels on the corresponding positives. The raw and denoised experiments used the same random streams but could retain different training positives. We applied the readers to the corresponding endpoints. In a separate check we set coordinates 257--784 to zero at the input to the original binary classifier and compared the sets of 1,000 highest-scoring paths before and after masking. This left the paths and fitted rules unchanged.

\begin{table}[!htbp]
\centering\small
\caption{Rank-two Sep. The number screened is the mean training cost per teacher in millions of paths to reach $n$ positives. A and F give mean teacher recall (\%), and $g$ gives their difference (pp). The final three columns give the percentage of full-width A flags read as eight by the MLP, starting from an eight, and satisfying both conditions. DN denotes training and evaluation for the denoised event.}\label{tab:extended13}
\setlength{\tabcolsep}{3pt}
\begin{tabular*}{\linewidth}{@{\extracolsep{\fill}}lrrrrrrrrrr@{}}\toprule
&&&\multicolumn{2}{c}{32 axes}&\multicolumn{3}{c}{784 axes}&\multicolumn{3}{c}{Selected paths}\\
\cmidrule(lr){4-5}\cmidrule(lr){6-8}\cmidrule(l){9-11}
Cohort & $n$ & Screened & A & $g$ & A & F & $g$ & MLP & Source & Both\\\midrule
Initial & 10000 & 0.993 & 15.27 & +1.96 & 47.71 & 47.19 & +0.52 & 22.15 & 1.73 & 0.60 \\
Initial & 20000 & 1.992 & 15.73 & +2.41 & 49.65 & 48.34 & +1.31 & 23.30 & 1.87 & 0.64 \\
Initial & 50000 & 4.977 & 15.82 & +2.56 & 51.79 & 48.90 & +2.90 & 24.49 & 1.86 & 0.61 \\
New & 10000 & 1.034 & 16.01 & +2.05 & 48.06 & 47.53 & +0.52 & 21.34 & 1.48 & 0.54 \\
New (DN) & 10000 & 1.030 & 34.04 & +5.26 & 39.47 & 37.31 & +2.16 & 25.69 & 1.94 & 0.69 \\
\bottomrule\end{tabular*}
\end{table}

\begin{figure}[!htbp]
\centering\includegraphics[width=.875\linewidth]{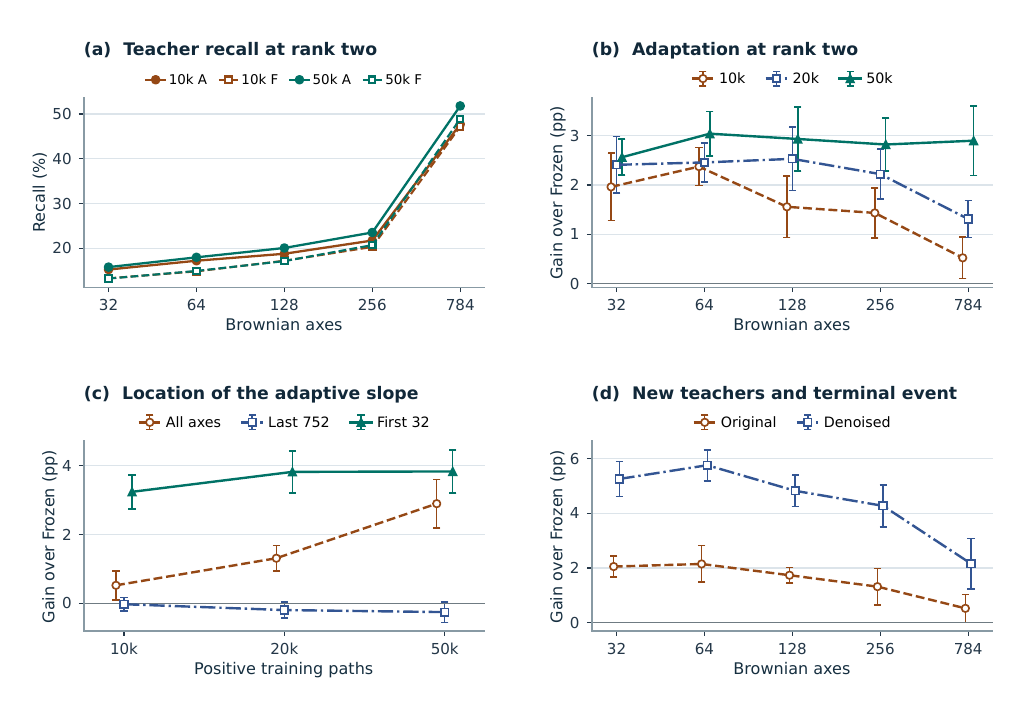}
\caption{(a,b) The original teachers on fresh paths. For each width, the same temporal basis is used by the adaptive fit and Frozen. (c) All rules keep the 784-axis mean and vary the support of the centered slope. (d) The new teachers use 10,000 positives per event. Error bars are pointwise paired 95\% intervals.}\label{fig:profiles13}
\end{figure}

\begin{table}[!htbp]
\centering\small
\caption{Planned paired contrasts for rank-two Sep. Growth is the change in gain over Frozen from 10,000 to 50,000 positives. The first contrast uses the new teachers, the others the original teachers. Intervals and two-sided sign tests adjust for three comparisons. W/T/L gives wins, ties and losses. The last column gives the range of means with one teacher omitted.}\label{tab:contrasts13}
\setlength{\tabcolsep}{2pt}
\begin{tabular*}{\linewidth}{@{\extracolsep{\fill}}lrrrrr@{}}\toprule
Contrast & Mean (pp) & Adjusted 95\% & W/T/L & $p$ & Leave one out\\\midrule
Replication at 10,000 & +0.52 & $[-0.14,1.19]$ & 7/0/3 & 1.000 & $[0.39,0.62]$ \\
Growth at 784 axes & +2.37 & $[1.42,3.33]$ & 10/0/0 & 0.006 & $[2.18,2.59]$ \\
Growth at 784 less growth at 32 & +1.77 & $[0.19,3.35]$ & 9/0/1 & 0.064 & $[1.52,2.14]$ \\
\bottomrule\end{tabular*}
\end{table}

\subsection{Interpretation of the width experiment}
\begin{figure}[!htbp]
\centering
\includegraphics[width=\linewidth]{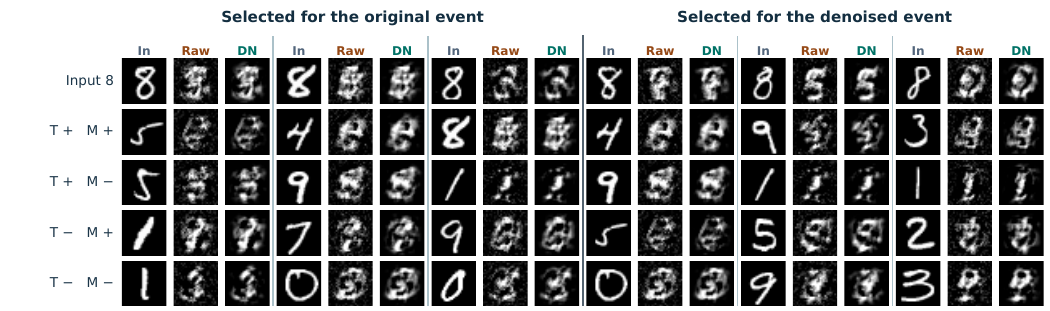}
\caption{Original input, raw endpoint and denoised endpoint on the same path. The two halves use S2 flags for the indicated event on the first new teacher. The first row requires source label eight. The remaining rows condition on the event (T) and the MLP prediction of eight (M) for that event's endpoint. Within each row we show the first three eligible paths in test order. Intensities are clipped only for display.}\label{fig:gallery13}
\end{figure}

\begin{table}[!htbp]
\centering\small
\caption{Secondary comparison on the nine new teachers after the pilot. The pooled direction uses 784 axes. Only the slope support varies. The two recall columns give means (\%). Differences and adjusted 95\% intervals are in pp. Both sign tests adjust for two comparisons.}\label{tab:holdout13}
\setlength{\tabcolsep}{3pt}
\begin{tabular*}{\linewidth}{@{\extracolsep{\fill}}lrrrrrr@{}}\toprule
Slope support & First 32 & Comparator & Difference & Adjusted interval & W/T/L & $p$\\\midrule
All 784 axes & 51.10 & 48.18 & $+2.92$ & $[1.92,3.92]$ & 9/0/0 & .0078\\
Frozen & 51.10 & 47.65 & $+3.45$ & $[2.48,4.43]$ & 9/0/0 & .0078\\
\bottomrule\end{tabular*}
\end{table}

\paragraph{Reproducibility across blocks.}
For the original teachers, axes 257--784 account for $2.07\%$ of the weighted variance of the training images but $51.1\%$ of the mean inner product of projected positive means on independent blocks. The average pairwise cosine on these axes is $.960$ for the mean and $.010$ for the slope. On the first 32 axes the corresponding values are $.996$ and $.555$. Thus on the low-variance axes the mean was much more reproducible than the slope.

\paragraph{Sensitivity to the slope.}
Across all ten new teachers, including the pilot, the restricted fit attains $50.91\%$ recall. Evaluating its direction at an independent launch reduces recall to $44.49\%$. Allowing adaptation only on axes 33--784 gives $47.58\%$, close to Frozen at $47.53\%$. Without truncation or shrinkage, restricting the slope raises recall from $24.36\%$ to $48.97\%$. 
\paragraph{Learning curve and spatial support.}
For the original teachers the change in gain at 784 axes exceeds the change at 32 by $1.77$ pp (see \cref{tab:contrasts13,fig:profiles13}). The adjusted paired $t$ interval excludes zero. The adjusted two-sided sign test gives $p=.064$ (nine increases). With a common temporal basis, the difference in gains (wide minus narrow) is $-1.10$ pp at 10,000 and $0.37$ pp at 50,000. The pointwise interval $[-0.46,1.20]$ pp at 50,000 is consistent with either ordering.

At 784 axes the restricted fit reaches $50.43\%$, $52.16\%$ and $52.73\%$ with 10,000, 20,000 and 50,000 positives. Its lead over the unrestricted fit narrows from $2.72$ to $0.94$ pp. In an exploratory comparison, validation loss alone favored the restricted slope for all ten teachers at the first two budgets and for eight at the last. At 50,000 this choice gives $52.31\%$ recall. This required about five million training paths per teacher (\cref{tab:extended13}).

\paragraph{Dependence on the target.}
For the ten new teachers, masking axes 257--784 at the input to the binary classifier retains only $37.18\%$ of the original top 1,000 paths. Denoising retains $40.92\%$. Among calibrated teacher positives, the fraction read as eight by the MLP rises from $32.71\%$ to $38.99\%$. On source eights, mean squared pixel error falls from $.1216$ to $.1063$. For the denoised event, recall of the unrestricted rule peaks at 256 axes among the five widths ($41.95\%$), then falls to $39.47\%$. At full width the restricted slope gives $43.25\%$ against $37.31\%$ for Frozen. Of the paths selected by the restricted rule, $0.77\%$ both start from an eight and end at an image the MLP classifies as an eight. \Cref{fig:gallery13} illustrates why a classifier's agreement with the teacher cannot establish recovery of the source.

\FloatBarrier

\section{CIFAR-10 at a fixed output rate}\label{app:cifar20}
\subsection{Paired comparisons across training budgets}\label{app:paired20}

Within each CIFAR-10 split \citep{krizhevsky2009tiny}, we assigned probability $.01$ to ships and drew images uniformly with replacement within each group. We fitted weighted PCA on the training split, trained ten score networks (hidden widths 256 and 192) for 6,000 updates each (batch size 256) and simulated 32 Euler steps per path. The event classifier and reader shared the PCA basis and were fixed across teachers. We trained them on disjoint halves of the training images with balanced class sampling. We set the event threshold at the 99th percentile of the ship logit on 20,000 calibration endpoints per teacher. The reader used a zero logit cutoff. Both classifiers saw the endpoint at variance $.01$ before denoising. Separate samples of 96,000 and 24,000 paths supplied the launch offset and validation loss.

Obtaining 20,000 teacher positives required screening 1.985 million paths on average. We used 32 launch features, two time modes and one scalar observation. Training samples were nested within teachers. At every budget all methods selected 1,000 of the same 100,000 test paths with fixed labels. We weighted teachers equally when averaging paired differences. The intervals describe variation across seeds conditional on the split and the two classifiers. We inspected interim results and completed all ten seeds at each reported budget.

\begin{table}[!htbp]
\centering\small
\caption{Mean teacher recall (\%) at width 3,072. Independent evaluates First 32 at an unrelated launch while retaining the original offset. The last three columns summarize First 32 minus Frozen before rounding. Validation set the unrestricted slope to zero in all 50 fits, reproducing Frozen.}\label{tab:cifar20}
\setlength{\tabcolsep}{3pt}
\begin{tabular*}{.98\linewidth}{@{\extracolsep{\fill}}rrrrrrrr@{}}\toprule
Positives & Frozen & First 32 & First 128 & Independent & Gain (pp) & SD & W/T/L\\\midrule
1,000 & 23.06 & 23.02 & 23.06 & 23.10 & $-0.04$ & 0.19 & 1/7/2\\
2,000 & 33.99 & 34.03 & 33.97 & 33.90 & $+0.04$ & 0.30 & 1/8/1\\
5,000 & 47.42 & 48.07 & 47.42 & 46.78 & $+0.66$ & 0.74 & 8/0/2\\
10,000 & 55.12 & 55.92 & 55.35 & 53.76 & $+0.80$ & 0.63 & 9/0/1\\
20,000 & 60.31 & 61.73 & 61.12 & 57.69 & $+1.42$ & 0.62 & 10/0/0\\
\bottomrule\end{tabular*}
\end{table}
\begin{figure}[!htbp]
\centering
\includegraphics[width=.955\linewidth]{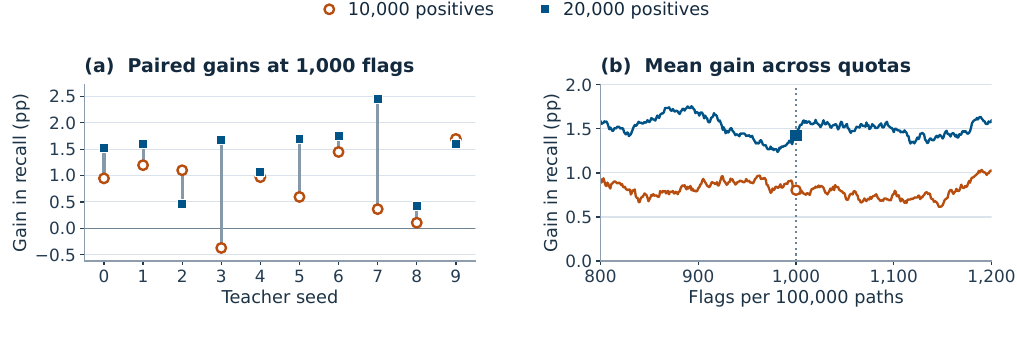}
\caption{First 32 minus Frozen. Each segment in (a) joins two fits of the same teacher. The gap narrowed on seeds 2 and 9. The curves in (b) use nested prefixes of the same rankings. The vertical line marks the evaluation quota.}\label{fig:cifar20}
\end{figure}

At the primary sample size of 10,000 positives we retained the Bonferroni adjustment for the three planned contrasts among Frozen, the full slope and First 32, although the first two rules coincided. First 32 gained $0.804$ pp over both (adjusted 95\% paired $t$ interval $[0.218,1.391]$, adjusted two-sided sign $p=.0645$). Relative to Frozen, First 32 gained 359 teacher positives and lost 276 across the ten test sets. The two methods were comparable in a separate 1,000-positive pilot.

At 20,000 positives the gain ranged from $0.42$ to $2.45$ pp across seeds (mean $1.422$, unadjusted 95\% interval $[0.981,1.864]$, sign $p=.0020$). First 32 led First 128 on nine seeds, with a mean difference of $0.61$ pp across all ten. It exceeded Independent by $4.04$ pp, with Independent itself $2.62$ pp below Frozen. All follow-up comparisons are exploratory.

Let $g_i(n)$ denote the gain over Frozen for teacher $i$. The paired changes $g_i(20000)-g_i(10000)$ have mean $0.618$ pp, median $0.358$ and standard deviation $0.884$ (paired $t$ interval $[-0.014,1.250]$, $p=.054$, sign $p=.109$). The gain increased for eight teachers, with the largest increases on seeds 3 and 7. Across the 401 quotas from 800 to 1,200 in \cref{fig:cifar20}b, the mean gain ranged from $0.615$ to $1.034$ pp at 10,000 and from $1.238$ to $1.756$ at 20,000. Despite the overall gain at 20,000, ranks 801--1,000 yielded 16 fewer hits in total than the same ranks for Frozen. We verified individual path identities through rank 1,000. For ranks 1,001--1,200 the archive contains cumulative counts alone.

\subsection{The scale and support of adaptation}\label{app:shrink20}
At a given truncation rank, scaling the slope $L(X)$ by $a$ changes the validation loss relative to $A_0$ by
\[
 S a^2-2Aa,\qquad S=\overline{\|L(X)\|_F^2},\qquad
 A=\overline{\langle B-A_0,L(X)\rangle_F},
\]
where bars average over validation positives. With $S>0$, the optimum on $[0,1]$ is $A/S$ clipped to that interval. On the grid $\{0,.25,.5,.75,1\}$, the first positive point beats zero precisely when $A/S>.125$. At equality we prefer zero. When $S=0$ the slope vanishes on the validation sample.

\begin{table}[!htbp]
\centering\small
\caption{Validation on the same truncation ranks. We report nonzero fits out of ten, mean multipliers including zeros and mean changes from Frozen. Only grid fits have test recall in \cref{tab:cifar20}.}\label{tab:shrink20}
\setlength{\tabcolsep}{3pt}
\begin{tabular*}{.96\linewidth}{@{\extracolsep{\fill}}rlrrrrrr@{}}\toprule
&& \multicolumn{2}{c}{Nonzero} & \multicolumn{2}{c}{Multiplier} & \multicolumn{2}{c}{Loss change}\\
\cmidrule(lr){3-4}\cmidrule(lr){5-6}\cmidrule(l){7-8}
Positives & Slope support & Grid & Continuous & Grid & Continuous & Grid & Continuous\\\midrule
10,000 & All 3,072 & 0/10 & 10/10 & 0.000 & 0.031 & $0.0000$ & $-0.0075$\\
 & First 128 & 9/10 & 10/10 & 0.375 & 0.347 & $-0.0356$ & $-0.0373$\\
 & First 32 & 10/10 & 10/10 & 0.650 & 0.688 & $-0.0809$ & $-0.0816$\\
\addlinespace[2pt]
20,000 & All 3,072 & 0/10 & 9/10 & 0.000 & 0.057 & $0.0000$ & $-0.0083$\\
 & First 128 & 10/10 & 10/10 & 0.600 & 0.626 & $-0.0557$ & $-0.0576$\\
 & First 32 & 10/10 & 10/10 & 0.825 & 0.807 & $-0.0915$ & $-0.0925$\\
\bottomrule\end{tabular*}
\end{table}

At 20,000 positives the maximum $A/S$ for the full slope across teachers and ranks was $.1231$, below the grid threshold. Continuous scaling reduced the loss for nine teachers. For every teacher, First 32 on the grid gave a lower validation loss than continuous scaling of either the full slope or First 128. The reversal in Section~\ref{app:select17} illustrates why lower regression loss need not improve recall.

With 20,000 positives and only 32 axes available, teacher recall was $1.86\%$. The first 1,024 axes accounted for $99.65\%$ of the weighted variance of the clean images. Widening First 32 from 1,024 to 3,072 axes raised teacher recall from $4.15\%$ to $61.73\%$ and reduced the fraction of selected paths classified as ships by the reader from $24.60\%$ to $19.26\%$. Both changes held for all ten teachers. We refitted the temporal basis at each width. At full width, adapting on the complementary 3,040 axes gave $60.28\%$ recall.

\paragraph{Selecting a spatial projector.}
We also kept a single untruncated ridge slope at unit scale and applied Proposition~\ref{prop:select17} without a penalty, allowing up to 32 directions. For each teacher, the same 214--254 validation positives served to choose and evaluate the projector. At 20,000 training positives, the change in loss relative to Frozen was $+9.59$ for the full slope, $-0.03$ for the first 32 axes and $-49.98$ for the learned projector. To interpret the last value, we first bound the loss itself for a fixed rule.

\begin{lemma}[A bound for a fixed fit]\label[lemma]{lem:validation20}
Given $X$, suppose the entries of $B$ are independent standard normals. Fix a square-integrable matrix field $f(X)$ before drawing $N$ i.i.d.\ paths. Write $\alpha=\P(C=1)>0$. Set $\ell_f=\|f(X)\|_F^2-2\langle B,f(X)\rangle_F$. Then $\E_+\ell_f\ge 2\log\alpha$. For $1\le m\le N$ and $u>0$, the probability that any subset of at least $m$ paths has average $\ell_f\le-u$ is at most $\binom Nm e^{-mu/2}$.
\end{lemma}
\begin{proof}
The Gaussian moment generating function gives $\E[\exp(-\ell_f/2)\mid X]=1$. Restricting to positives and applying Jensen gives $\alpha\exp(-\E_+\ell_f/2)\le1$. If a subset achieves the stated average, its $m$ smallest losses do too. Apply Markov's inequality to the product of the exponentials on each fixed subset of size $m$ and sum over the subsets.
\end{proof}

For $N=24{,}000$, $m=214$ and $u=12$ the bound is below $10^{-26}$. For the selected projector, the empirical loss $\ell_f$ averaged $-74.44$ and $-56.07$ at 10,000 and 20,000 training positives, respectively. These values include the intercept and omit $\|B\|_F^2$. The probability bound assumes a fixed fit and gives no $p$-value after selection on the same paths. We evaluate the fitted rules on new paths in \cref{app:fresh22}.

\paragraph{Agreement across labels.}
Among one million test paths, the teachers identified 10,345 positives and the reader identified 132,144. Of the 10,104 paths starting from ships, only 145 were teacher positives. At 20,000 positives, First 32 replaced 1,318 of 10,000 Frozen flags, gaining 467 teacher hits and losing 319. The net changes were $+35$ for paths positive under both classifiers, $+113$ for the teacher alone and $-12$ for the reader alone. The reader-positive fraction rose by $0.23$ pp (unadjusted 95\% interval $[-0.27,0.73]$). The number of selections starting from ships fell from 162 to 156. The expected difference is zero by Proposition~\ref{prop:source21}. On this first draw, 48 of the Frozen selections and 46 of the First 32 selections started from ships and passed the reader. For each rule, 25 met all three criteria. At 10,000 training positives, 43 per method both started from ships and passed the reader. For a uniform draw from the pooled paths, the bound in (C.3) for the source and teacher labels is $1-145/10{,}345\simeq .986$.

\subsection{A second draw of test paths}\label{app:fresh22}

For each of the same ten teachers we drew 100,000 further paths from the original test split using a disjoint random stream. We retained the kernels fitted at 10,000 and 20,000 training positives, the classifiers, cutoffs and launch offsets. All rules used the same new paths with a quota of 1,000. This isolates variation due to the test draw. The primary comparison remains the one in \cref{app:paired20}.

\begin{table}[!htbp]
\centering\small
\caption{CIFAR-10 on fresh paths. Recall is the mean over teachers (\%). Differences from Frozen are in percentage points with pointwise 95\% paired $t$ intervals across the ten teachers. The upper panel uses the original truncation grid, allowing a continuous multiplier only where indicated. In the lower panel only the spatial projector varies.}
\label{tab:fresh22}
\setlength{\tabcolsep}{3pt}
\begin{tabular*}{.985\linewidth}{@{\extracolsep{\fill}}lrrrr@{}}
\toprule
&\multicolumn{2}{c}{10,000 positives}&\multicolumn{2}{c}{20,000 positives}\\
\cmidrule(lr){2-3}\cmidrule(l){4-5}
Rule & Recall & Difference [interval] & Recall & Difference [interval]\\
\midrule
Frozen & 55.41 & --- & 60.76 & ---\\
First 32 (ours) & 56.43 & $+1.02\ [0.60,1.43]$ & 62.31 & $+1.55\ [1.17,1.92]$\\
First 32, unrelated launch & 53.89 & $-1.52\ [-2.40,-0.64]$ & 58.69 & $-2.07\ [-2.63,-1.52]$\\
First 128 & 55.55 & $+0.14\ [-0.12,0.40]$ & 61.63 & $+0.87\ [0.51,1.23]$\\
Full, continuous & 55.40 & $-0.01\ [-0.25,0.23]$ & 60.73 & $-0.03\ [-0.24,0.18]$\\
First 32, continuous & 56.47 & $+1.06\ [0.63,1.49]$ & 62.28 & $+1.52\ [1.16,1.89]$\\
First 128, continuous & 55.64 & $+0.23\ [-0.04,0.50]$ & 61.56 & $+0.80\ [0.36,1.23]$\\
\midrule
\multicolumn{5}{l}{\textit{Common untruncated slope at unit scale}}\\
All axes & 12.09 & $-43.32\ [-45.36,-41.29]$ & 19.95 & $-40.81\ [-42.06,-39.56]$\\
First 32 axes & 54.71 & $-0.70\ [-1.01,-0.39]$ & 61.42 & $+0.66\ [0.16,1.15]$\\
Fitted subspace & 28.02 & $-27.39\ [-28.72,-26.06]$ & 37.59 & $-23.17\ [-24.28,-22.07]$\\
\bottomrule
\end{tabular*}
\end{table}

\paragraph{The role of the launch.}
At 10,000 positives First 32 improved on Frozen for nine teachers and tied for one. At 20,000 it improved on all ten. Using an independent launch to evaluate only the direction reduced recall by $2.54$ and $3.62$ pp, respectively. The gains over Frozen were only $1.02$ and $1.55$ pp. Their paired difference was $0.53$ pp (interval $[-0.09,1.15]$).

\paragraph{Scaling and spatial support.}
The grid in \cref{tab:shrink20} rounds small multipliers to zero. Allowing every multiplier in $[0,1]$ still gave the full slope nearly the same mean recall as Frozen at both budgets. The two scaling rules likewise gave comparable recall for First 32.

The last two rows of \cref{tab:fresh22} compare two rank-32 projectors applied to the same slope. Both use the full mean, omit slope truncation and fix the multiplier at one. At both budgets the fitted projector gave higher mean recall than the identity. It fell below the first 32 coordinate axes on every teacher. Its mean deficits were $26.69$ pp (interval $[25.28,28.10]$) and $23.83$ pp (interval $[22.60,25.05]$). Two effects may explain the reversal of the validation ranking in \cref{app:shrink20}. We used the same validation paths for selection and evaluation, and Proposition~\ref{prop:select17} minimizes regression error before normalization. To separate these effects we would need regression losses on fresh paths.

\paragraph{Composition of the selected paths.}
Of 10,118 teacher positives across the new batches, 129 started from ships. At the larger budget, First 32 replaced 1,341 of the 10,000 Frozen selections, gaining 460 teacher positives and losing 303. Of the net increase of 157, 36 came from paths positive under both classifiers. The reader gave similar positive rates for both rules. Each selected 42 paths that started from ships and passed the reader. The observed gain in teacher recall gives little evidence of improved recovery of source ships.

\FloatBarrier

\section{FFHQ-64 and ImageNet-64}\label{app:images23}
\subsection{First evaluation}

We applied the protocol of \cref{app:paired20} to $64\times64$ RGB images with training batches of 128 and a spatial discrete cosine basis for each color channel. On FFHQ \citep{karras2019style} the source label was the automatic \texttt{Dark} glasses annotation from FFHQ-Aging \citep{orel2020lifespan}. We split at index 60,000 and excluded three images with missing labels. This left 2,973 positives in 59,997 training images and 492 in 10,000 test images. For ImageNet \citep{russakovsky2015imagenet} we used tench (\texttt{n01440764}), with 1,300 positives in 1,281,167 training images and 50 in 50,000 validation images. The validation split supplied test paths. On both datasets we sampled positive sources with probability $.01$ and ordered the cosine coordinates by their weighted training variance.

Within each draw, all methods and budgets shared nested training samples and 100,000 test paths per teacher. Corresponding seeds used common random numbers across datasets. The estimates in \cref{tab:images23} condition on the split and classifiers.

\begin{table}[!htbp]
\centering\small
\caption{Full-width teacher recall (\%). The difference is First 32 minus Frozen in pp, averaged over teachers. W/T/L counts wins, ties and losses. Active counts nonzero First 32 slopes. The last columns count replacements and positive paths entering and leaving, summed over teachers.}\label{tab:images23}
\setlength{\tabcolsep}{2pt}
\begin{tabular*}{\linewidth}{@{\extracolsep{\fill}}lrrrrrrrrrr@{}}
\toprule
Task & $n$ & Frozen & First 32 & Diff. & 95\% interval & W/T/L & Active & Changed & In & Out\\\midrule
FFHQ-64 & 1,000 & 10.38 & 10.37 & $-0.011$ & $[-0.036,0.014]$ & 0/9/1 & 1 & 23 & 1 & 2\\
 & 2,000 & 15.72 & 15.75 & $+0.030$ & $[-0.037,0.097]$ & 1/9/0 & 2 & 29 & 6 & 3\\
 & 5,000 & 28.02 & 27.95 & $-0.063$ & $[-0.239,0.114]$ & 3/4/3 & 6 & 177 & 26 & 32\\
 & 10,000 & 38.17 & 38.09 & $-0.082$ & $[-0.490,0.325]$ & 3/3/4 & 7 & 305 & 54 & 62\\
 & 20,000 & 47.03 & 46.93 & $-0.096$ & $[-0.396,0.204]$ & 2/2/6 & 9 & 319 & 63 & 73\\
\midrule
ImageNet-64 & 1,000 & 11.04 & 11.01 & $-0.031$ & $[-0.157,0.096]$ & 2/5/3 & 5 & 126 & 10 & 13\\
 & 2,000 & 16.99 & 16.97 & $-0.017$ & $[-0.135,0.100]$ & 3/5/2 & 6 & 214 & 24 & 26\\
 & 5,000 & 28.75 & 28.69 & $-0.056$ & $[-0.180,0.068]$ & 1/6/3 & 6 & 126 & 18 & 24\\
 & 10,000 & 38.89 & 38.87 & $-0.018$ & $[-0.357,0.322]$ & 3/3/4 & 8 & 228 & 53 & 54\\
 & 20,000 & 48.35 & 48.25 & $-0.098$ & $[-0.338,0.142]$ & 4/2/4 & 10 & 315 & 81 & 91\\
\bottomrule
\end{tabular*}
\end{table}

At 10,000 positives we used Bonferroni paired $t$ intervals for three contrasts per task. All other intervals here are pointwise. Validation set the unrestricted slope to zero in all 100 full-width fits, so First 32 gave the same gain over this rule as over Frozen (adjusted sign $p=1$ on each task at 10,000 positives).

Within a teacher, let $A$ and $F$ denote the paths selected by First 32 and Frozen and let $T$ be the set of teacher positives. For $|T|>0$ the recall difference is
\[
 \widehat{\Rec}(A)-\widehat{\Rec}(F)
 =\frac{|(A\setminus F)\cap T|-|(F\setminus A)\cap T|}{|T|}.
\]
At 20,000 positives, First 32 and its independent-launch control gave similar recall on both tasks. Choosing the support by validation loss also gave recall close to that of Frozen.

\begin{table}[!htbp]
\centering\small
\caption{Cumulative weighted training variance and teacher recall (\%) at 20,000 positives. We refit the temporal basis at each width. At width 32, restricting the slope to 32 coordinates gives no separate fit.}\label{tab:width23}
\begin{tabular*}{.91\linewidth}{@{\extracolsep{\fill}}rrrrrrr@{}}\toprule
&\multicolumn{3}{c}{FFHQ-64}&\multicolumn{3}{c}{ImageNet-64}\\
\cmidrule(lr){2-4}\cmidrule(l){5-7}
Width & Variance & Frozen & First 32 & Variance & Frozen & First 32\\\midrule
32 & 60.36 & 3.72 & --- & 62.50 & 5.06 & ---\\
128 & 77.78 & 7.95 & 7.84 & 77.10 & 11.23 & 11.07\\
512 & 89.53 & 12.04 & 11.99 & 87.57 & 14.29 & 14.20\\
3,072 & 97.65 & 18.02 & 17.93 & 96.57 & 18.59 & 18.53\\
12,288 & 100.00 & 47.03 & 46.93 & 100.00 & 48.35 & 48.25\\
\bottomrule\end{tabular*}
\end{table}

On FFHQ and ImageNet the axes beyond 3,072 accounted for $2.35\%$ and $3.43\%$ of the total weighted variance, respectively. Including them raised Frozen recall by $29.01$ and $29.75$ pp (\cref{tab:width23}).

At a zero logit cutoff the event classifier and reader detected 383 and 355 of 492 clean FFHQ positives, respectively. On ImageNet each detected only two of 50 clean tench images, so their predictions for this class warrant caution. At 20,000 training positives, Frozen and First 32 each selected 53 paths per 10,000 with both a positive source and a positive reader label on FFHQ, and 12 on ImageNet.

\subsection{A second evaluation with the time basis held fixed}\label{app:second}
Using a disjoint random stream, we generated 100,000 fresh paths per teacher from the same test split. Source images could recur. We retained the classifiers, thresholds, launch offsets and, for each budget, the two temporal modes fitted at width 12,288. At narrower widths we restricted the mean and ridge coefficients to the available axes and selected the slope truncation and multiplier on the original validation sample. At full width, the reconstructed rankings agreed with the stored rankings for Frozen, First 32 and the unrestricted slope in all 40 teacher--budget pairs.

\paragraph{Selection of the 32 axes.}
First 32 uses the variance ordering of the training images. Event 32 instead ranks axes by the variation of the fitted slope. Let $a_{\ell j}$ be the vector of ridge coefficients for time mode $\ell$ and spatial axis $j$ before truncation. With $S_X$ the covariance of launch features on the training positives, retain the 32 largest values of
\[
 e_j=\sum_{\ell=1}^2 a_{\ell j}^\top S_Xa_{\ell j}.
\]
We break ties by increasing index. This selection maximizes the fitted variation retained before shrinkage. It need not maximize the reduction in prediction error in Proposition~\ref{prop:select17} or the change in recall in Proposition~\ref{prop:local19}. Random 32 uses one common random ordering (PCG64 seed 230032). Each rule uses the same validation grid as First 32. The independent control replaces the launch only when evaluating the direction.

\begin{table}[!htbp]
\centering\small
\caption{Second draw at 20,000 positives. Mean recall differences (pp) with 95\% intervals adjusted for six contrasts per task. Only the last row varies width, holding the temporal basis fixed.}\label{tab:second}
\begin{tabular*}{.94\linewidth}{@{\extracolsep{\fill}}lrlrl@{}}
\toprule
&\multicolumn{2}{c}{FFHQ-64}&\multicolumn{2}{c}{ImageNet-64}\\
\cmidrule(lr){2-3}\cmidrule(l){4-5}
Comparison & Mean & Interval & Mean & Interval\\\midrule
First 32 $-$ Frozen & $+0.039$ & $[-0.284,0.362]$ & $+0.099$ & $[-0.137,0.336]$\\
Event 32 $-$ Frozen & $-0.017$ & $[-0.297,0.263]$ & $-0.158$ & $[-0.482,0.166]$\\
Event 32 $-$ First 32 & $-0.056$ & $[-0.495,0.383]$ & $-0.257$ & $[-0.756,0.241]$\\
Event 32 $-$ Random 32 & $+0.077$ & $[-0.338,0.492]$ & $-0.113$ & $[-0.676,0.451]$\\
Event 32 $-$ its independent control & $-0.060$ & $[-0.408,0.288]$ & $+0.094$ & $[-0.477,0.666]$\\
Frozen, width 12,288 $-$ 3,072 & $+29.20$ & $[26.96,31.45]$ & $+28.91$ & $[27.57,30.25]$\\
\bottomrule\end{tabular*}
\end{table}

\begin{table}[!htbp]
\centering\small
\caption{Second-draw recall (\%). The last columns give First 32 minus Frozen (pp), averaged over draws within teacher, and a pointwise 95\% paired $t$ interval.}\label{tab:bothdraws}
\begin{tabular*}{.95\linewidth}{@{\extracolsep{\fill}}lrrrrrrl@{}}
\toprule
Task & Positives & Frozen & First 32 & Event 32 & Random 32 & Both & Interval\\\midrule
FFHQ-64 & 10,000 & 37.66 & 37.60 & 37.54 & 37.50 & $-0.072$ & $[-0.274,0.130]$\\
& 20,000&46.82&46.86&46.80&46.72&$-0.029$&$[-0.185,0.128]$\\
ImageNet-64&10,000&38.72&38.74&38.69&38.76&$+0.001$&$[-0.186,0.189]$\\
&20,000&48.47&48.57&48.31&48.42&$+0.001$&$[-0.131,0.132]$\\
\bottomrule\end{tabular*}
\end{table}

\paragraph{Paired comparisons.}
\Cref{tab:second} uses Bonferroni-adjusted paired $t$ intervals with nine degrees of freedom. Frozen recall increased with width for every teacher on both tasks (adjusted two-sided sign $p=.0117$). First 32 gained 72 teacher positives and lost 68 on FFHQ relative to Frozen, and gained 89 and lost 79 on ImageNet. Each teacher has equal weight in \cref{tab:bothdraws}.

\paragraph{Validation and labels.}
At 20,000 positives the grid included zero, so Event 32 could match Frozen on validation. It reduced validation loss for all ten ImageNet teachers but lowered test recall for seven. It gained 89 teacher positives and lost 105 in 377 replacements on ImageNet, and gained 44 and lost 45 in 180 replacements on FFHQ. At full width, the sets of 32 axes selected at the two budgets shared on average 2.6 axes on FFHQ and 3.0 on ImageNet. The temporal basis also changed.

As Frozen widened from 3,072 to 12,288 axes, reader-positive selections fell from $13.78\%$ to $8.52\%$ on FFHQ and from $5.41\%$ to $4.14\%$ on ImageNet. The fractions positive under both classifiers rose from $3.99\%$ to $5.90\%$ and from $1.55\%$ to $2.68\%$, respectively.

\FloatBarrier

\section*{Data and computation}
Appendices~\ref{app:mnist12}--\ref{app:images23} describe the image experiments. The computational records include the code, seeds and paired results, together with the fitted models for the five tasks in \cref{tab:newmain11}. For the larger image studies we retained summary records but lack the full teacher checkpoints and pathwise logits needed for the two additional controls.

\section*{Declaration of competing interests}
The author declares no competing interests.

\section*{Declaration of generative AI use}
The author used ChatGPT and Codex (OpenAI) to help identify relevant literature, translate the manuscript into English and write code for the numerical experiments.

\section*{Acknowledgements}
Minjung Gim is supported by National Institute for Mathematical Sciences (NIMS) funded by the Korea government (MSIT) (No.~B26810000).

\setlength{\bibsep}{1.4pt plus .5pt}\renewcommand{\bibfont}{\small\setlength{\baselineskip}{11.65pt}}
\let\journalbibitem\bibitem
\renewcommand{\bibitem}[2][]{%
  \journalbibitem[#1]{#2}%
  \ifthenelse{\equal{#2}{digits1998}}{\mbox{[dataset]}\space}{}}
\bibliographystyle{abbrvnat}
\bibliography{references}
\end{document}